\documentclass[11pt,twoside]{article}
\usepackage{etoolbox}
\usepackage{comment}
\usepackage{placeins}
\usepackage{amsmath,amssymb,amsthm,mathtools,esint}
\usepackage[margin=1.15in]{geometry}
\usepackage{xcolor,tikz}
\definecolor{navy}{HTML}{173553}
\definecolor{water}{HTML}{006F73}
\definecolor{rust}{HTML}{AD4527}
\definecolor{light}{HTML}{DCEDF0}
\usepackage[colorlinks=true,citecolor=blue,linkcolor=blue]{hyperref}
\hypersetup{pdftitle={Non-attainment of the Ahlfors regular conformal dimension of the Sierpinski carpet}}

\newtheorem{theorem}{Theorem}[section]
\newtheorem{proposition}[theorem]{Proposition}
\newtheorem{lemma}[theorem]{Lemma}

\theoremstyle{definition}
\newtheorem{definition}[theorem]{Definition}
\theoremstyle{plain}
\numberwithin{equation}{section}
\theoremstyle{remark}
\newtheorem*{remark}{Remark}
\theoremstyle{plain}

\newcommand{\arc}{\dim_{\mathrm{ARC}}}
\newcommand{\osc}{\operatorname{osc}}
\newcommand{\diam}{\operatorname{diam}}
\newcommand{\supp}{\operatorname{supp}}
\newcommand{\R}{\mathbb R}
\newcommand{\Leb}{\mathcal L}
\newcommand{\E}{\mathcal E}
\newcommand{\F}{\mathcal F}

\newcommand{\dist}{\operatorname{dist}}
\allowdisplaybreaks[1]
\hypersetup{bookmarksdepth=2,pdfauthor={Qiao Wang, Yepei Wen, Yuan Zhou}}

\title{The standard Sierpi\'nski carpet does not attain its Ahlfors regular conformal dimension}
\author{Qiao Wang \and Yepei Wen \and Yuan Zhou}
\date{}

\makeatletter
\renewcommand{\@maketitle}{%
	\begin{center}
		{\LARGE\@title\par}
		\ifx\@author\@empty\else\medskip{\large\begin{tabular}[t]{c}\@author\end{tabular}\par}\fi
\end{center}}
\patchcmd{\l@section}{1.0em}{.58em}{}{}
\makeatother
\begin{document}
	\maketitle
	\begin{abstract}
		We prove that the standard Sierpi\'nski carpet does not attain
		its Ahlfors regular conformal dimension $p_c$.
		Suppose that $p_c$ is attained. We rescale a $p_c$-harmonic
		function about a point on a vertical side of a hole.
		Let $g$ be the limit in coordinates centered at this point.
		By comparing the conjugate function with its reflection
		across the horizontal axis, we obtain a weight $0\le\ell<1$.
		For this weight, a logarithmic estimate shows that
		$t\mapsto g(0,t)+\ell g(0,-t)$ is nonconstant on $[-1,0]$.
		A degree argument shows that the same function is constant
		on this interval, a contradiction.
		
	\end{abstract}
	
	\pdfbookmark[1]{Contents}{contents}
	\begingroup
	\normalsize
	\tableofcontents
	\endgroup
	\clearpage
	
	\section{Introduction}
	
	Let $\mathbf K\subset\mathbf Q=[0,1]^2$ be the standard Sierpi\'nski
	carpet. For a metric $d$ on $X\subseteq\R^2$, we write
	$d\sim_{\mathrm{qs}}|\cdot|$ if the identity from $(X,|\cdot|)$
	onto $(X,d)$ is quasisymmetric, i.e., if there is an increasing homeomorphism
	$\eta\colon[0,\infty)\to[0,\infty)$ such that
	\[
	\frac{d(x,y)}{d(x,z)}
	\le\eta\!\left(\frac{|x-y|}{|x-z|}\right)
	\qquad\text{for all distinct }x,y,z\in X.
	\]
	
	We write $A\lesssim B$ or $B\gtrsim A$ if $A\le CB$ for a uniform
	constant $C>0$, and $A\asymp B$ if both $A\lesssim B$ and $B\lesssim A$.
	Subscripts indicate additional dependence of $C$.
	
	Let $B_d$, $\diam_d$ and $\dist_d$ denote open balls, diameter and
	distance in $d$. We omit $d$ for the Euclidean metric.
	With $\mathcal H_d^s$ denoting Hausdorff measure, we call $d$ Ahlfors $s$-regular if
	\[
	\mathcal H_d^s(B_d(x,r))\asymp r^s
	\qquad\text{for }x\in\mathbf K,\quad 0<r\le\diam_d\mathbf K.
	\]
	The Ahlfors regular conformal dimension of $\mathbf K$ is
	\[
	p_c=\arc(\mathbf K,|\cdot|)
	=\inf\{s>0:\text{ some }d\sim_{\mathrm{qs}}|\cdot|
	\text{ on }\mathbf K\text{ is Ahlfors }s\text{-regular}\}.
	\]
	
	Bonk and Kleiner \cite[Problem~6.2]{BK} asked whether this infimum
	is attained. Anttila and Eriksson-Bique \cite{AE} proved non-attainment
	for $\mathbf K^k$ with $k\ge2$. We consider the case $k=1$.
	
	\begin{theorem}\label{thm:main}
		The standard Sierpi\'nski carpet does not attain its Ahlfors regular
		conformal dimension.
	\end{theorem}
	
	Suppose that $d\sim_{\mathrm{qs}}|\cdot|$ on $\mathbf K$ is Ahlfors $p_c$-regular and put $\mu=\mathcal H_d^{p_c}$.
	For the self-similar $p_c$-energy $(\E,\F)$ of Murugan and
	Shimizu, write $\Gamma[h]$ for the energy measure of $h\in\F$.
	By \cite[Theorem~1.8(ii)]{MS}, some $h\in\F\cap C(\mathbf K)$
	satisfies $\Gamma[h](A)\asymp\mu(A)$ for every Borel set $A\subseteq\mathbf K$.
	In Section~\ref{cutoff} we obtain a harmonic limit with Ahlfors
	regular energy measure by rescaling the minimizer
	$H$ of $\E$ with boundary values $0$ on $\mathbf K_L=\{0\}\times[0,1]$
	and $1$ on $\mathbf K_R=\{1\}\times[0,1]$.
	
	\begin{proposition}\label{prop:harmonic-limit}
		Suppose that $\mathbf K$ attains $p_c$. There exist a metric
		$d_\infty\sim_{\mathrm{qs}}|\cdot|$ on $\mathbf K$ and a function
		$H_\infty\in\F\cap C(\mathbf K)$, $p_c$-harmonic in
		$\mathbf K\setminus\partial\mathbf Q$, such that
		\[
		\Gamma[H_\infty](B_{d_\infty}(x,r))\asymp r^{p_c}
		\qquad\text{for }x\in\mathbf K,\quad 0<r\le\diam_{d_\infty}\mathbf K.
		\]
	\end{proposition}
	
	Let $\psi_h$ be the conjugate of $h$ given by the flux identity in
	Section~\ref{sec:area-estimates}. On each hole we use the classical
	harmonic extension $\widetilde h$ and the constant extension
	$\widetilde\psi_h$. We omit the tildes for $H_\infty$ and its reflection.
	
	For a nonempty Borel set $A$ with $\overline A\subset\mathbf K\cap\mathbf Q^\circ$,
	write $\osc_A f=\sup_A f-\inf_A f$. Applying Proposition~\ref{prop:area-bound}
	to the rectangle spanned by the two coordinate ranges gives
	\[
	\Gamma[H_\infty](A)\le\osc_A H_\infty\,\osc_A\psi_{H_\infty}.
	\]
	Let $C\subset\mathbf K\cap\mathbf Q^\circ$ be a continuum, i.e., a nonempty
	compact connected set. In Proposition~\ref{prop:local-lightness} we apply the
	area estimate to a union of disjoint balls centered on $C$ to show
	that for some $c_0>0$,
	\begin{equation}\label{eq:intro-area}
		\diam_{d_\infty} C\lesssim\osc_C H_\infty
		\quad\text{if }\diam_{d_\infty}C\le c_0\dist_{d_\infty}(C,\partial\mathbf Q).
	\end{equation}
	
	As in Section~\ref{sec:oscillation}, fix $v_\ast=(1/3,t_\ast)$ on the
	left side of the central hole $\mathbf O=(1/3,2/3)^2$ so that
	$H_\infty(1/3,\cdot)$ is strictly increasing near $t_\ast$.
	Here $t_\ast$ is triadic, i.e., $3^nt_\ast\in\mathbb Z$ for some $n\ge0$.
	
	For $r_i=3^{-n_i}\downarrow0$ put $S_i z=v_\ast+r_i z$ and
	$\lambda_i=\Gamma[H_\infty](B(v_\ast,r_i))^{1/p_c}$,
	where $B$ is a relative Euclidean ball in $\mathbf K$.
	On the two copies of $\mathbf K$ in Figure~\ref{fig:rescaled-comparison},
	$g_i=(H_\infty\circ S_i-H_\infty(v_\ast))/\lambda_i$
	converges uniformly along a subsequence to $g$.
	For $I_\delta=[-1/2-\delta,-1/2+\delta]\times\{0\}$ on their common side,
	\eqref{eq:intro-area} yields, as shown in \eqref{eq:positive-segment},
	\[
	0<\lim_{i\to\infty}\frac{\osc_{S_i(I_\delta)}H_\infty}{\lambda_i}
	=\osc_{I_\delta}g,\qquad 0<\delta<1/2.
	\]
	
	The reflections $\mathcal R_{2,t_\ast}(x_1,x_2)=(x_1,2t_\ast-x_2)$
	and $\mathcal R(z_1,z_2)=(z_1,-z_2)$ satisfy
	$S_i\circ\mathcal R=\mathcal R_{2,t_\ast}\circ S_i$.
	Set $\widehat H_\infty=-H_\infty\circ\mathcal R_{2,t_\ast}$
	on $\mathcal R_{2,t_\ast}(\mathbf K)$ and $\widehat g=-g\circ\mathcal R$.
	Normalize $\psi_{H_\infty}(v_\ast)=\psi_{\widehat H_\infty}(v_\ast)=0$.
	
	For an axis-parallel rectangle we denote its left, right, bottom
	and top sides by $\partial_L,\partial_R,\partial_B,\partial_T$,
	respectively. For $D_r=[-r,0]^2$ put
	$\partial_{BL} D_r=(\partial_L D_r\cup\partial_B D_r)\setminus\partial_R D_r$.
	For small $r>0$, both conjugates are positive on
	$v_\ast+\partial_{BL} D_r$ by Lemma~\ref{lem:reflection-positivity}. Set
	\begin{equation}\label{eq:comparison-ratios}
		q(r)=\min\left\{1,\inf_{x\in v_\ast+\partial_{BL} D_r}
		\frac{\psi_{H_\infty}(x)}{\psi_{\widehat H_\infty}(x)}\right\},
		\qquad
		\widehat q(r)=\min\left\{1,\inf_{x\in v_\ast+\partial_{BL} D_r}
		\frac{\psi_{\widehat H_\infty}(x)}{\psi_{H_\infty}(x)}\right\}.
	\end{equation}
	By Proposition~\ref{lem:comparison-ratios}, $q(r)\uparrow q_\ast$
	and $\widehat q(r)\uparrow\widehat q_\ast$ as $r\downarrow0$.
	
	\begin{proposition}\label{cl:ratio}
		Under the assumption of attainment,
		$\min\{q_\ast,\widehat q_\ast\}<1$.
	\end{proposition}
	
	By Proposition~\ref{cl:ratio}, interchanging the two pairs
	if necessary, we may assume that $q_\ast<1$.
	On $D_1$ set
	\[
	b=\widetilde g-q_\ast^{1/(p_c-1)}\widetilde{\widehat g},
	\qquad
	w=\widetilde\psi_g-q_\ast\widetilde\psi_{\widehat g}.
	\]
	
	By \eqref{eq:first-signs} and
	Proposition~\ref{prop:interior-strict},
	\[
	w>0\quad\text{in }D_1^\circ,
	\qquad
	w=0\quad\text{on }\partial_R D_1.
	\]
	
	Using this strict comparison, we obtain two contradictory
	conclusions about the restriction of $b$ to $\partial_R D_1$.
	In Section~\ref{sec:boundary-log}, a logarithmic estimate gives
	\[
	\osc_{\partial_R D_1}b>0.
	\]
	On the other hand, in Section~\ref{sec:approach},
	a degree argument gives
	\[
	\osc_{\partial_R D_1}b=0.
	\]
	This contradiction proves Theorem~\ref{thm:main}.
	The \hyperlink{proof-map}{diagram on the next page} summarizes the proof.
	
To the best of our knowledge, at least three other groups have
independently proved Theorem~\ref{thm:main}. One such proof is due to
Chen, Jiao and Qiu~\cite{CJQ}. We believe that our approach via
$p_c$-harmonic functions and their conjugates is of independent
interest. In particular, we use strict comparison of the conjugates
in the interior to show that the difference of the corresponding
$p_c$-harmonic functions cannot be constant on the side where the
conjugates agree.

We make this paper available on arXiv to record our approach
and the details of the proof. This paper will not be submitted
to any journal for publication.

\clearpage
	
	\clearpage
	\pdfbookmark[2]{Proof of Theorem 1.1}{main-proof-map}
	\begin{center}
		\hypertarget{proof-map}{}%
		\begin{tikzpicture}[x=1cm,y=1cm,>=stealth,
			every node/.style={align=center,text=navy,font=\small,inner sep=0pt},
			link/.style={->,line width=.75pt,navy!75},
			box/.style={draw=navy!38,fill=navy!3,rounded corners=2pt,
				line width=.55pt,minimum width=13.7cm,minimum height=1.64cm},
			half/.style={minimum width=7.12cm,rounded corners=2pt,line width=.65pt},
			title/.style={font=\small\bfseries}]
			\node[font=\Large] at (0,0) {Proof of Theorem~\ref*{thm:main}};
			\node at (0,-.83) {Suppose that $\mathbf K$ admits an Ahlfors $p_c$-regular metric
				$d\sim_{\mathrm{qs}}|\cdot|$.};
			\node[box] (H) at (0,-2.35) {
				\textbf{Proposition~\ref*{prop:harmonic-limit}}\quad A harmonic limit $H_\infty$ and a metric $d_\infty$\\[5pt]
				$\Gamma[H_\infty](B_{d_\infty}(x,r))\asymp r^{p_c}$};
			\draw[link] (0,-1.14)--(H.north);
			\node[box] (G) at (0,-4.65) {
				\textbf{Sections~\ref*{sec:area-bounds} and~\ref*{sec:rescaling-stability}}\quad
				Rescaling at $v_\ast$ with limit metric $d_g$\\[5pt]
				$\displaystyle 0<\diam_{d_g} I_\delta
				\lesssim\lim_{i\to\infty}\frac{\osc_{S_i(I_\delta)}H_\infty}{\lambda_i}
				=\osc_{I_\delta}g$};
			\draw[link] (H.south)--(G.north);
			\node[box,minimum height=2.04cm] (Q) at (0,-7.15) {
				\textbf{Section~\ref*{sec:reflection-comparison}, Proposition~\ref*{cl:ratio}}\qquad $\min\{q_\ast,\widehat q_\ast\}<1$\\[5pt]
				If both limits were $1$, then $\psi_g=\psi_{\widehat g}$ on $\mathbf K_{D_1}$ and
				$g-\widehat g$ is constant there.\\[3pt]
				On $I_\delta$ this would give $2\osc_{I_\delta}g=\osc_{I_\delta}(g-\widehat g)=0$.};
			\draw[link] (G.south)--(Q.north);
			\node[box,minimum height=2.48cm,fill=light!52,draw=water!60] (W) at (0,-10.13) {
				\textbf{Proposition~\ref*{prop:interior-strict}}\quad
				Interchange the two pairs if necessary so that $q_\ast<1$.\\[6pt]
				$b=\widetilde g-q_\ast^{1/(p_c-1)}\widetilde{\widehat g},\qquad
				w=\widetilde\psi_g-q_\ast\widetilde\psi_{\widehat g}$\\[5pt]
				$w>0\ \text{in }D_1^\circ,\qquad w=0\ \text{on }\partial_R D_1$};
			\draw[link] (Q.south)--(W.north);
			\node[half,draw=water!70,fill=water!4,minimum height=4.65cm] (A) at (-3.78,-14.55) {};
			\node[half,draw=rust!70,fill=rust!4,minimum height=4.65cm] (B) at (3.78,-14.55) {};
			\draw[link] (-3.78,-11.37)--(A.north);
			\draw[link] (3.78,-11.37)--(B.north);
			\node[title,water] at (-3.78,-12.68) {Section~\ref*{sec:boundary-log}\quad Logarithmic estimates};
			\node at (-3.78,-13.55) {If $b$ were constant on $\partial_R D_1$,\\[3pt]
				Lemma~\ref*{lem:side-upper} would give};
			\node at (-3.78,-14.45) {$\displaystyle\sup_{\epsilon>0}L_\epsilon(A)<\infty$.};
			\node at (-3.78,-15.29) {For a suitable compact set $A$,};
			\node at (-3.78,-15.93) {$L_\epsilon(A)\gtrsim\log^2(1+c/\epsilon)$};
			\node at (-3.78,-16.48) {with $c>0$ independent of $\epsilon$.};
			\node[title,rust] at (3.78,-12.68) {Section~\ref*{sec:approach}\quad Boundary comparison};
			\node at (3.78,-13.32) {Fix triadic $-1<t_-<t<t_+<0$.};
			\node at (3.78,-13.95) {Passing to the limit in Lemma~\ref*{lem:horizontal-points} gives};
			\node at (3.78,-14.60) {$b(0,t)=b(y)$ and $w(y)=0$};
			\node at (3.78,-15.21) {for some $y\in[t,0]\times\{t_-,t_+\}$.};
			\node at (3.78,-15.87) {Since $w>0$ in $D_1^\circ$,};
			\node at (3.78,-16.48) {$b(0,t)\in\{b(0,t_-),b(0,t_+)\}$.};
			\node[half,draw=water,fill=water!9,minimum height=1.31cm] (pos) at (-3.78,-18.15)
			{\textbf{Proposition~\ref*{prop:nonconstant-side}}\\[3pt]$\displaystyle\osc_{\partial_R D_1} b>0$};
			\node[half,draw=rust,fill=rust!8,minimum height=1.31cm] (zero) at (3.78,-18.15)
			{\textbf{Proposition~\ref*{prop:constant-side}}\\[3pt]$\displaystyle\osc_{\partial_R D_1} b=0$};
			\draw[link] (A.south)--(pos.north);
			\draw[link] (B.south)--(zero.north);
			\draw[navy!75,line width=.75pt] (pos.south)--(-3.78,-19.22)--(3.78,-19.22)--(zero.south);
			\draw[link] (0,-19.22)--(0,-19.78);
			\node[font=\normalsize] at (0,-20.18)
			{\textbf{Contradiction.}\quad The infimum defining $p_c$ is not attained.};
		\end{tikzpicture}
	\end{center}
	\clearpage
	
	\section{Proof of Proposition~\ref{prop:harmonic-limit}}\label{cutoff}
	
	\begin{definition}\label{def:carpet-cells}
		Let $\mathcal W_0=\{\emptyset\}$,
		$\mathcal W_1=\{0,1,2\}^2\setminus\{(1,1)\}$ and
		$\mathcal W_n=\mathcal W_1^n$ for $n\ge1$.
		For $a\in\mathcal W_1$ and $w=w_1\cdots w_n\in\mathcal W_n$, put
		\[
		F_a(x)=\frac{x+a}{3},\qquad
		F_w=F_{w_1}\circ\cdots\circ F_{w_n}.
		\]
		We set $F_\emptyset=\mathrm{id}$ and write $|w|=n$.
		The corresponding cell square, cell and central hole are
		\[
		\mathbf Q_w=F_w(\mathbf Q),\qquad
		\mathbf K_w=F_w(\mathbf K),\qquad
		\mathbf O_w=F_w(\mathbf O).
		\]
	\end{definition}
	
	Write $\mathcal W_\ast=\bigcup_{n\ge0}\mathcal W_n$.
	The closed holes are pairwise disjoint. For every $n\ge0$,
	\[
	\mathbf K=\bigcup_{w\in\mathcal W_n}\mathbf K_w
	=\mathbf Q\setminus\bigcup_{w\in\mathcal W_\ast}\mathbf O_w.
	\]
	Let $m$ be the uniform probability measure on $\mathbf K$, so
	$m(\mathbf K_w)=8^{-|w|}$. For $m(B)>0$ put $f_B=\fint_B f\,dm$.
	We denote the open Euclidean ball in $\R^2$ by $\widetilde B(x,r)$.
	We write
	$A\Subset U$ if $\overline A$ is a compact subset of $U$.
	
	For $d\sim_{\mathrm{qs}}|\cdot|$ we take a common distortion function
	$\eta$ for the identity map and its inverse.
	
	\begin{lemma}\label{lem:qs-comparisons}
		Let $d\sim_{\mathrm{qs}}|\cdot|$ on $\mathbf K$.
		\begin{enumerate}
			\item[\textup{(i)}]
			If $A\subseteq B\subseteq\mathbf K$ and $\diam A>0$, then
			\[
			\frac{1}{2\eta(\diam B/\diam A)}
			\le\frac{\diam_d A}{\diam_d B}
			\le\eta\!\left(\frac{2\diam A}{\diam B}\right).
			\]
			
			\item[\textup{(ii)}]
			Let $\nu$ be a finite positive Borel measure on $\mathbf K$ with
			$\nu(B_d(x,s))\asymp s^{p_c}$ for $x\in\mathbf K$ and
			$0<s\le\diam_d\mathbf K$. If $x,y\in\mathbf K$ and
			$0<r\le\diam\mathbf K$ satisfy $|x-y|=r/2$, then
			\begin{equation}\label{eq:ball-compare}
				\nu(B(x,r))^{1/p_c}\asymp d(x,y).
			\end{equation}
			In particular, $\nu$ is doubling in the Euclidean metric.
		\end{enumerate}
	\end{lemma}
	
	\begin{proof}
		Part~\textup{(i)} follows from \cite[Lemma~2.2]{WWZ}.
		For \textup{(ii)}, fix $x\in\mathbf K$ and $0<r\le\diam\mathbf K$.
		Since $\mathbf K$ is compact and connected, there exists
		$y\in\mathbf K$ with $|x-y|=r/2$. For any such $y$,
		quasisymmetry gives, as in \cite[Lemma~2.3]{WWZ},
		\[
		B_d(x,c\,d(x,y))\subseteq B(x,r)\subseteq B(x,2r)
		\subseteq B_d(x,C\,d(x,y)),
		\]
		where $0<c<1<C$ depend only on $\eta$. By the ball estimates for $\nu$,
		\[
		d(x,y)^{p_c}\lesssim\nu(B(x,r))
		\le\nu(B(x,2r))\lesssim d(x,y)^{p_c}.
		\qedhere
		\]
	\end{proof}
	
	For a compact metric space $X$, let $\mathcal M(X)$ be the space of
	finite signed Borel measures on $X$ with norm
	\[
	\|\nu\|_{\mathcal M(X)}=|\nu|(X)
	=\sup_{\substack{f\in C(X)\\ \|f\|_\infty\le1}}
	\left|\int_X f\,d\nu\right|.
	\]
	Here $|\nu|$ is the total variation measure of $\nu$.
	For a Borel set $A$, let $\nu|_A$ denote the restriction of $\nu$ to $A$.
	For a Borel map $T$ defined $|\nu|$-a.e., the pushforward $T_*\nu$
	is given by $(T_*\nu)(B)=\nu(T^{-1}(B))$ for every Borel set $B$ in the target.
	We extend measures on the carpet by zero to $\R^2$.
	
	Recall that $1<p_c<2$ by \cite[Section~2.2]{WWZ}.
	For $h\in\F$, the energy measure satisfies $\Gamma[h](\mathbf K)=\E(h)$.
	For $f\in\F$, the first variation of $\Gamma[h]$ in the direction $f$
	is the signed measure defined on Borel sets $A\subseteq\mathbf K$ by
	\[
	\Gamma(h;f)(A)
	=\frac1{p_c}\left.\frac{d}{dt}\right|_{t=0}\Gamma[h+tf](A).
	\]
	We write $\E(h;f)=\Gamma(h;f)(\mathbf K)$.
	
	\begin{remark}
		By \cite[Definition~3.1(a),(d)]{WWZ}, a function
		$h\in\F\cap C(\mathbf K)$ has zero energy if and only if it is constant.
		If $S$ is a rotation or reflection with $S\mathbf Q=\mathbf Q$,
		then $S\mathbf K=\mathbf K$ and, for every $h\in\F$,
		\[
		h\circ S\in\F,\qquad \E(h\circ S)=\E(h).
		\]
		At $p_c$ the energy scaling factor is one. By \cite[(3.2)]{WWZ},
		for $w\in\mathcal W_\ast$, $h\in\F$ and Borel $A\subseteq\mathbf K$,
		\begin{equation}\label{eq:restriction}
			\Gamma[h](F_w A)=\Gamma[h\circ F_w](A),\qquad
			\Gamma[h](\partial\mathbf Q_w)=0.
		\end{equation}
		Taking $A=\mathbf K$ gives
		$\E_{\mathbf K_w}(h):=\Gamma[h](\mathbf K_w)=\E(h\circ F_w)$.
	\end{remark}
	
	\begin{definition}\label{def:pc-harmonic}
		For a relatively open set $U\subseteq\mathbf K$, put
		\[
		\F_0(U)=\overline{\{f\in\F\cap C(\mathbf K):\supp f\Subset U\}}^{\,\F}.
		\]
		A function $h\in\F$ is $p_c$-harmonic in $U$ if
		\[
		\E(h)\le\E(h+f)\qquad\text{for every }f\in\F_0(U).
		\]
	\end{definition}
	
	By \cite[Lemma~5.2]{WWZ}, this is equivalent to
	$\E(h;f)=0$ for every $f\in\F_0(U)$.
	On the carpet we write harmonic for $p_c$-harmonic.
	
	Let $h\in\F\cap C(\mathbf K)$ be harmonic in
	$\mathbf K\setminus\partial\mathbf Q$ and let $\psi_h$ be its conjugate.
	By \cite[(5.5) and~(1.2)]{WWZ}, there is a constant $\Lambda_0>1$,
	independent of $h$, such that whenever
	$B(x,\Lambda_0r)\Subset\mathbf K\setminus\partial\mathbf Q$,
	\begin{equation}\label{eq:pair-local}
		\begin{aligned}
			\osc_{B(x,r)}h
			\lesssim\Gamma[h](B(x,\Lambda_0r))^{1/p_c},\quad
			\osc_{B(x,r)}\psi_h
			\lesssim\Gamma[h](B(x,\Lambda_0r))^{1-1/p_c}.
		\end{aligned}
	\end{equation}
	
	Let $d\sim_{\mathrm{qs}}|\cdot|$ on $\mathbf K$ and let $\mu$ be a
	finite positive Borel measure satisfying
	$\mu(B_d(x,r))\asymp r^{p_c}$ for $x\in\mathbf K$ and
	$0<r\le\diam_d\mathbf K$.
	For $w\in\mathcal W_\ast$ and a finite positive Borel measure $\nu$
	on $\mathbf K$ with $\nu(\mathbf K_w)>0$, set
	\begin{equation}\label{eq:rescaled-cell-measure}
		d_w(x,y)=\frac{d(F_wx,F_wy)}{\diam_d\mathbf K_w},\qquad
		\nu_w=\frac{(F_w^{-1})_*(\nu|_{\mathbf K_w})}{\nu(\mathbf K_w)}.
	\end{equation}
	Then $\diam_{d_w}\mathbf K=1$ and $\nu_w(\mathbf K)=1$.
	
	\begin{lemma}\label{lem:metric-compactness}
		Every sequence of the metrics $d_w$ has a uniformly convergent
		subsequence with limit $d_\infty\sim_{\mathrm{qs}}|\cdot|$. Uniformly in $w$,
		\begin{equation}\label{eq:cell-regularity}
			\mu(\mathbf K_w)\asymp(\diam_d\mathbf K_w)^{p_c},\qquad
			\mu_w(B_{d_w}(x,r))\asymp r^{p_c}
			\qquad\text{for }x\in\mathbf K,\quad 0<r\le1.
		\end{equation}
	\end{lemma}
	
	\begin{proof}
		In Step~1 we prove subsequential compactness and show that the
		limit is a metric quasisymmetric to $|\cdot|$. In Step~2 we prove
		\eqref{eq:cell-regularity} by estimating $\mu(\mathbf K_w\cap B_d(z,s))$.
		
		\par\smallskip
		\noindent\emph{Step 1.}\enspace
		Each $d_w$ has distortion function $\eta$. By
		\cite[Lemma~2.2]{WWZ}, for $x\ne y$,
		\[
		\begin{gathered}
			\frac{1}{2\eta(\diam\mathbf K/|x-y|)}
			\le d_w(x,y)\le\eta(2|x-y|/\diam\mathbf K),\\
			|d_w(x,y)-d_w(x',y')|\le d_w(x,x')+d_w(y,y').
		\end{gathered}
		\]
		Arzel\`a--Ascoli gives uniform convergence along a subsequence.
		The lower bound separates points and the quasisymmetry inequality
		passes to the limit.
		
		\par\smallskip
		\noindent\emph{Step 2.}\enspace
		Fix $z\in\mathbf K_w$ and $0<s\le\diam_d\mathbf K_w$.
		It suffices to find $z'\in\mathbf K_w$ such that
		\[
		B_d(z',cs)\subset\mathbf K_w\cap B_d(z,s)
		\]
		with $c>0$ independent of $z,s,w$. By connectedness choose
		$y\in\mathbf K_w$ with $d(z,y)=s/2$. Fix a small $\delta>0$.
		Take a descendant $\mathbf K_v$ of $\mathbf K_w$ containing $z$
		with $3^{-|v|}\asymp\delta |z-y|$, and set $z'=F_v(1/3,1/3)$.
		Then
		\[
		|z-z'|\lesssim\delta|z-y|,\qquad
		\dist(z',\mathbf K\setminus\mathbf K_w)
		\ge3^{-|v|}/3\gtrsim\delta|z-y|.
		\]
		For $\delta$ small, quasisymmetry gives
		\[
		d(z,z')\le\tfrac s2\eta(C\delta)\le s/4,\qquad
		d(z',\xi)\ge\frac{d(z',y)}{\eta(C/\delta)}
		\ge\frac{s}{4\eta(C/\delta)}
		\qquad\text{for }\xi\in\mathbf K\setminus\mathbf K_w.
		\]
		Thus
		\[
		s^{p_c}\asymp\mu(B_d(z',cs))
		\le\mu(\mathbf K_w\cap B_d(z,s))\le\mu(B_d(z,s))\asymp s^{p_c}.
		\]
		Taking $s=\diam_d\mathbf K_w$ and using
		$\mathbf K_w\subset B_d(z,2\diam_d\mathbf K_w)$ gives the first
		estimate in \eqref{eq:cell-regularity}. Taking
		$s=r\diam_d\mathbf K_w$ and dividing by $\mu(\mathbf K_w)$
		gives the second.
	\end{proof}
	
	\begin{proof}[Proof of Proposition~\ref{prop:harmonic-limit}]
		Let $H$ be the equilibrium function in
		\cite[Theorem~1.5(i)]{WWZ}.
		By \cite[Theorem~1.8(i)]{MS}, $\Gamma[H]\ll\mu$. Write
		\[
		\nu=\Gamma[H]=a\,\mu,\qquad
		0<\nu(\mathbf K)=\E(H)<\infty .
		\]
		By \eqref{eq:ball-compare}, $\mu$ is doubling for the Euclidean
		metric. Thus $\mu$-almost every point of $\mathbf K$ is a Lebesgue
		point of $a$, see \cite[Theorem~1.8]{Heinonen2001}.
		
		By Lemma~\ref{lem:metric-compactness}, it suffices to find cells
		$\mathbf K_{w_j}$ and a harmonic limit $H_\infty$ such that
		\[
		\|\mu_{w_j}-\Gamma[H_\infty]\|_{\mathcal M(\mathbf K)}\longrightarrow0.
		\]
		Indeed, along a subsequence $d_{w_j}\to d_\infty$ uniformly.
		For fixed $x$ and $r>0$, the $d_\infty$-ball of radius $r$ lies
		between the $d_{w_j}$-balls of radii $r/2$ and $2r$ for all large $j$.
		Thus \eqref{eq:cell-regularity} passes to the limit.
		
		In Step~1 we normalize $H$ so that $\Gamma[H_w]=\nu_w$.
		In Step~2 we choose $w_j$ with
		$\|\nu_{w_j}-\mu_{w_j}\|_{\mathcal M(\mathbf K)}\to0$.
		In Step~3 we prove $H_{w_j}\to H_\infty$ in $\F$ and uniformly.
		In Step~4 we pass to the limit in the ball estimates.
		
		\par\smallskip
		\noindent\emph{Step 1.}\enspace
		For $\nu(\mathbf K_w)>0$, define $H_w$ by the first equality in
		\begin{equation}\label{eq:normalized-cell-function}
			H_w:=\frac{H\circ F_w-\int_{\mathbf K}H\circ F_w\,dm}
			{\nu(\mathbf K_w)^{1/p_c}},\qquad
			\Gamma[H_w]=\nu_w,\qquad \E(H_w)=1 .
		\end{equation}
		Indeed, by \eqref{eq:restriction}, \eqref{eq:rescaled-cell-measure} and
		\cite[(3.3)]{WWZ},
		for every Borel set $A\subseteq\mathbf K$,
		\[
		\Gamma[H_w](A)
		=\frac{\Gamma[H\circ F_w](A)}{\nu(\mathbf K_w)}
		=\frac{\nu(F_w A)}{\nu(\mathbf K_w)}
		=\nu_w(A).
		\]
		
		\par\smallskip
		\noindent\emph{Step 2.}\enspace
		Since $\nu(\partial\mathbf Q)=0$ by
		\eqref{eq:restriction},
		$\int_{\mathbf K\setminus\partial\mathbf Q}a\,d\mu=\E(H)>0$.
		We may therefore choose a Lebesgue point
		$x\in\mathbf K\setminus\partial\mathbf Q$ of $a$ with
		\[
		0<a(x)<\infty,\qquad
		\lim_{r\downarrow0}\fint_{B(x,r)}|a-a(x)|\,d\mu=0 .
		\]
		Choose $s_j\in\mathcal W_j$ with $x\in\mathbf K_{s_j}$.
		To use the interior compactness in
		\cite[Proposition~5.10(ii)]{WWZ},
		fix $v$ with $\mathbf Q_v\Subset\mathbf Q^\circ$ and set $w_j=s_jv$.
		Then
		\[
		\mathbf Q_{w_j}=F_{s_j}(\mathbf Q_v)\Subset\mathbf Q_{s_j}^\circ,
		\qquad
		\mathbf K_{w_j}\subset\mathbf K_{s_j}\subset B(x,2\cdot3^{-j}).
		\]
		The smaller cell need not contain $x$. For $w=s_j$ or $w=w_j$,
		\[
		\frac{\diam B(x,2\cdot3^{-j})}{\diam\mathbf K_w}
		\le \frac{4\cdot3^{-j}}{\sqrt2\,3^{-j-|v|}} .
		\]
		Thus \cite[Lemma~2.2]{WWZ} and
		\eqref{eq:cell-regularity} give
		\[
		\mu(\mathbf K_w)
		\le\mu(B(x,2\cdot3^{-j}))
		\lesssim\bigl(\diam_d B(x,2\cdot3^{-j})\bigr)^{p_c}
		\lesssim_v(\diam_d\mathbf K_w)^{p_c}
		\asymp\mu(\mathbf K_w).
		\]
		It follows that
		\[
		\fint_{\mathbf K_w}|a-a(x)|\,d\mu
		\lesssim_v\fint_{B(x,2\cdot3^{-j})}|a-a(x)|\,d\mu
		\longrightarrow0,\qquad
		a_w:=\frac{\nu(\mathbf K_w)}{\mu(\mathbf K_w)}
		\longrightarrow a(x)>0 .
		\]
		
		For all large $j$ and every Borel $A\subseteq\mathbf K$,
		\[
		\nu_w(A)
		=\frac{1}{\nu(\mathbf K_w)}\int_{F_w A}a\,d\mu
		=\int_A\frac{a\circ F_w}{a_w}\,d\mu_w .
		\]
		Since $|a_w-a(x)|\le\fint_{\mathbf K_w}|a-a(x)|\,d\mu$, we obtain
		\begin{equation}\label{eq:normalized-density}
			\begin{aligned}
				\|\nu_w-\mu_w\|_{\mathcal M(\mathbf K)}
				&=\int_{\mathbf K}\left|\frac{a\circ F_w}{a_w}-1\right|\,d\mu_w\\
				&=\frac1{a_w}\fint_{\mathbf K_w}|a-a_w|\,d\mu
				\le\frac2{a_w}\fint_{\mathbf K_w}|a-a(x)|\,d\mu
				\longrightarrow0 .
			\end{aligned}
		\end{equation}
		
		\par\smallskip
		\noindent\emph{Step 3.}\enspace
		For all large $j$,
		$\mathbf Q_{s_j}\Subset\mathbf Q^\circ$. By
		\cite[Proposition~5.10(i)]{WWZ},
		$H\circ F_{s_j}$ is harmonic in $\mathbf K\setminus\partial\mathbf Q$.
		The normalization in \eqref{eq:normalized-cell-function} preserves
		harmonicity. Indeed, for $b\ne0$, $c\in\R$ and
		$\varphi\in\F_0(\mathbf K\setminus\partial\mathbf Q)$,
		\[
		\E(bH\circ F_{s_j}+c+\varphi)
		=|b|^{p_c}\E(H\circ F_{s_j}+b^{-1}\varphi)
		\ge |b|^{p_c}\E(H\circ F_{s_j}).
		\]
		Since $\int_{\mathbf K}H_{s_j}\,dm=0$,
		\cite[Theorem~3.2(i)]{WWZ} gives
		\[
		\|H_{s_j}\|_{\F}^{p_c}
		=\|H_{s_j}\|_{L^{p_c}(m)}^{p_c}+\E(H_{s_j})
		\lesssim\E(H_{s_j})=1 .
		\]
		Applying \cite[Proposition~5.10(ii)]{WWZ}
		to $H_{s_j}$ and the fixed word $v$, we obtain, along a subsequence,
		\[
		H_{s_j}\circ F_v\longrightarrow H_0
		\quad\text{in }\F\text{ and uniformly on }\mathbf K,
		\]
		where $H_0$ is harmonic in $\mathbf K\setminus\partial\mathbf Q$.
		
		To normalize $H_0$, we need $\E(H_0)>0$.
		By \eqref{eq:restriction} and \eqref{eq:normalized-cell-function},
		\[
		\E(H_{s_j}\circ F_v)
		=\nu_{s_j}(\mathbf K_v)
		=\frac{\nu(\mathbf K_{w_j})}{\nu(\mathbf K_{s_j})}
		=\frac{a_{w_j}}{a_{s_j}}\,
		\frac{\mu(\mathbf K_{w_j})}{\mu(\mathbf K_{s_j})}.
		\]
		By Step~2, we have $	\frac{a_{w_j}}{a_{s_j}}\longrightarrow1$ and 
		\[
		\mu(\mathbf K_{w_j})\asymp_v\mu(B(x,2\cdot3^{-j}))
		\asymp_v\mu(\mathbf K_{s_j}).
		\]
		Hence $\E(H_0)=\lim_j\E(H_{s_j}\circ F_v)>0$.
		Also, $F_{w_j}=F_{s_j}\circ F_v$ gives
		\[
		H_{s_j}\circ F_v-\int_{\mathbf K}H_{s_j}\circ F_v\,dm
		=\frac{H\circ F_{w_j}-\int_{\mathbf K}H\circ F_{w_j}\,dm}
		{\nu(\mathbf K_{s_j})^{1/p_c}}.
		\]
		Dividing by $\E(H_{s_j}\circ F_v)^{1/p_c}$, we obtain
		\begin{equation}\label{eq:normalized-limit}
			\begin{aligned}
				H_{w_j}
				&=\frac{H_{s_j}\circ F_v-\int_{\mathbf K}H_{s_j}\circ F_v\,dm}
				{\E(H_{s_j}\circ F_v)^{1/p_c}}\\
				&\longrightarrow
				H_\infty:=\frac{H_0-\int_{\mathbf K}H_0\,dm}{\E(H_0)^{1/p_c}}
				\quad\text{in }\F\text{ and uniformly on }\mathbf K .
			\end{aligned}
		\end{equation}
		In particular, $\E(H_\infty)=1$ and $H_\infty$ is harmonic in
		$\mathbf K\setminus\partial\mathbf Q$.
		
		\par\smallskip
		\noindent\emph{Step 4.}\enspace
		By \eqref{eq:normalized-density} and \cite[(3.4)]{WWZ},
		\[
		\begin{aligned}
			\|\mu_{w_j}-\Gamma[H_\infty]\|_{\mathcal M(\mathbf K)}
			&\le\|\mu_{w_j}-\nu_{w_j}\|_{\mathcal M(\mathbf K)}
			+\|\Gamma[H_{w_j}]-\Gamma[H_\infty]\|_{\mathcal M(\mathbf K)}\\
			&\le\|\mu_{w_j}-\nu_{w_j}\|_{\mathcal M(\mathbf K)}
			+2p_c\,\E(H_{w_j}-H_\infty)^{1/p_c}\longrightarrow0 .
		\end{aligned}
		\]
		By Lemma~\ref{lem:metric-compactness}, passing to a further subsequence,
		\[
		d_{w_j}\longrightarrow d_\infty\quad\text{uniformly on }\mathbf K^2,
		\qquad d_\infty\sim_{\mathrm{qs}}|\cdot|,\qquad \diam_{d_\infty}\mathbf K=1 .
		\]
		Fix $x\in\mathbf K$ and $0<r\le1$. For all large $j$,
		\[
		B_{d_{w_j}}(x,r/2)\subset B_{d_\infty}(x,r)
		\subset B_{d_{w_j}}(x,2r).
		\]
		Using \eqref{eq:cell-regularity} and $\mu_{w_j}(\mathbf K)=1$
		when $2r>1$, we obtain
		\[
		\begin{aligned}
			r^{p_c}
			&\lesssim\liminf_j\mu_{w_j}(B_{d_{w_j}}(x,r/2))
			\le\lim_j\mu_{w_j}(B_{d_\infty}(x,r))\\
			&=\Gamma[H_\infty](B_{d_\infty}(x,r))
			\le\limsup_j\mu_{w_j}(B_{d_{w_j}}(x,2r))
			\lesssim r^{p_c}.
		\end{aligned}
		\]This completes the proof.
	\end{proof}

	\newpage
	
	\section{Area bounds and local coordinates}\label{sec:area-bounds}
	
	\subsection{Area and oscillation estimates}\label{sec:area-estimates}
	
	Let $h\in\F\cap C(\mathbf K)$ be harmonic in $\mathbf K\cap\mathbf Q^\circ$.
	We recall the flux definition of the conjugate from \cite[Section~1 and Definition~6.1]{WWZ}.
	Let $e=[x,y]$ be a side of $\mathbf Q_w\Subset\mathbf Q^\circ$ and
	$\vec e=\overrightarrow{xy}$. For functions of finite energy on $\mathbf K_w$, put
	\[
	\E_{\mathbf K_w}(h;\varphi)=\E(h\circ F_w;\varphi\circ F_w).
	\]
	For both orientations of $e$ use the same cutoffs $\eta^w_{e,k}$
	from \cite[Lemma~4.8]{WWZ}. In particular, $0\le\eta^w_{e,k}\le1$ and
	\[
	\supp\eta^w_{e,k}\cap\partial\mathbf Q_w\subset e\setminus\{x,y\},
	\qquad
	\eta^w_{e,k}((1-t)x+ty)=1
	\quad\text{for }3^{-k}\le t\le1-3^{-k}.
	\]
	Set $\operatorname{sgn}(\vec e,\partial\mathbf Q_w)=1$ if $\vec e$
	follows $\partial\mathbf Q_w$ counterclockwise and $-1$ otherwise.
	The oriented flux of $h$ across $\vec e$ is
	\[
	\mathcal I_{\mathbf K_w}(h;\vec e)
	=\operatorname{sgn}(\vec e,\partial\mathbf Q_w)
	\lim_{k\to\infty}\E_{\mathbf K_w}(h;\eta^w_{e,k}).
	\]
	By \cite[Proposition~6.2]{WWZ}, the limit exists and is independent
	of the choice of cutoffs satisfying the hypotheses of that proposition.
	A conjugate of $h$ is a continuous function $\psi_h$ on
	$\mathbf K\cap\mathbf Q^\circ$ satisfying
	\[
	\psi_h(y)-\psi_h(x)=\mathcal I_{\mathbf K_w}(h;\overrightarrow{xy})
	\]
	for every such oriented side. By \cite[Theorem~1.2]{WWZ},
	$\psi_h$ exists and is unique up to an additive constant.
	We use the same definitions in cell coordinates.
	
	Assume that $(\mathbf K,|\cdot|)$ attains its Ahlfors regular conformal dimension.
	Take $H_\infty$ and $d_\infty$ as in the proof of
	Proposition~\ref{prop:harmonic-limit}. Fix a conjugate $\psi_{H_\infty}$ and set
	\[
	\Phi_\infty=(H_\infty,\psi_{H_\infty})\colon\mathbf Q^\circ\to\R^2,
	\]
	with the extensions across the holes described in the introduction.
	Taking $w=\emptyset$ in \eqref{eq:restriction} gives
	$\Gamma[H_\infty](\partial\mathbf Q)=0$.
	
	For $\mu\in\mathcal M(\mathbf K)$ and a Borel map $\Phi$
	defined $|\mu|$-a.e.\ on $\mathbf K$ with values in $\R^2$,
	we have
	\[
	\int_{\R^2}\phi\,d(\Phi_*\mu)
	=\int_{\mathbf K}\phi\circ\Phi\,d\mu
	\qquad\text{for every }\phi\in C_c(\R^2).
	\]
	
	We write $\Leb^k$ for Lebesgue measure on $\R^k$.
	
	\begin{proposition}\label{prop:area-bound}
		$(\Phi_\infty)_*\Gamma[H_\infty]\le\Leb^2$.
	\end{proposition}
	
	\begin{proof}
		By \eqref{eq:normalized-limit}, the functions $H_{w_j}$ are harmonic
		in $\mathbf K\setminus\partial\mathbf Q$ and converge to $H_\infty$
		in $\F$ and uniformly on $\mathbf K$. Fix an interior grid vertex
		$v_0$. By translation invariance of $\Leb^2$, normalize the
		conjugates of \cite[Theorem~1.2]{WWZ} by
		$\psi_{H_{w_j}}(v_0)=\psi_{H_\infty}(v_0)=0$.
		It suffices to establish the uniform bound
		\begin{equation}\label{eq:rescaled-area-bound}
			(H_{w_j},\psi_{H_{w_j}})_*\Gamma[H_{w_j}]\le\Leb^2
			\qquad\text{for every }j.
		\end{equation}
		Indeed, by \eqref{eq:normalized-limit} and
		\cite[(3.4) and Lemma~7.10]{WWZ},
		\[
		\|\Gamma[H_{w_j}]-\Gamma[H_\infty]\|_{\mathcal M(\mathbf K)}\to0,\qquad
		\psi_{H_{w_j}}\to\psi_{H_\infty}
		\quad\text{locally uniformly in }\mathbf Q^\circ.
		\]
		For $0\le\phi\in C_c(\R^2)$, replacing $\Gamma[H_{w_j}]$ by
		$\Gamma[H_\infty]$ in the integral below costs at most
		$\|\phi\|_\infty\|\Gamma[H_{w_j}]-\Gamma[H_\infty]\|_{\mathcal M(\mathbf K)}$.
		Since $\Gamma[H_\infty](\partial\mathbf Q)=0$, dominated convergence gives
		\[
		\int\phi\,d((\Phi_\infty)_*\Gamma[H_\infty])
		=\lim_j\int\phi(H_{w_j},\psi_{H_{w_j}})\,d\Gamma[H_{w_j}]
		\le\int\phi\,d\Leb^2 .
		\]
		
		We prove \eqref{eq:rescaled-area-bound} in two steps.
		In Step~1 we determine the scaling of the conjugate.
		In Step~2 we apply the area bound for $(H,\psi_H)$
		and compute the Jacobian of the change of coordinates.
		\par\smallskip
		\noindent\emph{Step 1.}\enspace
		Fix $j$ and put $a=\E(H\circ F_{w_j})^{1/p_c}>0$ and
		$b=\int_{\mathbf K}H\circ F_{w_j}\,dm$, so that
		$H\circ F_{w_j}=aH_{w_j}+b$.
		Let $\vec e$ be an oriented side of $\mathbf Q_v\Subset\mathbf Q^\circ$
		and take $\eta^v_{e,k}$ as above.
		By \cite[Lemma~3.5(i)]{WWZ} and the definition of the cell energies,
		\[
		\begin{aligned}
			a^{p_c-1}\E_{\mathbf K_v}(H_{w_j};\eta^v_{e,k})
			=\E_{\mathbf K_v}(H\circ F_{w_j};\eta^v_{e,k})=\E(H\circ F_{w_jv};\eta^v_{e,k}\circ F_v)=\E_{\mathbf K_{w_jv}}(H;\eta^v_{e,k}\circ F_{w_j}^{-1}).
		\end{aligned}
		\]
		Since $F_{w_j}$ preserves orientation, taking
		$\eta^{w_jv}_{F_{w_j}(e),k}=\eta^v_{e,k}\circ F_{w_j}^{-1}$
		and letting $k\to\infty$ in the definition of the flux gives
		\[
		a^{p_c-1}\mathcal I_{\mathbf K_v}(H_{w_j};\vec e)
		=\mathcal I_{\mathbf K_{w_jv}}(H;F_{w_j}\vec e).
		\]
		Put $c=\psi_H(F_{w_j}(v_0))$. By uniqueness in
		\cite[Theorem~1.2]{WWZ},
		\[
		\psi_{H_{w_j}}(x)=\frac{\psi_H(F_{w_j}(x))-c}{a^{p_c-1}}
		\qquad\text{for }x\in\mathbf K\setminus\partial\mathbf Q.
		\]
		
		\par\smallskip
		\noindent\emph{Step 2.}\enspace
		By \cite[Theorem~1.5(iv)]{WWZ},
		$(H,\psi_H)_*\Gamma[H]\le\Leb^2$.
		Thus, for every $0\le\phi\in C_c(\R^2)$,
		\eqref{eq:normalized-cell-function} and \eqref{eq:restriction} give
		\[
		\begin{aligned}
			\int\phi(H_{w_j},\psi_{H_{w_j}})\,d\Gamma[H_{w_j}]
			&=\frac1{a^{p_c}}\int_{\mathbf K_{w_j}}
			\phi\left(\frac{H(z)-b}{a},
			\frac{\psi_H(z)-c}{a^{p_c-1}}\right)
			\,d\Gamma[H](z)\\
			&\le\frac1{a^{p_c}}\int_{\R^2}
			\phi\left(\frac{s-b}{a},
			\frac{t-c}{a^{p_c-1}}\right)\,ds\,dt\\
			&=\int_{\R^2}\phi\,d\Leb^2.
		\end{aligned}
		\]
		The last equality follows from $s=au+b$ and $t=a^{p_c-1}v+c$,
		so that $ds\,dt=a^{p_c}\,du\,dv$.
		This proves \eqref{eq:rescaled-area-bound}.
		
	\end{proof}
	
	The local estimates in \eqref{eq:pair-local} take the following form
	in the metric $d_\infty$. For $x\in\mathbf K\setminus\partial\mathbf Q$
	and $0<r\le c\,\dist_{d_\infty}(x,\partial\mathbf Q)$ with $c>0$
	sufficiently small,
	\begin{equation}\label{eq:pair-infty}
		\osc_{B_{d_\infty}(x,r)}H_\infty\lesssim r,\qquad
		\osc_{B_{d_\infty}(x,r)}\psi_{H_\infty}\lesssim r^{p_c-1}.
	\end{equation}
	Indeed, choose $c$ so that $c\eta(2\Lambda_0)<1$. For
	$y\in B_{d_\infty}(x,r)\setminus\{x\}$, quasisymmetry gives
	\[
	B(x,2\Lambda_0|x-y|)
	\subset B_{d_\infty}(x,\eta(2\Lambda_0)r)
	\Subset\mathbf K\setminus\partial\mathbf Q.
	\]
	Applying \eqref{eq:pair-local} to $B(x,2|x-y|)$ and using the
	Ahlfors $p_c$-regularity of $\Gamma[H_\infty]$ gives
	\[
	|H_\infty(x)-H_\infty(y)|\lesssim r,\qquad
	|\psi_{H_\infty}(x)-\psi_{H_\infty}(y)|\lesssim r^{p_c-1}.
	\]
	This proves \eqref{eq:pair-infty}.
	
	\begin{proposition}\label{prop:local-lightness}
		\begin{enumerate}
			\item[\textup{(i)}]
			There exists $c_0>0$ such that if a continuum
			$\mathcal C\subset\mathbf K\setminus\partial\mathbf Q$ satisfies
			$\diam_{d_\infty}\mathcal C
			\le c_0\,\dist_{d_\infty}(\mathcal C,\partial\mathbf Q)$, then
			\begin{equation}\label{eq:osc-lower}
				\diam_{d_\infty}\mathcal C\lesssim\osc_{\mathcal C}H_\infty.
			\end{equation}
			
			\item[\textup{(ii)}]
			For every $y\in\R^2$,
			\begin{equation}\label{eq:fiber-finite}
				\#\bigl(\mathbf K\cap\mathbf Q^\circ\cap\Phi_\infty^{-1}(y)\bigr)
				\lesssim1.
			\end{equation}
		\end{enumerate}
	\end{proposition}
	
	\begin{proof}
		We first bound the number of disjoint balls of radius $r$
		with centers in a compact set $E\subset\mathbf K\cap\mathbf Q^\circ$.
		In \textup{(i)} we take $E=\mathcal C$ and use connectedness to
		obtain a lower bound for this number. In \textup{(ii)} we take
		$E$ to be a finite subset of a single fiber of $\Phi_\infty$.
		
		Let $0<c<1$ be as in \eqref{eq:pair-infty} and take
		$0<r\le c\,\dist_{d_\infty}(E,\partial\mathbf Q)$.
		Suppose that the balls $B_{d_\infty}(x_k,r)$, $1\le k\le N$,
		are pairwise disjoint and $x_k\in E$ for every $k$.
		Denote their union by $A$. By Proposition~\ref{prop:harmonic-limit},
		\[
		Nr^{p_c}\lesssim\Gamma[H_\infty](A).
		\]
		Since $\Phi_\infty(A)$ lies in the rectangle determined by
		the ranges of $H_\infty$ and $\psi_{H_\infty}$ on $A$,
		Proposition~\ref{prop:area-bound} gives
		\[
		\Gamma[H_\infty](A)
		\le\osc_A H_\infty\,\osc_A\psi_{H_\infty}.
		\]
		By \eqref{eq:pair-infty}, on each ball the two coordinates
		differ from their values at its center by at most $Cr$ and
		$Cr^{p_c-1}$, respectively. Since all the centers lie in $E$,
		\[
		Nr^{p_c}\lesssim
		\bigl(\osc_E H_\infty+r\bigr)
		\bigl(\osc_E\psi_{H_\infty}+r^{p_c-1}\bigr).
		\]
		
		\par\smallskip
		\noindent\textup{(i)}\enspace
		Fix $0<c_0<c/3$ and let $\mathcal C$ satisfy the hypothesis
		of \textup{(i)}. Put $D=\diam_{d_\infty}\mathcal C$.
		We may assume $D>0$. Choose $z_0,z'\in\mathcal C$ with
		$d_\infty(z_0,z')=D$. Since $\mathcal C$ is connected,
		\[
		\{d_\infty(z_0,z):z\in\mathcal C\}=[0,D].
		\]
		For $0<r<D/3$, choose $z_k\in\mathcal C$ with
		$d_\infty(z_0,z_k)=3kr$ for $0\le k\le\lfloor D/(3r)\rfloor$.
		Then $d_\infty(z_j,z_k)\ge3|j-k|r$, so the balls
		$B_{d_\infty}(z_k,r)$ are pairwise disjoint and their number
		is at least $D/(3r)$.
		
		Since $\mathcal C\subset B_{d_\infty}(z_0,2D)$ and
		$2D\le c\,\dist_{d_\infty}(z_0,\partial\mathbf Q)$,
		\eqref{eq:pair-infty} gives
		$\osc_{\mathcal C}\psi_{H_\infty}\lesssim D^{p_c-1}$.
		The estimate above with $E=\mathcal C$ now yields
		\[
		D r^{p_c-1}
		\le C\bigl(\osc_{\mathcal C}H_\infty+r\bigr)D^{p_c-1}.
		\]
		Taking $r=\delta D$ and dividing by $D^{p_c-1}$, we obtain
		\[
		\delta^{p_c-1}\bigl(1-C\delta^{2-p_c}\bigr)D
		\le C\osc_{\mathcal C}H_\infty.
		\]
		Since $p_c<2$, we can fix $0<\delta<1/3$ such that
		$C\delta^{2-p_c}\le1/2$. This proves \eqref{eq:osc-lower}.
		
		\par\smallskip
		\noindent\textup{(ii)}\enspace
		Fix $y\in\R^2$ and let $E$ be any nonempty finite subset of
		$\mathbf K\cap\mathbf Q^\circ\cap\Phi_\infty^{-1}(y)$.
		Choose $r>0$ so small that the balls of radius $r$ centered at
		the points of $E$ are pairwise disjoint and
		$r\le c\,\dist_{d_\infty}(E,\partial\mathbf Q)$.
		Since $\Phi_\infty$ is constant on $E$, we have
		$\osc_E H_\infty=\osc_E\psi_{H_\infty}=0$.
		Applying the initial estimate with $N=\#E$, we obtain
		\[
		(\#E)\,r^{p_c}\lesssim r\,r^{p_c-1}=r^{p_c}.
		\]
		Thus $\#E\lesssim1$ uniformly in $E$ and $y$.
		This proves \eqref{eq:fiber-finite}.
	\end{proof}

	\subsection{Fibers and local coordinates}\label{sec:fibers}
	
	A grid rectangle is an axis-parallel rectangle whose vertices belong
	to $3^{-n}\mathbb Z^2$ for some $n\ge0$. Its sides may cross holes.
	For every open grid rectangle $\Omega\Subset\mathbf Q^\circ$,
	\cite[Lemma~9.1]{WWZ} applied to $0,H_\infty$ gives
	\begin{equation}\label{eq:degree-infty}
		(\Phi_\infty)_*(\Gamma[H_\infty]|_\Omega)
		=\deg(\Phi_\infty,\Omega,\cdot)\,\Leb^2
		\quad\text{on }\R^2\setminus\Phi_\infty(\partial\Omega).
	\end{equation}
	
	\begin{lemma}\label{lem:local-degree}
		\begin{enumerate}
			\item[\textup{(i)}]
			For every $y\in\Phi_\infty(\mathbf K\cap\mathbf Q^\circ)$,
			the fiber $\Phi_\infty^{-1}(y)\cap\mathbf Q^\circ$ either
			consists of a single point of $\mathbf K$ or is contained
			in a single closed hole.
			
			\item[\textup{(ii)}]
			For every $z\in\mathbf K\cap\mathbf Q^\circ$ there exist
			an open grid rectangle $\Omega\Subset\mathbf Q^\circ$ containing
			$z$ and a bounded open rectangle $V$ containing $\Phi_\infty(z)$
			such that $V\cap\Phi_\infty(\partial\Omega)=\varnothing$ and
			\begin{equation}\label{eq:degree-one}
				\deg(\Phi_\infty,\Omega,y)=1
				\qquad\text{for every }y\in V.
			\end{equation}
		\end{enumerate}
	\end{lemma}
	
	\begin{proof}
		Fix $z\in\mathbf K\cap\mathbf Q^\circ$ and put $y=\Phi_\infty(z)$.
		For the fiber $F=\Phi_\infty^{-1}(y)\cap\mathbf Q^\circ$,
		\eqref{eq:fiber-finite} gives
		\[
		1\le\#(F\cap\mathbf K)\lesssim1.
		\]
		Let $\mathbf O'$ be a hole. By the maximum principle and the
		connectedness of $\partial\mathbf O'$,
		\[
		H_\infty(\overline{\mathbf O'})
		=\bigl[\min_{\partial\mathbf O'}H_\infty,
		\max_{\partial\mathbf O'}H_\infty\bigr]
		=H_\infty(\partial\mathbf O').
		\]
		Since $\psi_{H_\infty}$ is constant on $\overline{\mathbf O'}$,
		we have $\Phi_\infty(\overline{\mathbf O'})
		=\Phi_\infty(\partial\mathbf O')$.
		Thus every closed hole meeting $F$ contains a point of
		$F\cap\mathbf K$ on its boundary. The closed holes are pairwise
		disjoint, so only finitely many meet $F$.
		
		Let $C_1,\ldots,C_N$ be these closed holes and the singletons
		$\{x\}$ for the points $x\in F$ outside all closed holes. Then
		\[
		F\subseteq\bigcup_{k=1}^N C_k,\qquad
		C_k\cap F\cap\mathbf K\ne\varnothing
		\quad\text{for }1\le k\le N.
		\]
		It suffices to find pairwise disjoint open grid rectangles
		$\Omega_k\Subset\mathbf Q^\circ$ with $C_k\subset\Omega_k$ such that
		\[
		N\le\sum_{k=1}^N\deg(\Phi_\infty,\Omega_k,y)\le1.
		\]
		Indeed, $N=1$ would give $z\in F\subseteq C_1$ and
		$\deg(\Phi_\infty,\Omega_1,y)=1$. Since $F\subset\Omega_1$,
		$y\notin\Phi_\infty(\partial\Omega_1)$, so the degree would
		remain one in a neighborhood of $y$.
		
		In Step~1 we choose the rectangles and use
		Proposition~\ref{prop:area-bound} to prove the upper bound.
		In Step~2 we prove that each degree is positive.
		
		\par\smallskip
		\noindent\emph{Step 1.}\enspace
		Each $C_k$ is a point or a closed square with sides parallel
		to the axes. Since the $C_k$ are pairwise disjoint compact
		subsets of $\mathbf Q^\circ$, a sufficiently fine triadic grid
		gives open rectangles $\Omega_k$ with
		\[
		C_k\subset\Omega_k\Subset\mathbf Q^\circ,\qquad
		\overline{\Omega_k}\cap\overline{\Omega_l}=\varnothing
		\quad\text{for }k\ne l.
		\]
		Thus $F\cap\partial\Omega_k=\varnothing$ for every $k$.
		By compactness of the boundary images, we may choose a bounded
		open rectangle $V$ containing $y$ such that
		\[
		V\cap\bigcup_{k=1}^N\Phi_\infty(\partial\Omega_k)=\varnothing.
		\]
		For each $k$ the degree is constant on $V$. By \eqref{eq:degree-infty},
		\[
		\deg(\Phi_\infty,\Omega_k,y)\Leb^2(V)
		=\Gamma[H_\infty]\bigl(\Omega_k\cap\Phi_\infty^{-1}(V)\bigr).
		\]
		Summing over the disjoint $\Omega_k$ and applying
		Proposition~\ref{prop:area-bound}, we obtain
		\[
		\Leb^2(V)\sum_{k=1}^N\deg(\Phi_\infty,\Omega_k,y)
		\le\Gamma[H_\infty]\bigl(\Phi_\infty^{-1}(V)\bigr)
		\le\Leb^2(V).
		\]
		Since $\Leb^2(V)>0$, the sum is at most one.
		
		The same calculation for a single open grid rectangle
		$\Omega\Subset\mathbf Q^\circ$ gives
		$0\le\deg(\Phi_\infty,\Omega,y')\le1$ whenever
		$y'\notin\Phi_\infty(\partial\Omega)$. Since the degree is an integer,
		\begin{equation}\label{eq:degree-range}
			\deg(\Phi_\infty,\Omega,y')\in\{0,1\}
			\qquad\text{for }y'\notin\Phi_\infty(\partial\Omega).
		\end{equation}
		
		\par\smallskip
		\noindent\emph{Step 2.}\enspace
		Fix $k$ and choose $x_k\in C_k\cap F\cap\mathbf K$.
		Since $x_k\in\Omega_k$ and $\Phi_\infty(x_k)=y\in V$,
		continuity gives $r_k>0$ with
		\[
		B_{d_\infty}(x_k,r_k)\subseteq\Omega_k\cap\Phi_\infty^{-1}(V).
		\]
		By Proposition~\ref{prop:harmonic-limit} and Step~1,
		\[
		0<\Gamma[H_\infty]\bigl(B_{d_\infty}(x_k,r_k)\bigr)
		\le\deg(\Phi_\infty,\Omega_k,y)\Leb^2(V).
		\]
		Hence each degree is one by \eqref{eq:degree-range}.
		It follows that $N=1$, and $\Omega_1,V$ satisfy \eqref{eq:degree-one}.
	\end{proof}
	
	For the rescalings in Section~\ref{sec:rescaling-stability}, let
	$P$ be a closed rectangle tiled by congruent grid squares
	$Q_k=a_k+[0,\rho]^2$, $1\le k\le M$. Put
	\[
	\mathbf K_P=\bigcup_{k=1}^M(a_k+\rho\mathbf K).
	\]
	The holes of $\mathbf K_P$ are the components of $P\setminus\mathbf K_P$.
	Let $d_h$ be a metric inducing the Euclidean topology on $\mathbf K_P$ and let
	$\nu$ be a finite positive Borel measure on $\mathbf K_P$.
	For $\Phi=(h,\psi_h)\in C(P^\circ,\R^2)$ we take the harmonic
	extension of $h$ and the constant extension of $\psi_h$ across each hole.
	
	Fix $0<c<1$. For $x\in\mathbf K_P\cap P^\circ$ and
	$0<r\le c\,\dist_{d_h}(x,\mathbf K_P\cap\partial P)$, we assume that
	\begin{equation}\label{eq:packing-data}
		\begin{gathered}
			\Phi_*(\nu|_{P^\circ})\le\Leb^2,\qquad
			\nu(B_{d_h}(x,r))\asymp r^{p_c},\\
			\osc_{B_{d_h}(x,r)}h\lesssim r,\qquad
			\osc_{B_{d_h}(x,r)}\psi_h\lesssim r^{p_c-1}.
		\end{gathered}
	\end{equation}
	We also consider the degree identity on open grid rectangles
	$\Omega\Subset P^\circ$,
	\begin{equation}\label{eq:local-degree}
		\Phi_*(\nu|_\Omega)=\deg(\Phi,\Omega,\cdot)\,\Leb^2
		\quad\text{on }\R^2\setminus\Phi(\partial\Omega).
	\end{equation}
	
	\begin{remark}
		Under \eqref{eq:packing-data}, the proof of
		Proposition~\ref{prop:local-lightness} gives
		\eqref{eq:osc-lower} and \eqref{eq:fiber-finite} on $\mathbf K_P$
		with $h,d_h,\Phi$ in place of $H_\infty,d_\infty,\Phi_\infty$
		and $\mathbf K_P\cap\partial P$ in place of $\partial\mathbf Q$.
		
		For each hole $\mathbf O'$, the maximum principle and the
		constancy of $\psi_h$ on $\overline{\mathbf O'}$ give
		$\Phi(\overline{\mathbf O'})=\Phi(\partial\mathbf O')$.
		Since the closed holes are pairwise disjoint, the proof of
		Lemma~\ref{lem:local-degree} applies to $\Phi$ on $P^\circ$
		if \eqref{eq:local-degree} also holds.
	\end{remark}
	
	\begin{proposition}\label{cor:vertical-intervals}
		Assume \eqref{eq:packing-data} and \eqref{eq:local-degree}.
		For $z\in\mathbf K_P\cap P^\circ$, choose $\Omega$ and
		$V=I\times J$ as in Lemma~\ref{lem:local-degree}\textup{(ii)}
		for $\Phi$ on $P^\circ$. Put $O=\Omega\cap\Phi^{-1}(V)$.
		\begin{enumerate}
			\item[\textup{(i)}]
			The map $\Phi\colon O\to V$ is proper and onto, and
			\begin{equation}\label{eq:chart}
				\Phi_*(\nu|_O)=\Leb^2|_V.
			\end{equation}
			
			\item[\textup{(ii)}]
			If $w\in C(P^\circ)$ is constant on each closed hole,
			then there exists $W\in C(V)$ such that $w=W\circ\Phi$ on $O$.
			
			\item[\textup{(iii)}]
			Suppose in addition that $h$ increases strictly along both
			arcs of each hole boundary from its minimum to its maximum.
			For every $s\in I$ and every nondegenerate interval $J_0\subseteq J$,
			\[
			\bigl(\{s\}\times J_0\bigr)\cap\Phi(O\setminus\mathbf K_P)
			\ne\varnothing.
			\]
		\end{enumerate}
	\end{proposition}
	
	\begin{proof}
		\textup{(i)}\enspace
		Since $V\cap\Phi(\partial\Omega)=\varnothing$, for every compact
		set $A\subset V$ the set
		\[
		O\cap\Phi^{-1}(A)=\overline\Omega\cap\Phi^{-1}(A)
		\]
		is compact. Thus $\Phi\colon O\to V$ is proper.
		For every $y\in V$, $\deg(\Phi,\Omega,y)=1$, so $y$ has a
		preimage in $\Omega$. Hence $\Phi(O)=V$.
		For every Borel set $A\subseteq V$, \eqref{eq:local-degree} gives
		\[
		\nu\bigl(O\cap\Phi^{-1}(A)\bigr)
		=\int_A\deg(\Phi,\Omega,y)\,d\Leb^2(y)
		=\Leb^2(A).
		\]
		This proves \eqref{eq:chart}.
		
		\par\smallskip
		\noindent\textup{(ii)}\enspace
		By \textup{(i)} and the preceding remark,
		\[
		V=\Phi(O)\subseteq\Phi(P^\circ)=\Phi(\mathbf K_P\cap P^\circ).
		\]
		Fix $y\in V$. By Lemma~\ref{lem:local-degree}\textup{(i)},
		$O\cap\Phi^{-1}(y)$ is either a singleton or contained in
		a single closed hole. In both cases $w$ is constant on this set.
		We may therefore define
		\[
		W(y)=w(x)\qquad\text{for any }x\in O\cap\Phi^{-1}(y).
		\]
		Then $w=W\circ\Phi$ on $O$. For every closed set $A\subseteq\R$,
		\[
		W^{-1}(A)=\Phi\bigl(O\cap w^{-1}(A)\bigr).
		\]
		Since $\Phi\colon O\to V$ is proper, it maps closed sets in $O$
		to closed sets in $V$. Thus $W^{-1}(A)$ is closed in $V$ and
		$W\in C(V)$.
		
		\par\smallskip
		\noindent\textup{(iii)}\enspace
		It suffices to consider nondegenerate closed intervals, since
		every nondegenerate interval contains one.
		Suppose that for some $s\in I$ and $[a,b]\subset J$ with $a<b$,
		\[
		\bigl(\{s\}\times[a,b]\bigr)\cap\Phi(O\setminus\mathbf K_P)
		=\varnothing.
		\]
		Put $F=O\cap\Phi^{-1}(\{s\}\times[a,b])$.
		By \textup{(i)} and our assumption, $F$ is compact and
		\[
		F\subseteq\mathbf K_P,\qquad
		\Phi(F)=\{s\}\times[a,b],\qquad h|_F=s.
		\]
		In Step~1 we prove that $\Phi|_F$ is one-to-one.
		In Step~2 we use its inverse to find a nondegenerate continuum
		$C\subseteq F$ to which \eqref{eq:osc-lower} applies.
		This gives a contradiction since $\osc_C h=0$.
		
		\par\smallskip
		\noindent\emph{Step 1.}\enspace
		Suppose that $x,x'\in F$ are distinct and $\Phi(x)=\Phi(x')$.
		By Lemma~\ref{lem:local-degree}\textup{(i)}, both points lie on
		the boundary of the same hole $\mathbf O'$.
		Strict monotonicity on the two arcs gives a unique minimum and
		a unique maximum. Since $h(x)=h(x')=s$, we have
		\[
		\min_{\partial\mathbf O'}h<s<\max_{\partial\mathbf O'}h.
		\]
		Choose $r>0$ with $\widetilde B(x,r)\subset O$.
		On the arc through $x$, choose points $x_-,x_+$ in this ball
		on opposite sides of $x$ such that $h(x_-)<s<h(x_+)$.
		By continuity there exist $p,q\in\widetilde B(x,r)\cap\mathbf O'$
		with $h(p)<s<h(q)$. Since this intersection is convex,
		some $u\in[p,q]$ satisfies $h(u)=s$. The constancy of $\psi_h$
		on $\overline{\mathbf O'}$ gives
		\[
		\Phi(u)=(s,\psi_h(x))=\Phi(x)\in\{s\}\times[a,b].
		\]
		Thus $u\in F\cap\mathbf O'$, contrary to $F\subseteq\mathbf K_P$.
		
		\par\smallskip
		\noindent\emph{Step 2.}\enspace
		Since $F$ is compact, the continuous bijection
		$\Phi|_F\colon F\to\{s\}\times[a,b]$ is a homeomorphism.
		Let $\gamma(t)=(\Phi|_F)^{-1}(s,t)$ for $a\le t\le b$.
		As $F\subseteq\mathbf K_P\cap P^\circ$,
		$\dist_{d_h}(F,\mathbf K_P\cap\partial P)>0$.
		By continuity of $\gamma$ at $a$, choose $a<t_0<b$ such that
		$C=\gamma([a,t_0])$ satisfies
		\[
		\diam_{d_h}C
		\le c_0\,\dist_{d_h}(F,\mathbf K_P\cap\partial P)
		\le c_0\,\dist_{d_h}(C,\mathbf K_P\cap\partial P).
		\]
		Since $\gamma$ is continuous and injective, $C$ is a nondegenerate
		continuum. By \eqref{eq:osc-lower} and the preceding remark,
		\[
		0<\diam_{d_h}C\lesssim\osc_C h=0,
		\]
		a contradiction.
	\end{proof}

	\newpage
	
	\section{Rescaling at the fixed vertex}\label{sec:rescaling-stability}
	
	\subsection{The fixed vertex and the normalizations}\label{sec:oscillation}
	
	By \cite[Theorem~1.5(ii)]{WWZ}, $H$ is nondecreasing along both
	arcs of each hole boundary from a minimum point to a maximum point.
	To choose $v_\ast$ as in the introduction, we first prove strict
	monotonicity for $H_\infty$.
	
	\begin{proposition}\label{prop:hole-boundary-monotonicity}
		For each $w\in\mathcal W_\ast$, let $x_-$ and $x_+$ be a minimum
		point and a maximum point of $H_\infty$ on $\partial\mathbf O_w$,
		respectively. Then $H_\infty$ increases strictly along both arcs
		of $\partial\mathbf O_w$ from $x_-$ to $x_+$.
	\end{proposition}
	
	\begin{proof}
		For each $j$, $F_{w_j}(\mathbf O_w)$ is a hole and, by
		\eqref{eq:normalized-cell-function},
		\[
		H_{w_j}
		=\frac{H\circ F_{w_j}-\int_{\mathbf K}H\circ F_{w_j}\,dm}
		{\nu(\mathbf K_{w_j})^{1/p_c}}.
		\]
		Thus $H_{w_j}$ is nondecreasing along both arcs of
		$\partial\mathbf O_w$ from a minimum point to a maximum point.
		In particular, for every $s\in\R$, the set
		$\partial\mathbf O_w\cap\{H_{w_j}>s\}$ is connected whenever
		it is nonempty.
		
		We first show that $\osc_J H_\infty>0$ for every nondegenerate
		closed subarc $J$ of $\partial\mathbf O_w$.
		Since $\dist_{d_\infty}(J,\partial\mathbf Q)>0$, choose a
		nondegenerate closed subarc $C\subset J$ such that
		\[
		\diam_{d_\infty}C
		\le c_0\,\dist_{d_\infty}(J,\partial\mathbf Q)
		\le c_0\,\dist_{d_\infty}(C,\partial\mathbf Q).
		\]
		By \eqref{eq:osc-lower},
		\[
		0<\diam_{d_\infty}C
		\lesssim\osc_C H_\infty\le\osc_J H_\infty.
		\]
		In particular, $x_-\ne x_+$.
		
		It therefore suffices to prove that $H_\infty$ is nondecreasing
		along both arcs from $x_-$ to $x_+$. Indeed, equality at two
		distinct points on either arc would then give a nondegenerate
		subarc of zero oscillation.
		
		Fix one of the arcs and let $y,z$ be distinct interior points
		in this order from $x_-$ to $x_+$. Since $y$ and $x_+$ lie in
		different components of $\partial\mathbf O_w\setminus\{x_-,z\}$,
		every connected subset of $\partial\mathbf O_w$ containing
		$y$ and $x_+$ meets $\{x_-,z\}$.
		
		Fix $j$ and take $s<\min\{H_{w_j}(y),H_{w_j}(x_+)\}$.
		Then $\partial\mathbf O_w\cap\{H_{w_j}>s\}$ is connected
		and contains $y$ and $x_+$. Hence
		\[
		\max\{H_{w_j}(x_-),H_{w_j}(z)\}>s.
		\]
		Letting $s\uparrow\min\{H_{w_j}(y),H_{w_j}(x_+)\}$, we obtain
		\[
		\min\{H_{w_j}(y),H_{w_j}(x_+)\}
		\le\max\{H_{w_j}(x_-),H_{w_j}(z)\}.
		\]
		Passing to the limit by \eqref{eq:normalized-limit} and using
		the choice of $x_-$ and $x_+$, we conclude that
		\[
		H_\infty(y)
		=\min\{H_\infty(y),H_\infty(x_+)\}
		\le\max\{H_\infty(x_-),H_\infty(z)\}
		=H_\infty(z).
		\]
		Thus $H_\infty$ is nondecreasing, and hence strictly increasing,
		along both arcs from $x_-$ to $x_+$.
	\end{proof}
	
	By Proposition~\ref{prop:hole-boundary-monotonicity}, the minimum
	and maximum of $H_\infty$ on $\partial\mathbf O$ are each attained
	at a single point. Choose a triadic $t_\ast\in(1/3,2/3)$ so that
	$v_\ast=(1/3,t_\ast)$ is distinct from both points.
	Then $H_\infty(1/3,\cdot)$ is strictly monotone on some interval
	$[t_\ast-\varepsilon,t_\ast+\varepsilon]\subset(1/3,2/3)$.
	Changing the signs of $H_\infty$ and $\psi_{H_\infty}$ together
	if necessary, we may assume that the trace is strictly increasing.
	Normalize $\psi_{H_\infty}(v_\ast)=0$.
	
	Choose $r_0=3^{-n_0}\le\varepsilon$ with $3^{n_0}t_\ast\in\mathbb Z$.
	Let $r_i=3^{-n_i}\downarrow0$ with $9r_i\le r_0$.
	As in the introduction, we normalize by the energy in $B(v_\ast,r_i)$.
	Since $\Gamma[H_\infty]$ has full support by
	Proposition~\ref{prop:harmonic-limit},
	\[
	\lambda_i:=\Gamma[H_\infty]\bigl(B(v_\ast,r_i)\bigr)^{1/p_c}>0.
	\]
	
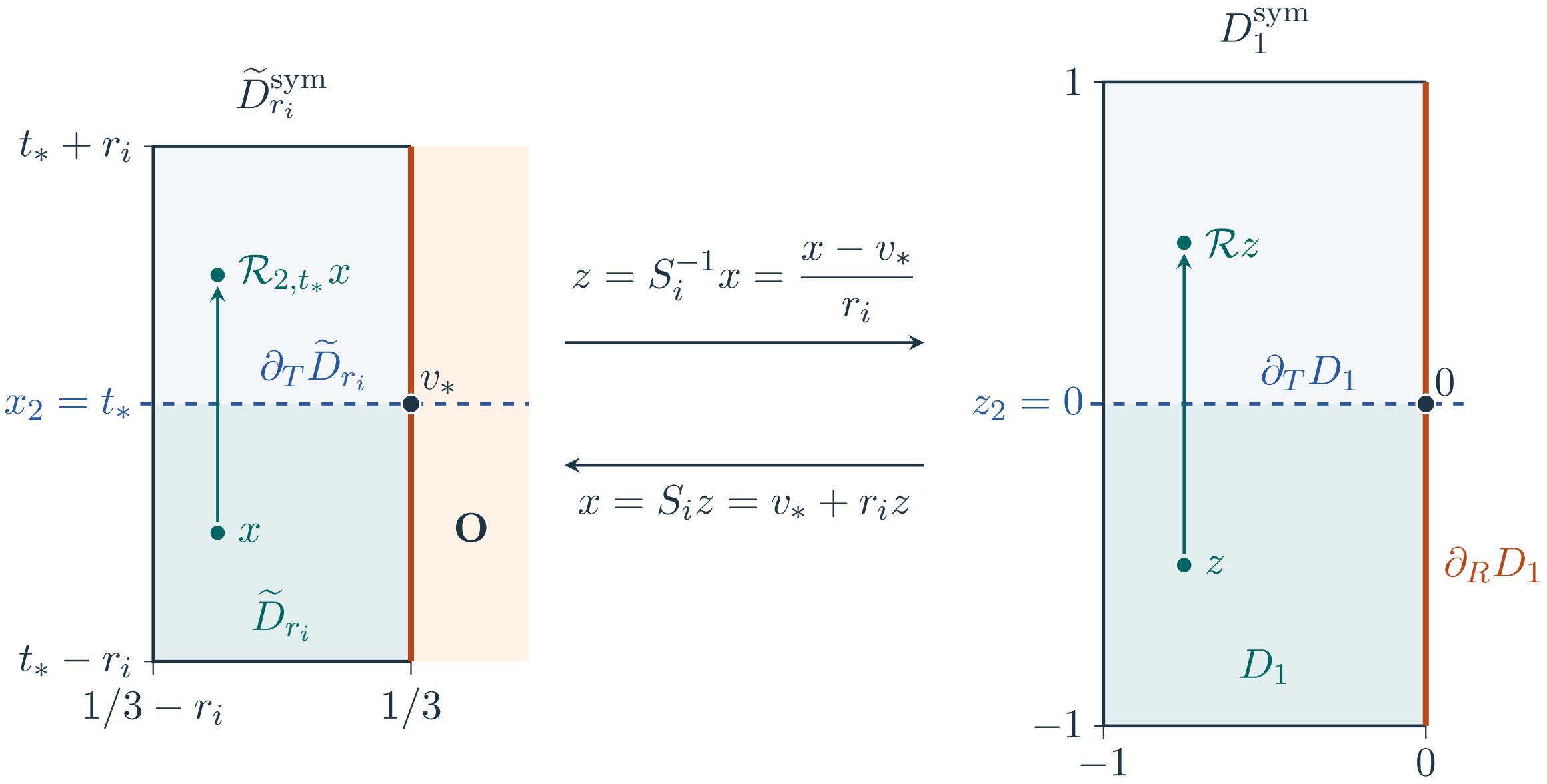
\begin{figure}[htbp]
		\centering
		\resizebox{.98\linewidth}{!}{%
			\begin{tikzpicture}[>=stealth,thick]
				\definecolor{scInk}{HTML}{1C3444}
				\definecolor{scTeal}{HTML}{006762}
				\definecolor{scBlue}{HTML}{2457A5}
				\definecolor{scWall}{HTML}{BA4819}
				\tikzset{
					every node/.style={inner sep=2pt},
					axisline/.style={scBlue,dashed,line width=.85pt},
					wall/.style={scWall,line width=1.6pt},
					point/.style={fill=scInk,draw=white,line width=.6pt}
				}
				\color{scInk}
				
				\fill[orange!10] (2.4,-2.4) rectangle (3.5,2.4);
				\fill[scTeal!11] (0,-2.4) rectangle (2.4,0);
				\fill[scBlue!5] (0,0) rectangle (2.4,2.4);
				\draw (2.4,2.4) -- (0,2.4) -- (0,-2.4) -- (2.4,-2.4);
				\draw[wall] (2.4,-2.4) -- (2.4,2.4);
				\draw[axisline] (-.12,0) -- (3.5,0);
				\node[left,scBlue] at (-.1,0) {$x_2=t_\ast$};
				\foreach \h in {-2.4,2.4}
				\draw[thin] (0,\h) -- ++(-.085,0);
				\foreach \u in {0,2.4}
				\draw[thin] (\u,-2.4) -- ++(0,-.125);
				\node[left] at (-.1,2.4) {$t_\ast+r_i$};
				\node[left] at (-.1,-2.4) {$t_\ast-r_i$};
				\node[below] at (0,-2.56) {$1/3-r_i$};
				\node[below] at (2.4,-2.56) {$1/3$};
				\filldraw[point] (2.4,0) circle (2.5pt)
				node[above right] {$v_\ast$};
				\node at (2.96,-1.15) {$\mathbf O$};
				\node[scTeal] at (1.2,-1.97) {$\widetilde D_{r_i}$};
				\node[scBlue,above] at (1.50,.04) {$\partial_T\widetilde D_{r_i}$};
				\node[above] at (1.2,2.58) {$\widetilde D_{r_i}^{\mathrm{sym}}$};
				\draw[scTeal,->] (.6,-1.1) -- (.6,1.095);
				\fill[scTeal] (.6,-1.2) circle (1.9pt)
				node[right=3pt] {$x$};
				\fill[scTeal] (.6,1.2) circle (1.9pt)
				node[right=3pt] {$\mathcal R_{2,t_\ast}x$};
				
				\draw[->] (3.83,.57) -- (7.18,.57)
				node[midway,above=3pt] {$z=S_i^{-1}x=\dfrac{x-v_\ast}{r_i}$};
				\draw[<-] (3.83,-.57) -- (7.18,-.57)
				node[midway,below=3pt] {$x=S_i z=v_\ast+r_i z$};
				
				\begin{scope}[shift={(8.85,0)}]
					\fill[scTeal!11] (0,-3) rectangle (3,0);
					\fill[scBlue!5] (0,0) rectangle (3,3);
					\draw (3,3) -- (0,3) -- (0,-3) -- (3,-3);
					\draw[wall] (3,-3) -- (3,3);
					\draw[axisline] (-.12,0) -- (3.35,0);
					\node[left,scBlue] at (-.1,0) {$z_2=0$};
					\foreach \h in {-3,3}
					\draw[thin] (0,\h) -- ++(-.085,0);
					\foreach \u in {0,3}
					\draw[thin] (\u,-3) -- ++(0,-.125);
					\node[left] at (-.1,3) {$1$};
					\node[left] at (-.1,-3) {$-1$};
					\node[below] at (0,-3.13) {$-1$};
					\node[below] at (3,-3.13) {$0$};
					\filldraw[point] (3,0) circle (2.5pt)
					node[above right] {$0$};
					\node[scBlue,above] at (1.92,.04) {$\partial_T D_1$};
					\node[scWall,right] at (3.08,-1.5) {$\partial_R D_1$};
					\node[scTeal] at (1.5,-2.45) {$D_1$};
					\node[above] at (1.5,3.18) {$D_1^{\mathrm{sym}}$};
					\draw[scTeal,->] (.75,-1.4) -- (.75,1.4);
					\fill[scTeal] (.75,-1.5) circle (1.9pt)
					node[right=3pt] {$z$};
					\fill[scTeal] (.75,1.5) circle (1.9pt)
					node[right=3pt] {$\mathcal R z$};
				\end{scope}
			\end{tikzpicture}%
		}
		\caption{Under $S_i^{-1}$, the sides
			$\partial_T\widetilde D_{r_i}$ and $\partial_R\widetilde D_{r_i}$
			map to $\partial_T D_1$ and $\partial_R D_1$, respectively.
			The two copies of $\mathbf K$ meet along
			$\partial_T D_1=[-1,0]\times\{0\}$, which contains $I_\delta$
			for $0<\delta<1/2$.}
		\label{fig:rescaled-comparison}
	\end{figure}

	Recall that $D_r=[-r,0]^2$ and $\mathcal R(z_1,z_2)=(z_1,-z_2)$.
	Write $D_r^{\mathrm{sym}}=D_r\cup\mathcal R D_r=[-r,0]\times[-r,r]$
	and put
	\[
	\widetilde D_r=v_\ast+D_r,\qquad
	\widetilde D_r^{\mathrm{sym}}=v_\ast+D_r^{\mathrm{sym}}.
	\]
	The map $S_i z=v_\ast+r_i z$ takes $D_1$ onto $\widetilde D_{r_i}$
	and satisfies $S_i\circ\mathcal R=\mathcal R_{2,t_\ast}\circ S_i$,
	as shown in Figure~\ref{fig:rescaled-comparison}.
	
	\begin{lemma}\label{lem:rescaled-cells}
		Let $a\in\{1,3,9\}$ and put $\tau_a(x)=a(x-(1,1))$ and
		$\mathbf K_{D_a}=\tau_a(\mathbf K)$.
		For every $i$, the squares $S_i(D_a)$ and $S_i(\mathcal R D_a)$
		are retained cell squares of side length $ar_i$, and
		\begin{equation}\label{eq:wall-geometry}
			S_i^{-1}(\mathbf K)\cap D_a^{\mathrm{sym}}
			=\mathbf K_{D_a}\cup\mathcal R\mathbf K_{D_a}
			=:\mathbf K_{D_a}^{\mathrm{sym}}.
		\end{equation}
	\end{lemma}
	
	\begin{proof}
		Write $ar_i=3^{-m}$. Since $ar_i\le r_0$, we have $m\ge n_0$
		and hence $3^m t_\ast\in\mathbb Z$. Thus
		$$
		S_i(D_a)=[1/3-ar_i,1/3]\times[t_\ast-ar_i,t_\ast]$$ and $$
		S_i(\mathcal R D_a)=[1/3-ar_i,1/3]\times[t_\ast,t_\ast+ar_i]
		$$
		are level-$m$ grid squares along the right side of the retained
		square $[0,1/3]\times[1/3,2/3]$. At each subdivision all three
		subsquares along the right side are retained. Hence both squares
		are retained.
		
		By self-similarity and reflection symmetry,
		\[
		S_i^{-1}(\mathbf K)\cap D_a=\mathbf K_{D_a},\qquad
		S_i^{-1}(\mathbf K)\cap\mathcal R D_a=\mathcal R\mathbf K_{D_a}.
		\]
		Taking the union gives \eqref{eq:wall-geometry}.
	\end{proof}
	
	By Lemma~\ref{lem:rescaled-cells}, we can rescale $\Phi_\infty$
	on the same set $\mathbf K_{D_9}^{\mathrm{sym}}$ for every $i$.
	For $z$ in this set, define
	\begin{equation}\label{eq:rescaling}
		\Phi_i(z)=\bigl(g_i(z),\psi_{g_i}(z)\bigr)
		=\left(
		\frac{H_\infty(S_i z)-H_\infty(v_\ast)}{\lambda_i},
		\frac{\psi_{H_\infty}(S_i z)}{\lambda_i^{p_c-1}}
		\right).
	\end{equation}
	Since $S_i(0)=v_\ast$ and $\psi_{H_\infty}(v_\ast)=0$, we have
	$\Phi_i(0)=(0,0)$. Denote the planar extension of $\Phi_i$ to
	$D_9^{\mathrm{sym}}$ by $\widetilde\Phi_i=(\widetilde g_i,\widetilde\psi_{g_i})$.
	
	We rescale $d_\infty$ by the same factor as $H_\infty$.
	For $z,z'\in\mathbf K_{D_9}^{\mathrm{sym}}$, put
	\[
	d_{g_i}(z,z')=\frac{d_\infty(S_i z,S_i z')}{\lambda_i}.
	\]
	
	For the reflected function $\widehat g_i=-g_i\circ\mathcal R$,
	we set $\psi_{\widehat g_i}=\psi_{g_i}\circ\mathcal R$.
	The corresponding metric is the pullback of $d_{g_i}$ by $\mathcal R$,
	that is, $d_{\widehat g_i}(z,z')=d_{g_i}(\mathcal R z,\mathcal R z')$.
	
	On $\mathbf K_{D_a}^{\mathrm{sym}}$ we add the energies of the two
	copies of $\mathbf K$. More precisely, let
	$\mathcal S_a=\{\tau_a,\mathcal R\circ\tau_a\}$.
	For $u\in C(\mathbf K_{D_a}^{\mathrm{sym}})$ with $u\circ S\in\F$
	for both $S\in\mathcal S_a$, put
	\[
	\E_a(u)=\sum_{S\in\mathcal S_a}\E(u\circ S),\qquad
	\Gamma_a[u]=\sum_{S\in\mathcal S_a}S_*\Gamma[u\circ S].
	\]
	For $Q'=S\mathbf Q$ write $\mathbf K_{Q'}=S\mathbf K$ and denote
	the corresponding summands by $\E_{\mathbf K_{Q'}}(u)$ and
	$\Gamma_{\mathbf K_{Q'}}[u]$. We define $\E_a(u;v)$ and
	$\Gamma_a(u;v)$ by first variation as in Section~\ref{cutoff}.
	
	\begin{lemma}\label{lem:rescaled-measures}
		Let $a\in\{1,3,9\}$. For every $u$ of finite energy on
		$\mathbf K_{D_9}^{\mathrm{sym}}$,
		\[
		\Gamma_a[u]=\Gamma_9[u]\big|_{\mathbf K_{D_a}^{\mathrm{sym}}}.
		\]
		For $g_i$ and $\Phi_i$ defined above and every Borel set
		$A\subseteq\mathbf K_{D_a}^{\mathrm{sym}}$, we have
		\begin{equation}\label{eq:scale-gamma}
			\Gamma_a[g_i](A)=\lambda_i^{-p_c}\Gamma[H_\infty](S_i A),
			\qquad
			(\Phi_i)_*\Gamma_a[g_i]\le\Leb^2.
		\end{equation}
	\end{lemma}
	
	\begin{proof}
		For $a=1,3$, $D_a$ is the retained square of side length $a$
		in the upper right corner of $D_9$. Reflection gives the
		corresponding square in $\mathcal R D_9$. Applying
		\eqref{eq:restriction} on each copy gives the restriction
		identity, since the common side has zero energy measure.
		
		It therefore suffices to prove \eqref{eq:scale-gamma} for $a=9$.
		Indeed, for $A\subseteq\mathbf K_{D_a}^{\mathrm{sym}}$ Borel,
		\[
		\Gamma_a[g_i](A)=\Gamma_9[g_i](A),\qquad
		(\Phi_i)_*\Gamma_a[g_i]\le(\Phi_i)_*\Gamma_9[g_i].
		\]
		
		By Lemma~\ref{lem:rescaled-cells}, for each $S\in\mathcal S_9$,
		$S_i\circ S$ is a cell map up to a reflection of $\mathbf Q$.
		By \eqref{eq:rescaling}, reflection invariance and
		\eqref{eq:restriction},
		\[
		\Gamma[g_i\circ S](S^{-1}A)
		=\lambda_i^{-p_c}\Gamma[H_\infty]\bigl(S_i(A\cap S\mathbf K)\bigr).
		\]
		Since $\Gamma[H_\infty](S_i(\partial_T D_9))=0$ by
		\eqref{eq:restriction}, summing over $S\in\mathcal S_9$ gives
		\[
		\Gamma_9[g_i](A)=\lambda_i^{-p_c}\Gamma[H_\infty](S_i A).
		\]
		
		For the area bound, write $\widetilde\Phi_i=T_i\circ\Phi_\infty\circ S_i$,
		where
		\[
		T_i(s,t)=\left(\frac{s-H_\infty(v_\ast)}{\lambda_i},
		\frac{t}{\lambda_i^{p_c-1}}\right).
		\]
		Since $\det DT_i^{-1}=\lambda_i^{p_c}$, the preceding identity
		and Proposition~\ref{prop:area-bound} give, for every Borel set
		$U\subseteq\R^2$,
		\[
		\begin{aligned}
			(\Phi_i)_*\Gamma_9[g_i](U)
			&=\lambda_i^{-p_c}\Gamma[H_\infty]
			\bigl(S_i\mathbf K_{D_9}^{\mathrm{sym}}
			\cap\Phi_\infty^{-1}(T_i^{-1}U)\bigr)\\
			&\le\lambda_i^{-p_c}\Leb^2(T_i^{-1}U)=\Leb^2(U).
		\end{aligned}
		\qedhere
		\]
	\end{proof}

	\subsection{Convergence and positive oscillation}\label{sec:limit-estimates}
	
	Write $X=\mathbf K_{D_9}^{\mathrm{sym}}$ throughout this subsection.
	We first obtain uniform convergence of the metrics on $X$ and of
	the coordinate maps on $D_9^{\mathrm{sym}}$. We then prove energy
	convergence on $\mathbf K_{D_3}^{\mathrm{sym}}$.
	Finally, we show that the limit of $g_i$ has positive oscillation
	on each segment $I_\delta\subset\partial_T D_1$.
	
	\begin{lemma}\label{lem:rescaled-uniform}
		\begin{enumerate}
			\item[\textup{(i)}]
			For $Y\in\{X,\mathbf K_{D_3}^{\mathrm{sym}},
			\mathbf K_{D_1},\mathcal R\mathbf K_{D_1}\}$,
			we have $\diam_{d_{g_i}}Y\asymp1$ and
			$\Gamma_9[g_i](Y)\asymp1$. Moreover,
			\begin{equation}\label{eq:rescaled-balls}
				\Gamma_9[g_i]\bigl(Y\cap B_{d_{g_i}}(x,r)\bigr)
				\asymp r^{p_c}
			\end{equation}
			for every $x\in Y$ and $0<r\le\diam_{d_{g_i}}Y$,
			with constants independent of $i,x,r$.
			
			\item[\textup{(ii)}]
			There exist a metric $d_g\sim_{\mathrm{qs}}|\cdot|$ on $X$
			and a continuous map $\widetilde\Phi=(\widetilde g,\widetilde\psi_g)
			\colon D_9^{\mathrm{sym}}\to\R^2$ such that, along a common subsequence,
			\[
			\|d_{g_i}-d_g\|_{C(X^2)}
			+\|\widetilde\Phi_i-\widetilde\Phi\|_{C(D_9^{\mathrm{sym}})}
			\longrightarrow0.
			\]
		\end{enumerate}
	\end{lemma}
	
	\begin{proof}
		\textup{(i)}\enspace
		By \eqref{eq:ball-compare} and Proposition~\ref{prop:harmonic-limit},
		\[
		\lambda_i\asymp d_\infty\bigl(v_\ast,v_\ast+(0,r_i/2)\bigr).
		\]
		Let $K'$ be either $\mathbf K_{D_a}$ or $\mathcal R\mathbf K_{D_a}$
		for $a\in\{1,3,9\}$. Both $S_iK'$ and the pair of points above
		lie in $S_iX$. Their Euclidean diameters are $a\sqrt2\,r_i$
		and $r_i/2$, respectively, while $\diam S_iX=9\sqrt5\,r_i$.
		The diameter comparison in Section~\ref{cutoff} gives
		\[
		\diam_{d_\infty}S_iK'\asymp\diam_{d_\infty}S_iX\asymp\lambda_i.
		\]
		By the definition of $d_{g_i}$ in Section~\ref{sec:oscillation},
		$\diam_{d_{g_i}}K'\asymp\diam_{d_{g_i}}X\asymp1$.
		
		By Lemma~\ref{lem:rescaled-cells}, $S_iK'$ is a cell of $\mathbf K$.
		Hence \eqref{eq:scale-gamma} and the first estimate in
		\eqref{eq:cell-regularity} give
		\[
		\Gamma_9[g_i](K')
		=\lambda_i^{-p_c}\Gamma[H_\infty](S_iK')
		\asymp\left(\frac{\diam_{d_\infty}S_iK'}{\lambda_i}\right)^{p_c}
		\asymp1.
		\]
		Each $Y$ is either one such copy or the union of two.
		This proves the diameter and mass bounds for $Y$.
		In particular, $\sup_i\E_9(g_i)<\infty$.
		
		Fix $x\in Y$ and choose $K'$ as above with $x\in K'\subseteq Y$.
		For $0<r\le\diam_{d_{g_i}}Y$, the upper bound follows from
		\eqref{eq:scale-gamma} and Proposition~\ref{prop:harmonic-limit},
		\[
		\Gamma_9[g_i]\bigl(Y\cap B_{d_{g_i}}(x,r)\bigr)
		\le\lambda_i^{-p_c}\Gamma[H_\infty]
		\bigl(B_{d_\infty}(S_i x,\lambda_i r)\bigr)
		\lesssim r^{p_c}.
		\]
		For the lower bound, take
		$s=\min\{r,\tfrac12\diam_{d_{g_i}}K'\}$.
		Since $\diam_{d_{g_i}}K'\asymp\diam_{d_{g_i}}Y$, we have
		$s\asymp r$. Since $\lambda_i s\le\diam_{d_\infty}S_iK'$,
		the two estimates in \eqref{eq:cell-regularity} give
		\[
		\Gamma[H_\infty]\bigl(S_iK'\cap B_{d_\infty}(S_i x,\lambda_i s)\bigr)
		\asymp(\lambda_i s)^{p_c}.
		\]
		As $K'\subseteq Y$ and $s\le r$, it follows from \eqref{eq:scale-gamma} that
		\[
		\Gamma_9[g_i]\bigl(Y\cap B_{d_{g_i}}(x,r)\bigr)
		\ge\Gamma_9[g_i]\bigl(K'\cap B_{d_{g_i}}(x,s)\bigr)
		\asymp s^{p_c}\asymp r^{p_c}.
		\]
		This proves \eqref{eq:rescaled-balls}.
		
		\par\smallskip
		\noindent\textup{(ii)}\enspace
		It suffices to prove the asserted convergence of the metrics on
		$X^2$ and the uniform convergence of $\Phi_i$ on $X$ along the
		same subsequence. Indeed, on each hole of $X$,
		$\widetilde g_i-\widetilde g_j$ is harmonic and
		$\widetilde\psi_{g_i}-\widetilde\psi_{g_j}$ is constant.
		The maximum principle therefore gives
		\[
		\|\widetilde\Phi_i-\widetilde\Phi_j\|_{C(D_9^{\mathrm{sym}})}
		=\|\Phi_i-\Phi_j\|_{C(X)}.
		\]
		Thus uniform convergence on $X$ makes the planar extensions
		uniformly Cauchy on $D_9^{\mathrm{sym}}$.
		
		In Step~1 we use the diameter estimate in \textup{(i)} to obtain
		the limit metric. In Step~2 we use \eqref{eq:pair-infty} to
		obtain uniform convergence of $\Phi_i$ on a further subsequence.
		
		\par\smallskip
		\noindent\emph{Step 1.}\enspace
		Since $S_i$ is a similarity and
		$d_{g_i}(x,y)=\lambda_i^{-1}d_\infty(S_i x,S_i y)$,
		the metrics $d_{g_i}$ have a common distortion function $\eta$.
		As in the proof of Lemma~\ref{lem:metric-compactness}, for
		distinct $x,y\in X$,
		\[
		\frac{1}{2\eta(\diam X/|x-y|)}
		\le\frac{d_{g_i}(x,y)}{\diam_{d_{g_i}}X}
		\le\eta\left(\frac{2|x-y|}{\diam X}\right).
		\]
		By \textup{(i)}, $\diam_{d_{g_i}}X\asymp1$. The upper bound and
		the triangle inequality
		\[
		|d_{g_i}(x,y)-d_{g_i}(x',y')|
		\le d_{g_i}(x,x')+d_{g_i}(y,y')
		\]
		give equicontinuity on $X^2$. By Arzel\`a--Ascoli, a subsequence
		converges uniformly to $d_g$. The lower bound gives $d_g(x,y)>0$
		for $x\ne y$. Passing to the limit in the triangle and
		quasisymmetry inequalities gives a metric
		$d_g\sim_{\mathrm{qs}}|\cdot|$.
		
		\par\smallskip
		\noindent\emph{Step 2.}\enspace
		Since $S_iX$ shrinks to $v_\ast\in\mathbf Q^\circ$, for all
		sufficiently large $i$,
		\[
		2\diam_{d_\infty}S_iX
		\le c\,\dist_{d_\infty}(S_iX,\partial\mathbf Q),
		\]
		where $c$ is as in \eqref{eq:pair-infty}.
		For distinct $x,y\in X$ we may therefore apply \eqref{eq:pair-infty}
		at $S_i x$ with radius
		$2d_\infty(S_i x,S_i y)=2\lambda_i d_{g_i}(x,y)$.
		Dividing the two estimates by $\lambda_i$ and $\lambda_i^{p_c-1}$,
		respectively, we obtain from \eqref{eq:rescaling}
		\begin{equation}\label{eq:pair-holder}
			\begin{aligned}
				|g_i(x)-g_i(y)|&\lesssim d_{g_i}(x,y),\\
				|\psi_{g_i}(x)-\psi_{g_i}(y)|&\lesssim d_{g_i}(x,y)^{p_c-1}.
			\end{aligned}
		\end{equation}
		Since $\Phi_i(0)=(0,0)$ and $\diam_{d_{g_i}}X\asymp1$ by
		\textup{(i)}, \eqref{eq:pair-holder} gives uniform boundedness
		of $\Phi_i$ on $X$. The upper bound in Step~1 and $p_c>1$
		give equicontinuity by the same estimates.
		By Arzel\`a--Ascoli, we may pass to a further subsequence
		along which $\Phi_i$ converges uniformly on $X$.
		By the reduction above, $\widetilde\Phi_i$ converges uniformly
		on $D_9^{\mathrm{sym}}$ to a continuous map $\widetilde\Phi$.
		We write $\Phi=(g,\psi_g)=\widetilde\Phi|_X$.
	\end{proof}

	\begin{lemma}\label{lem:rescaled-energy}
		Along the subsequence of Lemma~\ref{lem:rescaled-uniform},
		$g$ has finite energy on $\mathbf K_{D_3}^{\mathrm{sym}}$ and
		$\E_3(g_i-g)\to0$. Moreover,
		\begin{equation}\label{eq:scaled-tv}
			\|\Gamma_3[g_i]-\Gamma_3[g]\|_{\mathcal M(\mathbf K_{D_3}^{\mathrm{sym}})}
			\longrightarrow0.
		\end{equation}
	\end{lemma}
	
	\begin{proof}
		By Lemma~\ref{lem:rescaled-uniform}, $g_i\to g$ uniformly on $X$
		and $\sup_i\E_9(g_i)<\infty$. It suffices to prove that for all
		sufficiently large $i,j$,
		\[
		\E_3(g_i-g_j)^{1/(p_c-1)}\lesssim\|g_i-g_j\|_{C(X)}.
		\]
		Indeed, the right-hand side tends to zero. On each of the two
		copies of $\mathbf K$ in $\mathbf K_{D_3}^{\mathrm{sym}}$,
		uniform convergence also gives convergence in $L^{p_c}$ in
		cell coordinates. By completeness of $\F$, we obtain
		$\E_3(g)<\infty$ and $\E_3(g_i-g)\to0$.
		Applying \cite[(3.4)]{WWZ} on the two copies gives
		\[
		\|\Gamma_3[g_i]-\Gamma_3[g]\|_{\mathcal M(\mathbf K_{D_3}^{\mathrm{sym}})}
		\lesssim\bigl(\E_3(g_i)^{1-1/p_c}+\E_3(g)^{1-1/p_c}\bigr)
		\E_3(g_i-g)^{1/p_c}\longrightarrow0.
		\]
		
	Put $u=g_i-g_j$. We first fix a cutoff $\chi$ and verify that
$\chi u$ is an admissible test function at both scales in Step 1 .
Subtracting the two variational identities in Step 2, we then
estimate $\E_3(u)$ by monotonicity in Step 3.
		
		\par\smallskip
		\noindent\emph{Step 1.}\enspace
		Fix $k_0$ with $8r_{k_0}\le1$. By \cite[Lemma~4.4(i)]{WWZ},
		take a cutoff $\chi_0$ for $\overline{B(v_\ast,5r_{k_0})}$
		in $B(v_\ast,8r_{k_0})$ and set $\chi=\chi_0\circ S_{k_0}$ on $X$.
		By Lemma~\ref{lem:rescaled-cells} and \eqref{eq:restriction},
		$\E_9(\chi)<\infty$. Since
		$\mathbf K_{D_3}^{\mathrm{sym}}\subset\widetilde B(0,5)$,
		\[
		0\le\chi\le1,\qquad
		\chi|_{\mathbf K_{D_3}^{\mathrm{sym}}}=1,\qquad
		\supp\chi\subset X\cap\widetilde B(0,8).
		\]
		By \cite[Theorem~3.2(v)]{WWZ}, $\chi u$ has finite energy on $X$.
		For $k=i,j$, define
		\[
		f_k(x)=
		\begin{cases}
			(\chi u)(S_k^{-1}x),&x\in S_kX,\\
			0,&x\in\mathbf K\setminus S_kX.
		\end{cases}
		\]
		
		We show that $f_k\in\F\cap C_c(\mathbf K\setminus\partial\mathbf Q)$.
		The only side of $S_k(D_9^{\mathrm{sym}})$ that can meet
		$S_k(\supp\chi)$ is its right side. Since
		$[t_\ast-9r_k,t_\ast+9r_k]\subset(1/3,2/3)$,
		\[
		\widetilde B(v_\ast,9r_k)\cap\{x_1>1/3\}\subset\mathbf O.
		\]
		Thus every point of $\mathbf K$ in this ball lies to the left
		of the hole or on its boundary. By \eqref{eq:wall-geometry},
		\[
		S_k(\supp\chi)\subset B(v_\ast,8r_k)
		\Subset B(v_\ast,9r_k)\subseteq S_kX.
		\]
		Hence the extension by zero is continuous on $\mathbf K$
		and its support is compactly contained in $\mathbf Q^\circ$.
		
		By Lemma~\ref{lem:rescaled-cells}, $S_kX$ consists of two cells
		of level $n_k-2$. On these cells $f_k$ has finite energy,
		and on every other cell of that level it vanishes.
		Consequently, $f_k\circ F_w\in\F$ for every
		$w\in\mathcal W_{n_k-2}$. Iterating the self-similarity
		property in \cite[Definition~3.1(e)]{WWZ} gives $f_k\in\F$.
		
		\par\smallskip
		\noindent\emph{Step 2.}\enspace
		By Proposition~\ref{prop:harmonic-limit} and Step~1,
		$\E(H_\infty;f_k)=0$ for $k=i,j$.
		Only the two cells in $S_kX$ contribute to the first variation.
		By \cite[Lemma~3.5(i)]{WWZ} and \eqref{eq:rescaling},
		\[
		0=\E(H_\infty;f_k)
		=\E_9(H_\infty\circ S_k;\chi u)
		=\lambda_k^{p_c-1}\E_9(g_k;\chi u).
		\]
		Since $\lambda_k>0$, we have
		$\E_9(g_i;\chi u)=\E_9(g_j;\chi u)=0$.
		Put
		\[
		\nu_{ij}=\Gamma_9(g_i;u)-\Gamma_9(g_j;u).
		\]
		Subtracting the two identities and applying the product rule
		in \cite[Lemma~3.5(ii)]{WWZ}, we obtain
		\begin{equation}\label{eq:rescaled-test}
			\int_X\chi\,d\nu_{ij}
			=-\int_X u\,d\bigl(\Gamma_9(g_i;\chi)-\Gamma_9(g_j;\chi)\bigr).
		\end{equation}
		
		\par\smallskip
		\noindent\emph{Step 3.}\enspace
		Since $u=g_i-g_j$, \cite[Lemma~3.6]{WWZ} gives $\nu_{ij}\ge0$.
		For either half $K'$ of $X$, the same lemma and the uniform
		bound on $\E_9(g_i)$ give
		\[
		\Gamma_9[u](K'\cap\mathbf K_{D_3}^{\mathrm{sym}})
		\lesssim
		\nu_{ij}(K'\cap\mathbf K_{D_3}^{\mathrm{sym}})^{p_c-1}.
		\]
		Each term on the right is bounded by
		$\nu_{ij}(\mathbf K_{D_3}^{\mathrm{sym}})^{p_c-1}$.
		By Lemma~\ref{lem:rescaled-measures},
		$\E_3(u)=\Gamma_9[u](\mathbf K_{D_3}^{\mathrm{sym}})$.
		Summing over the two halves and using $\chi=1$ on
		$\mathbf K_{D_3}^{\mathrm{sym}}$, we obtain
		\[
		\E_3(u)^{1/(p_c-1)}
		\lesssim\nu_{ij}(\mathbf K_{D_3}^{\mathrm{sym}})
		\le\int_X\chi\,d\nu_{ij}.
		\]
		For $k=i,j$, the energy-measure H\"older inequality
		\cite[Lemma~3.5(iii)]{WWZ} gives
		\[
		\left|\int_X u\,d\Gamma_9(g_k;\chi)\right|
		\le\|u\|_{C(X)}\,\E_9(g_k)^{1-1/p_c}\E_9(\chi)^{1/p_c}.
		\]
		Since $\chi$ is fixed and $\sup_k\E_9(g_k)<\infty$,
		\eqref{eq:rescaled-test} yields
		\[
		\E_3(g_i-g_j)^{1/(p_c-1)}
		\lesssim\|g_i-g_j\|_{C(X)}.
		\qedhere
		\]
	\end{proof}
	
	\begin{proposition}\label{prop:limit-oscillation}
		Let $g,\psi_g$ and $d_g$ be as in
		Lemmas~\ref{lem:rescaled-uniform} and~\ref{lem:rescaled-energy}.
		\begin{enumerate}
			\item[\textup{(i)}]
			For each of the rectangles $P=D_3^{\mathrm{sym}},D_1$
			and $\mathcal R D_1$, the estimates in \eqref{eq:packing-data}
			hold for $\widetilde\Phi=(\widetilde g,\widetilde\psi_g)$
			with $d_h=d_g$ and $\nu=\Gamma_3[g]|_{\mathbf K_P}$.
			
			\item[\textup{(ii)}]
			For every $0<\delta<1/2$, the segment
			$I_\delta=[-1/2-\delta,-1/2+\delta]\times\{0\}$ satisfies
			\[
			\lim_{i\to\infty}\osc_{I_\delta}g_i=\osc_{I_\delta}g>0.
			\]
		\end{enumerate}
	\end{proposition}
	
	\begin{proof}
		\noindent\textup{(i)}\enspace
		Fix $P$ as in \textup{(i)} and put $Y=\mathbf K_P$ and
		$\nu=\Gamma_3[g]|_Y$.
		By Lemma~\ref{lem:rescaled-measures},
		$\Gamma_3[g_i]|_Y=\Gamma_9[g_i]|_Y$.
		We pass to the limit first in the area bound, then in the ball
estimates and finally in the estimates for the two coordinates.
		
		Let $0\le\phi\in C_c(\R^2)$. By Lemma~\ref{lem:rescaled-uniform},
		$\phi\circ\Phi_i\to\phi\circ\Phi$ uniformly on $Y$ and
		$\sup_i\Gamma_3[g_i](Y)<\infty$. Hence
		\[
		\left|\int_Y\bigl(\phi(\Phi_i)-\phi(\Phi)\bigr)\,d\Gamma_3[g_i]\right|
		\le\|\phi\circ\Phi_i-\phi\circ\Phi\|_{C(Y)}\Gamma_3[g_i](Y)
		\longrightarrow0.
		\]
		By \eqref{eq:scaled-tv} and \eqref{eq:scale-gamma},
		\[
		\int_Y\phi(\Phi)\,d\Gamma_3[g]
		=\lim_{i\to\infty}\int_Y\phi(\Phi_i)\,d\Gamma_3[g_i]
		\le\int_{\R^2}\phi\,d\Leb^2.
		\]
		In particular, $\Phi_*(\nu|_{P^\circ})\le\Leb^2$.
		
		Fix $x\in Y$ and $0<r\le\diam_{d_g}Y$.
		Uniform convergence of the metrics gives, for all large $i$,
		\[
		Y\cap B_{d_{g_i}}(x,r/2)
		\subseteq Y\cap B_{d_g}(x,r)
		\subseteq Y\cap B_{d_{g_i}}(x,2r).
		\]
		Since $\diam_{d_{g_i}}Y\to\diam_{d_g}Y$, the radius $r/2$
		is admissible in \eqref{eq:rescaled-balls}.
		If $2r>\diam_{d_{g_i}}Y$, then
		$\Gamma_3[g_i](Y)\asymp1\lesssim r^{p_c}$
		by Lemma~\ref{lem:rescaled-uniform}.
		Thus \eqref{eq:rescaled-balls} and \eqref{eq:scaled-tv} give
		\[
		\nu(B_{d_g}(x,r))
		=\lim_{i\to\infty}\Gamma_3[g_i]\bigl(Y\cap B_{d_g}(x,r)\bigr)
		\asymp r^{p_c}.
		\]
		
		Finally, for $y,z\in Y\cap B_{d_g}(x,r)$ we have $d_g(y,z)\le2r$.
		Passing to the limit in \eqref{eq:pair-holder} and taking the
		supremum over $y,z$ gives
		\[
		\osc_{Y\cap B_{d_g}(x,r)}g\lesssim r,\qquad
		\osc_{Y\cap B_{d_g}(x,r)}\psi_g\lesssim r^{p_c-1}.
		\]
		This proves \eqref{eq:packing-data}.
		
		\par\smallskip
		\noindent\textup{(ii)}\enspace
		Fix $0<\delta<1/2$. By Lemma~\ref{lem:rescaled-uniform},
		$g_i\to g$ uniformly on $I_\delta$ and $d_{g_i}\to d_g$
		uniformly on $I_\delta^2$. It suffices to show that for all
		sufficiently large $i$,
		\begin{equation}\label{eq:oscg>0}
			\diam_{d_{g_i}}I_\delta\lesssim\osc_{I_\delta}g_i.
		\end{equation}
		Indeed, uniform convergence gives
		\[
		\diam_{d_{g_i}}I_\delta\longrightarrow\diam_{d_g}I_\delta>0,
		\qquad
		\osc_{I_\delta}g_i\longrightarrow\osc_{I_\delta}g.
		\]
		
		By Lemma~\ref{lem:rescaled-cells}, $S_i(I_\delta)$ lies on
		the common side of the two retained cells of side length $r_i$.
		Since this segment shrinks to $v_\ast\in\mathbf Q^\circ$,
		for all sufficiently large $i$ we have
		\[
		\diam_{d_\infty}S_i(I_\delta)
		\le c_0\,\dist_{d_\infty}(S_i(I_\delta),\partial\mathbf Q).
		\]
		By \eqref{eq:osc-lower}, the definition of $d_{g_i}$ and
		\eqref{eq:rescaling},
		\[
		\diam_{d_{g_i}}I_\delta
		=\frac{\diam_{d_\infty}S_i(I_\delta)}{\lambda_i}
		\lesssim\frac{\osc_{S_i(I_\delta)}H_\infty}{\lambda_i}
		=\osc_{I_\delta}g_i.
		\]
		This proves \eqref{eq:oscg>0}. Letting $i\to\infty$ gives
		\begin{equation}\label{eq:positive-segment}
			0<\diam_{d_g}I_\delta
			\lesssim\lim_{i\to\infty}
			\frac{\osc_{S_i(I_\delta)}H_\infty}{\lambda_i}
			=\osc_{I_\delta}g.
			\qedhere
		\end{equation}
	\end{proof}

	\newpage
	
	\section{Reflection and comparison of the conjugates}\label{sec:reflection-comparison}
	
	Fix $0<\delta<1/2$. Since $\mathcal R$ fixes $I_\delta$ pointwise
	and $\widehat g=-g\circ\mathcal R$, \eqref{eq:positive-segment} gives
	\[
	\osc_{I_\delta}(g-\widehat g)=2\osc_{I_\delta}g>0.
	\]
	To prove Proposition~\ref{cl:ratio}, it suffices to show that
	if $q_\ast=\widehat q_\ast=1$, then $g-\widehat g$ is constant
	on $I_\delta$. We first compare the conjugates on
	$\widetilde D_r$ and then pass to the limit under rescaling.
	
	\subsection{Comparison at the original scale}
	
	Recall that $v_\ast=(1/3,t_\ast)$
	and $H_\infty(1/3,\cdot)$ is strictly increasing on
	$[t_\ast-\varepsilon,t_\ast+\varepsilon]$.
	The simultaneous change of sign of $H_\infty$ and $\psi_{H_\infty}$
	preserves \eqref{eq:packing-data} and \eqref{eq:local-degree},
	since $y\mapsto-y$ preserves area and orientation in $\R^2$.
	We use the normalization
	$\psi_{H_\infty}(v_\ast)=\psi_{\widehat H_\infty}(v_\ast)=0$.
	
	As in Section~\ref{sec:oscillation}, take $r_0=3^{-n_0}\le\varepsilon$
	with $3^{n_0}t_\ast\in\mathbb Z$. Let $\Omega$ be the open rectangle with
	\[
	\overline\Omega=\widetilde D_{r_0}^{\mathrm{sym}}
	=[1/3-r_0,1/3]\times[t_\ast-r_0,t_\ast+r_0].
	\]
	
	\begin{lemma}\label{lem:reflection-positivity}
		For all sufficiently large $n_0$,
		\begin{equation}\label{eq:reflected-sign}
			\psi_{\widehat H_\infty}(x)
			=\psi_{H_\infty}(\mathcal R_{2,t_\ast}x)\ge0
			\qquad\text{for every }x\in\overline\Omega.
		\end{equation}
		The common value is zero if and only if
		$x\in\partial_R\overline\Omega$.
	\end{lemma}
	
	\begin{proof}
		Since
		\[
		\mathcal R_{2,t_\ast}(\overline\Omega)=\overline\Omega,
		\qquad
		\mathcal R_{2,t_\ast}(\partial_R\overline\Omega)
		=\partial_R\overline\Omega,
		\]
		once the reflection identity in \eqref{eq:reflected-sign}
		is established, it suffices to prove
		\[
		\overline\Omega\cap\{\psi_{H_\infty}=0\}
		=\partial_R\overline\Omega,
		\qquad
		\sup_\Omega\psi_{H_\infty}>0.
		\]
		Indeed, the first equality and the connectedness of
		$\overline\Omega\setminus\partial_R\overline\Omega$
		imply that $\psi_{H_\infty}$ has constant sign there.
		The second inequality then gives
		\[
		\psi_{H_\infty}>0
		\quad\text{on }\overline\Omega\setminus\partial_R\overline\Omega.
		\]
		
		In Step~1 we prove the reflection identity in
		\eqref{eq:reflected-sign}. In Step~2 we determine the
		zero set of $\psi_{H_\infty}$. In Step~3 we prove that
		$\sup_\Omega\psi_{H_\infty}>0$.
		
		\par\smallskip
		\noindent\emph{Step 1.}\enspace
		By the cell construction in Section~\ref{sec:oscillation},
		$\mathcal R_{2,t_\ast}$ interchanges the two retained squares
		in $\overline\Omega$ and maps their descendants onto one another.
		For an oriented side $\vec e$ of a cell square $\mathbf Q_w$
		in either half, put
		\[
		\mathbf Q_{w'}=\mathcal R_{2,t_\ast}(\mathbf Q_w),\qquad
		\vec e'=\mathcal R_{2,t_\ast}\vec e.
		\]
		In cell coordinates,
		$(F_{w'}^{-1}\circ\mathcal R_{2,t_\ast}\circ F_w)(s,t)=(s,1-t)$.
		Thus we may take $\eta^{w'}_{e',k}=\eta^w_{e,k}\circ\mathcal R_{2,t_\ast}$
		in the flux formula of Section~\ref{sec:area-estimates}.
		By reflection invariance and $\widehat H_\infty=-H_\infty\circ\mathcal R_{2,t_\ast}$,
		\[
		\E_{\mathbf K_w}(\widehat H_\infty+\tau\eta^w_{e,k})
		=\E_{\mathbf K_{w'}}(H_\infty-\tau\eta^{w'}_{e',k}).
		\]
		Differentiating at $\tau=0$ gives
		\[
		\E_{\mathbf K_w}(\widehat H_\infty;\eta^w_{e,k})
		=-\E_{\mathbf K_{w'}}(H_\infty;\eta^{w'}_{e',k}).
		\]
		Reflection reverses the boundary orientation, so
		\[
		\operatorname{sgn}(\vec e,\partial\mathbf Q_w)
		=-\operatorname{sgn}(\vec e',\partial\mathbf Q_{w'}).
		\]
		The two signs cancel in the flux formula. Hence
		\[
		\mathcal I_{\mathbf K_w}(\widehat H_\infty;\vec e)
		=\mathcal I_{\mathbf K_{w'}}(H_\infty;\vec e').
		\]
		Summing along a path of cell sides from $v_\ast$ to a cell vertex $x$
		and using $\mathcal R_{2,t_\ast}v_\ast=v_\ast$, we obtain
		\[
		\psi_{\widehat H_\infty}(x)-\psi_{\widehat H_\infty}(v_\ast)
		=\psi_{H_\infty}(\mathcal R_{2,t_\ast}x)-\psi_{H_\infty}(v_\ast).
		\]
		The normalization at $v_\ast$ gives the identity at the vertices.
		It extends to $\mathbf K\cap\overline\Omega$ by continuity and to
		each hole by constancy.
		
		\par\smallskip
		\noindent\emph{Step 2.}\enspace
		Put $s_\ast=H_\infty(v_\ast)$. Strict increase of $H_\infty(1/3,\cdot)$
		near $t_\ast$ gives
		\[
		\min_{\partial\mathbf O}H_\infty<s_\ast<\max_{\partial\mathbf O}H_\infty.
		\]
		Since $\overline\Omega$ shrinks to $v_\ast$ as $n_0\to\infty$,
		continuity gives, for all sufficiently large $n_0$,
		\[
		H_\infty(\overline\Omega)\subset
		\bigl(\min_{\partial\mathbf O}H_\infty,\max_{\partial\mathbf O}H_\infty\bigr).
		\]
		Since $\psi_{H_\infty}=0$ on $\overline{\mathbf O}$ and
		$\partial\mathbf O$ is connected, every
		$x\in\overline\Omega$ with $\psi_{H_\infty}(x)=0$ satisfies
		\[
		\Phi_\infty(x)=(H_\infty(x),0)\in\Phi_\infty(\partial\mathbf O).
		\]
		Thus the fiber through $x$ meets $\partial\mathbf O$.
		By Lemma~\ref{lem:local-degree} and the disjointness of the closed
		holes, $x\in\overline{\mathbf O}$. Conversely, $\psi_{H_\infty}$
		vanishes on $\overline{\mathbf O}$. Hence
		\[
		\overline\Omega\cap\{\psi_{H_\infty}=0\}
		=\overline\Omega\cap\overline{\mathbf O}
		=\{1/3\}\times[t_\ast-r_0,t_\ast+r_0]
		=\partial_R\overline\Omega.
		\]
		
		\par\smallskip
		\noindent\emph{Step 3.}\enspace
		Put $y_\pm(t)=(s_\ast,\pm t)$ for $t>0$.
		By \eqref{eq:degree-range}, it suffices to show that for all
		sufficiently small $t>0$,
		\[
		\deg(\Phi_\infty,\Omega,y_+(t))
		-\deg(\Phi_\infty,\Omega,y_-(t))=1.
		\]
		Indeed, both degrees belong to $\{0,1\}$ off the boundary image,
		so the first degree must be $1$.
		
		Orient $\partial\Omega$ counterclockwise. Its right side is
		traversed upwards. Since $H_\infty(1/3,\cdot)$ is strictly increasing,
		we may choose a subsegment $e$ of this side with $v_\ast$ in its
		relative interior such that $\Phi_\infty$ traverses
		$[s_\ast-a,s_\ast+a]\times\{0\}$ from left to right on $e$,
		for some $a>0$. Let $\gamma$ be the remaining boundary arc,
		including the endpoints of $e$. By Step~2 and strict increase
		on the right side,
		\[
		\partial\Omega\cap\Phi_\infty^{-1}(\{(s_\ast,0)\})=\{v_\ast\},
		\qquad
		\dist\bigl((s_\ast,0),\Phi_\infty(\gamma)\bigr)>0.
		\]
		Thus $y_\pm(t)\notin\Phi_\infty(\partial\Omega)$ for all
		sufficiently small $t>0$. See Figure~\ref{fig:orientation}.
		
		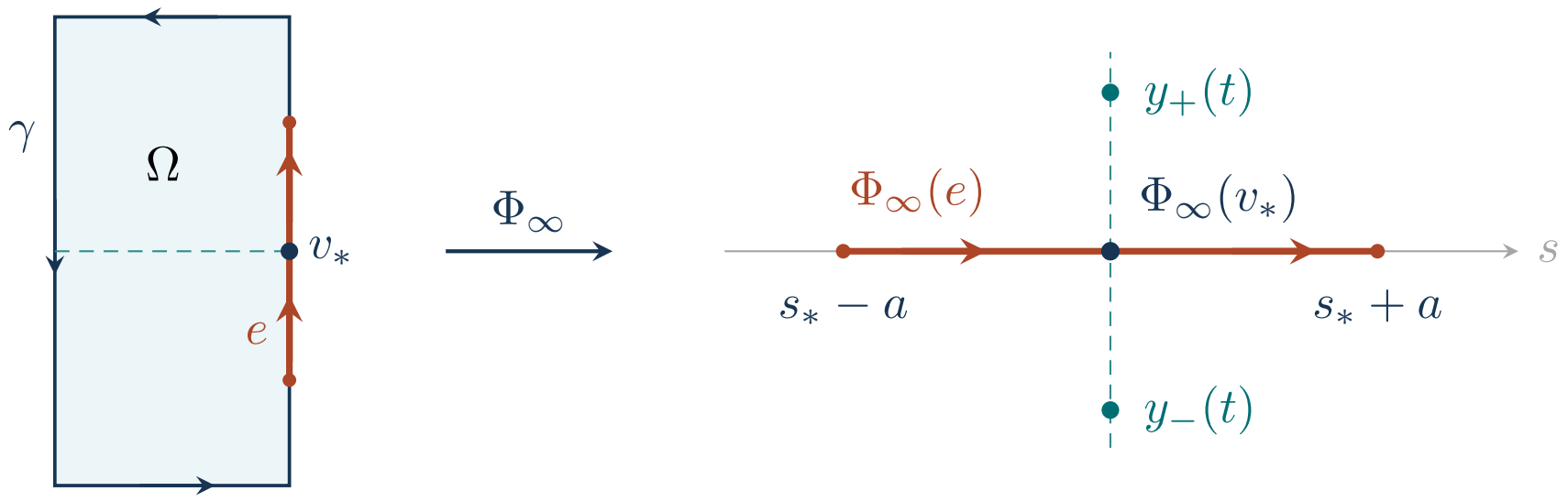
\begin{figure}[!htbp]
			\centering
			\begin{tikzpicture}[x=.94cm,y=.94cm,>=stealth,font=\small,
				outline/.style={draw=navy,line width=.7pt},
				edge/.style={draw=rust,line width=1.35pt},
				guide/.style={draw=water!80,densely dashed,thin}]
				\fill[light!55] (0,-1.8) rectangle (1.8,1.8);
				\draw[outline] (1.8,.99)--(1.8,1.8)--(0,1.8)--(0,-1.8)--(1.8,-1.8)--(1.8,-.99);
				\draw[outline,->] (1.25,1.8)--(.67,1.8);
				\draw[outline,->] (0,.4)--(0,-.18);
				\draw[outline,->] (.65,-1.8)--(1.23,-1.8);
				\draw[edge] (1.8,-.99)--(1.8,.99);
				\draw[edge,->] (1.8,.22)--(1.8,.78);
				\draw[edge,->] (1.8,-.85)--(1.8,-.34);
				\draw[guide] (0,0)--(1.8,0);
				\node at (.83,.67) {$\Omega$};
				\node[left,navy] at (0,.88) {$\gamma$};
				\node[left,rust] at (1.78,-.63) {$e$};
				\fill[navy] (1.8,0) circle (1.8pt) node[right] {$v_\ast$};
				\foreach \y in {-.99,.99}{\fill[rust] (1.8,\y) circle (1.4pt);}
				\draw[navy,->,line width=.8pt] (3,0)--node[above] {$\Phi_\infty$} (4.28,0);
				\begin{scope}[shift={(8.1,0)}]
					\draw[gray!70,->] (-2.96,0)--(3.13,0) node[right] {$s$};
					\draw[guide] (0,-1.51)--(0,1.53);
					\draw[edge] (-2.05,0)--(2.05,0);
					\draw[edge,->] (-1.6,0)--(-.95,0);
					\draw[edge,->] (.93,0)--(1.58,0);
					\foreach \x/\lab in {-2.05/{s_\ast-a},2.05/{s_\ast+a}}{
						\fill[rust] (\x,0) circle (1.5pt) node[below=4pt,text=navy] {$\lab$};}
					\fill[navy] (0,0) circle (1.9pt) node[above right=2pt] {$\Phi_\infty(v_\ast)$};
					\fill[water] (0,1.22) circle (1.8pt) node[right=3pt] {$y_+(t)$};
					\fill[water] (0,-1.22) circle (1.8pt) node[right=3pt] {$y_-(t)$};
					\node[rust,above] at (-1.48,.12) {$\Phi_\infty(e)$};
				\end{scope}
			\end{tikzpicture}
			\caption{Orientations of $e$ and $\Phi_\infty(e)$ in
Lemma~\ref{lem:reflection-positivity}.}
			\label{fig:orientation}
		\end{figure}
		
Write $\Delta_e\arg(\Phi_\infty-y)$ for the change in argument
along $e$, and likewise for $\gamma$.
		On $e$ the vector $\Phi_\infty-y_\pm(t)$ runs from $(-a,\mp t)$
		to $(a,\mp t)$. Thus
		$$
		\Delta_e\arg(\Phi_\infty-y_+(t))
		=\pi-2\arctan(t/a)\longrightarrow\pi$$ and $$
		\Delta_e\arg(\Phi_\infty-y_-(t))
		=-\pi+2\arctan(t/a)\longrightarrow-\pi.
		$$
		On $\gamma$ the two vectors converge uniformly to the same
		nonvanishing vector field $\Phi_\infty-(s_\ast,0)$.
		For small $t$, choose their signed angle in $(-\pi/2,\pi/2)$.
Since it tends to zero uniformly along $\gamma$,
\[
\Delta_\gamma\arg(\Phi_\infty-y_+(t))
-\Delta_\gamma\arg(\Phi_\infty-y_-(t))\longrightarrow0.
\]
		By the winding number formula \cite[(8.1)]{WWZ},
		\[
		\deg(\Phi_\infty,\Omega,y_+(t))-\deg(\Phi_\infty,\Omega,y_-(t))
		\longrightarrow\frac{\pi-(-\pi)}{2\pi}=1
		\qquad\text{as }t\downarrow0.
		\]
		Since the difference is an integer, it equals $1$ for all
		sufficiently small $t>0$. Hence $\deg(\Phi_\infty,\Omega,y_+(t))=1$.
		By the existence property of the degree, there is $x_+\in\Omega$ with
		\[
		\Phi_\infty(x_+)=y_+(t)=(s_\ast,t).
		\]
		Thus $\psi_{H_\infty}(x_+)=t>0$, as required.
	\end{proof}
	
	\begin{proposition}\label{lem:comparison-ratios}
		Let $r_0$ be as in Lemma~\ref{lem:reflection-positivity}.
		The formulas in \eqref{eq:comparison-ratios} define two
		nonincreasing functions $q,\widehat q\colon(0,r_0]\to[0,1]$.
		For every $0<r\le r_0$ and $x\in\widetilde D_r$,
		\begin{equation}\label{eq:both-ratios}
			q(r)\psi_{\widehat H_\infty}(x)\le\psi_{H_\infty}(x),
			\qquad
			\widehat q(r)\psi_{H_\infty}(x)\le\psi_{\widehat H_\infty}(x).
		\end{equation}
	\end{proposition}
	
	\begin{proof}
		Fix $0<s\le r\le r_0$. By \eqref{eq:reflected-sign}, both
		conjugates are positive on $v_\ast+\partial_{BL} D_r$ and $v_\ast+\partial_{BL} D_s$.
		Thus the ratios are well defined.
		
		To prove monotonicity, it suffices to establish \eqref{eq:both-ratios}.
		Indeed, $v_\ast+\partial_{BL} D_s\subset\widetilde D_r$, so
		\[
		q(r)\le\inf_{v_\ast+\partial_{BL} D_s}\frac{\psi_{H_\infty}}{\psi_{\widehat H_\infty}},
		\qquad
		\widehat q(r)\le\inf_{v_\ast+\partial_{BL} D_s}\frac{\psi_{\widehat H_\infty}}{\psi_{H_\infty}}.
		\]
		Since $q(r),\widehat q(r)\le1$, \eqref{eq:comparison-ratios}
		gives $q(r)\le q(s)$ and $\widehat q(r)\le\widehat q(s)$.
		
		We prove the first inequality in \eqref{eq:both-ratios}.
		On $v_\ast+\partial_{BL} D_r$ we use \eqref{eq:comparison-ratios}. The reflection
		$\mathcal R_{2,t_\ast}$ fixes $\partial_T\widetilde D_r$ pointwise,
		and both conjugates vanish on $\partial_R\widetilde D_r$.
		Thus \eqref{eq:reflected-sign} gives
		\[
		\psi_{H_\infty}-q(r)\psi_{\widehat H_\infty}
		\begin{cases}
			\ge0 &\text{on }v_\ast+\partial_{BL} D_r,\\
			=(1-q(r))\psi_{H_\infty}\ge0 &\text{on }\partial_T\widetilde D_r,\\
			=0 &\text{on }\partial_R\widetilde D_r.
		\end{cases}
		\]
		These three sets cover $\partial\widetilde D_r$.
		See Figure~\ref{fig:nested-ratios}.
		
		By \cite[Proposition~5.10(i)]{WWZ}, reflection invariance and
		homogeneity, $H_\infty$ and $q(r)^{1/(p_c-1)}\widehat H_\infty$
		are $p_c$-harmonic in $\mathbf K\cap(\widetilde D_{r_0})^\circ$.
		With the normalization at $v_\ast$, \cite[Lemma~7.9]{WWZ} gives
		\[
		\psi_{q(r)^{1/(p_c-1)}\widehat H_\infty}
		=q(r)\psi_{\widehat H_\infty}
		\]
		for $q(r)>0$. The identity also holds for $q(r)=0$ with $\psi_0=0$.
		By \cite[Theorem~1.4(i)]{WWZ} in the coordinates of
		$\widetilde D_{r_0}$,
		\[
		\min_{\widetilde D_r}(\psi_{H_\infty}-q(r)\psi_{\widehat H_\infty})
		=\min_{\partial\widetilde D_r}(\psi_{H_\infty}
		-q(r)\psi_{\widehat H_\infty})\ge0.
		\]
		Interchanging $H_\infty$ and $\widehat H_\infty$ and replacing
		$q(r)$ by $\widehat q(r)$ gives the second inequality.
	\end{proof}
	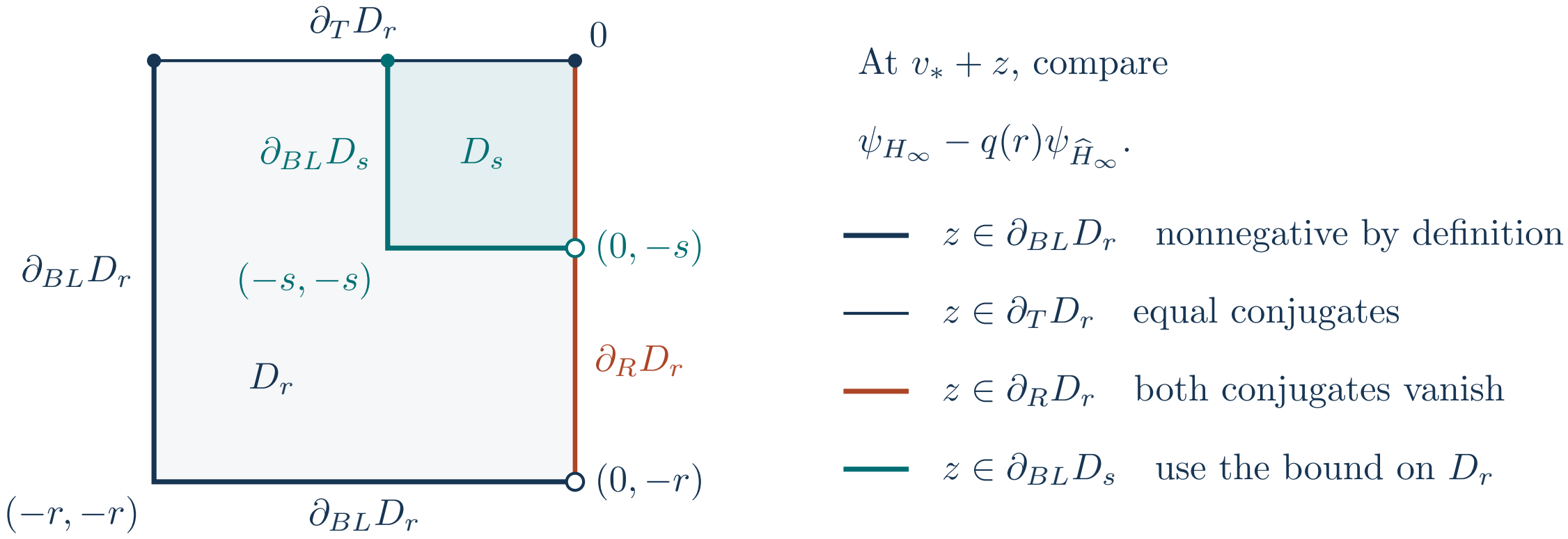
\begin{figure}[!htb]
		\centering
		\begin{tikzpicture}[x=1cm,y=1cm,>=stealth,font=\small,text=navy]
			\fill[navy!4] (0,0) rectangle (4,4);
			\fill[water!11] (2.22,2.22) rectangle (4,4);
			\draw[navy,thick] (0,4)--(4,4);
			\draw[rust,line width=1.25pt] (4,4)--(4,0);
			\draw[navy,line width=1.35pt] (0,4)--(0,0)--(4,0);
			\draw[water,line width=1.35pt] (2.22,4)--(2.22,2.22)--(4,2.22);
			\fill[navy] (0,4) circle (1.9pt);
			\fill[navy] (4,4) circle (1.9pt) node[above right] {$0$};
			\fill[water] (2.22,4) circle (1.9pt);
			\draw[water,fill=white,thick] (4,2.22) circle (2.3pt);
			\draw[navy,fill=white,thick] (4,0) circle (2.3pt);
			\node[above] at (1.9,4.08) {$\partial_T D_r$};
			\node[left] at (-.06,2) {$\partial_{BL} D_r$};
			\node[below] at (2,-.03) {$\partial_{BL} D_r$};
			\node[below left] at (0,0) {$(-r,-r)$};
			\node[right] at (4.05,0) {$(0,-r)$};
			\node[water,below left] at (2.22,2.22) {$(-s,-s)$};
			\node[water,right] at (4.05,2.22) {$(0,-s)$};
			\node[water,left] at (2.2,3.12) {$\partial_{BL} D_s$};
			\node[water] at (3.12,3.12) {$D_s$};
			\node at (1.12,.98) {$D_r$};
			\node[rust,right] at (4.05,1.15) {$\partial_R D_r$};
			\begin{scope}[shift={(6.55,0)}]
				\node[anchor=west] at (0,3.96) {At $v_\ast+z$, compare};
				\node[anchor=west] at (0,3.19)
				{$\psi_{H_\infty}-q(r)\psi_{\widehat H_\infty}$.};
				\draw[navy,line width=1.35pt] (0,2.34)--(.62,2.34);
				\node[anchor=west] at (.8,2.34) {$z\in \partial_{BL} D_r$\quad nonnegative by definition};
				\draw[navy,thick] (0,1.6)--(.62,1.6);
				\node[anchor=west] at (.8,1.6) {$z\in\partial_T D_r$\quad equal conjugates};
				\draw[rust,line width=1.35pt] (0,.86)--(.62,.86);
				\node[anchor=west] at (.8,.86) {$z\in\partial_R D_r$\quad both conjugates vanish};
				\draw[water,line width=1.35pt] (0,.12)--(.62,.12);
				\node[anchor=west] at (.8,.12) {$z\in \partial_{BL} D_s$\quad use the bound on $D_r$};
			\end{scope}
		\end{tikzpicture}
		\caption{For $0<s<r$, the comparison on $\partial D_r$ extends to
			$D_r$ and hence to $\partial_{BL} D_s$. The open circles mark the endpoints
			excluded from $\partial_{BL} D_r$ and $\partial_{BL} D_s$, respectively.}
		\label{fig:nested-ratios}
	\end{figure}
	\FloatBarrier

	\subsection{Proof of Proposition~\ref{cl:ratio}}
	
	By Lemmas~\ref{lem:rescaled-uniform} and~\ref{lem:rescaled-energy},
	\begin{equation}\label{eq:strong-convergence}
		\|\widetilde\Phi_i-\widetilde\Phi\|_{C(D_3^{\mathrm{sym}})}
		+\|d_{g_i}-d_g\|_{C((\mathbf K_{D_3}^{\mathrm{sym}})^2)}
		+\E_3(g_i-g)\longrightarrow0,
	\end{equation}
	where $\widetilde\Phi=(\widetilde g,\widetilde\psi_g)$.
	As in Section~\ref{sec:oscillation}, write
	\[
	\widehat g=-g\circ\mathcal R,\qquad
	\psi_{\widehat g}=\psi_g\circ\mathcal R,\qquad
	d_{\widehat g}(x,y)=d_g(\mathcal R x,\mathcal R y).
	\]
	
	To prove Proposition~\ref{cl:ratio}, we need the conjugate identities
	in \textup{(i)} and the comparison inequalities in \textup{(iii)}.
	The strict monotonicity and positivity in \textup{(ii)} will be used
	in Section~\ref{sec:strict}.
	
	\begin{proposition}\label{lem:first-rescaling}
		Let $g,\psi_g$ and $d_g$ be as above.
		\begin{enumerate}
			\item[\textup{(i)}]
			For $Q'=D_1$ or $\mathcal R D_1$, $g$ has finite energy on
			$\mathbf K_{Q'}$ and is $p_c$-harmonic in
			$\mathbf K_{Q'}\cap(Q')^\circ$ with conjugate $\psi_g$.
			On $D_3^{\mathrm{sym}}$, the map $\widetilde\Phi$ and metric
			$d_g$ satisfy \eqref{eq:packing-data} and \eqref{eq:local-degree}
			with $\nu=\Gamma_3[g]$. The same holds on each $Q'$ with
			$\nu=\Gamma_3[g]|_{\mathbf K_{Q'}}$.
			
			\item[\textup{(ii)}]
			The function $g(0,\cdot)$ is strictly increasing on $[-1,1]$.
			On each hole boundary in $D_1$, $g$ increases strictly along
			both arcs from its minimum to its maximum. Moreover,
			$\widetilde\psi_g\ge0$ on $D_1^{\mathrm{sym}}$ and
			\[
			D_1^{\mathrm{sym}}\cap\{\widetilde\psi_g=0\}
			=\partial_R D_1^{\mathrm{sym}}.
			\]
			
			\item[\textup{(iii)}]
			On $D_1$ we have
			$
			q(r_i)\widetilde\psi_{\widehat g_i}\le\widetilde\psi_{g_i}
			$ and $
			\widehat q(r_i)\widetilde\psi_{g_i}\le\widetilde\psi_{\widehat g_i}.
			$
			In the limit,
			\[
			q_\ast\widetilde\psi_{\widehat g}\le\widetilde\psi_g,
			\qquad
			\widehat q_\ast\widetilde\psi_g\le\widetilde\psi_{\widehat g}.
			\]
		\end{enumerate}
		Parts \textup{(i)} and \textup{(ii)} also hold for
		$\widehat g,\psi_{\widehat g}$ and $d_{\widehat g}$.
	\end{proposition}
	
	\begin{proof}
		\noindent\textup{(i)}\enspace
		By Proposition~\ref{prop:limit-oscillation}\textup{(i)},
		\eqref{eq:packing-data} holds for $\widetilde\Phi$ and $d_g$
		on $D_3^{\mathrm{sym}}$, $D_1$ and $\mathcal R D_1$.
		For \eqref{eq:local-degree}, it suffices to consider
		$P=D_3^{\mathrm{sym}}$.
		Indeed, if $Q'=D_1$ or $\mathcal R D_1$ and
		$\Omega\Subset(Q')^\circ$ is an open grid rectangle, then
		\[
		\Omega\Subset(D_3^{\mathrm{sym}})^\circ,\qquad
		\bigl(\Gamma_3[g]|_{\mathbf K_{Q'}}\bigr)|_\Omega
		=\Gamma_3[g]|_\Omega.
		\]
		
		In Step~1 we prove that $g$ is $p_c$-harmonic on the carpet
		in the interior of each $Q'$ and that $\psi_g$ is its conjugate.
		In Step~2 we derive \eqref{eq:local-degree} from \eqref{eq:degree-infty}
		by rescaling and passing to the limit.
		In Step~3 we prove the same assertions for the reflected pair.
		
		\par\smallskip
		\noindent\emph{Step 1.}\enspace
		Fix $Q'=D_1$ or $\mathcal R D_1$ and put $K'=\mathbf K_{Q'}$.
		By \eqref{eq:restriction} and Lemma~\ref{lem:rescaled-energy},
		\[
		\E_{K'}(g)\le\E_3(g)<\infty,\qquad
		\E_{K'}(g_i-g)\le\E_3(g_i-g)\longrightarrow0.
		\]
		By \eqref{eq:wall-geometry}, $S_iQ'$ is a retained cell square
		compactly contained in $\mathbf Q^\circ$.
		Since $H_\infty$ is $p_c$-harmonic in $\mathbf K\cap\mathbf Q^\circ$,
		\cite[Proposition~5.10(i)]{WWZ} and \eqref{eq:rescaling} give
		the $p_c$-harmonicity of $g_i$ in $K'\cap(Q')^\circ$.
		
		Let $f\in\F_0(K'\cap(Q')^\circ)$ in the cell coordinates of $K'$.
		By the seminorm inequality \cite[Theorem~3.2(iii)]{WWZ},
		\[
		\bigl|\E_{K'}(g_i+f)^{1/p_c}-\E_{K'}(g+f)^{1/p_c}\bigr|
		\le\E_{K'}(g_i-g)^{1/p_c}\longrightarrow0.
		\]
		Applying this also with $f=0$ and using the minimality of $g_i$, we obtain
		\[
		\E_{K'}(g)
		=\lim_{i\to\infty}\E_{K'}(g_i)
		\le\lim_{i\to\infty}\E_{K'}(g_i+f)
		=\E_{K'}(g+f).
		\]
		Thus $g$ is $p_c$-harmonic in $K'\cap(Q')^\circ$
		by the definition in Section~\ref{cutoff}.
		
		By Section~\ref{sec:area-estimates}, it remains to verify the flux
		identity on each oriented side $\overrightarrow{xy}$ of a cell
		square $Q''\Subset(Q')^\circ$. Put $K''=K'\cap Q''$.
		Since $S_i$ preserves orientation, the flux calculation in the
		proof of Proposition~\ref{prop:area-bound} gives
		\[
		\mathcal I_{K''}(g_i;\overrightarrow{xy})
		=\frac{\psi_{H_\infty}(S_i y)-\psi_{H_\infty}(S_i x)}
		{\lambda_i^{p_c-1}}
		=\psi_{g_i}(y)-\psi_{g_i}(x).
		\]
		For every such cell, $\E_{K''}(g_i-g)\le\E_{K'}(g_i-g)\to0$.
		By \cite[Lemma~6.4]{WWZ} and \eqref{eq:strong-convergence},
		\[
		\mathcal I_{K''}(g;\overrightarrow{xy})
		=\lim_{i\to\infty}\bigl(\psi_{g_i}(y)-\psi_{g_i}(x)\bigr)
		=\psi_g(y)-\psi_g(x).
		\]
		
		\par\smallskip
		\noindent\emph{Step 2.}\enspace
		Fix an open grid rectangle $\Omega\Subset(D_3^{\mathrm{sym}})^\circ$.
		To prove \eqref{eq:local-degree}, it suffices to show that
		\[
		\int_\Omega\phi(\Phi)\,d\Gamma_3[g]
		=\int_{\supp\phi}\phi(y)\deg(\widetilde\Phi,\Omega,y)\,d\Leb^2(y)
		\]
		for every $\phi\in C_c(\R^2\setminus\widetilde\Phi(\partial\Omega))$.
		Indeed, these test functions determine both measures on
		$\R^2\setminus\widetilde\Phi(\partial\Omega)$.
		
		Fix such a $\phi$ and extend it by zero. By \eqref{eq:strong-convergence},
		for all sufficiently large $i$,
		\[
		\|\widetilde\Phi_i-\widetilde\Phi\|_{C(\partial\Omega)}
		<\dist(\supp\phi,\widetilde\Phi(\partial\Omega)).
		\]
		Hence for every $0\le t\le1$,
		\[
		\bigl((1-t)\widetilde\Phi+t\widetilde\Phi_i\bigr)(\partial\Omega)
		\cap\supp\phi=\varnothing.
		\]
		By homotopy invariance \cite[Theorem~8.3]{WWZ}, we have
		$
		\deg(\widetilde\Phi_i,\Omega,y)=\deg(\widetilde\Phi,\Omega,y)
		\text{ for }y\in\supp\phi.
		$
		
		We now apply \eqref{eq:degree-infty} on $S_i\Omega$.
		Since $v_\ast$ is triadic and $r_i=3^{-n_i}$,
		$S_i\Omega\Subset\mathbf Q^\circ$ is a grid rectangle.
		By $\widetilde\Phi_i=T_i\circ\Phi_\infty\circ S_i$,
		\[
		T_i^{-1}(\supp\phi)\cap\Phi_\infty(\partial(S_i\Omega))
		=\varnothing.
		\]
		Thus \eqref{eq:scale-gamma} and \eqref{eq:degree-infty} give
		\[
		\begin{aligned}
			\int_\Omega\phi(\Phi_i)\,d\Gamma_3[g_i]
			&=\lambda_i^{-p_c}\int_{S_i\Omega}
			(\phi\circ T_i)(\Phi_\infty)\,d\Gamma[H_\infty]\\
			&=\lambda_i^{-p_c}\int_{T_i^{-1}(\supp\phi)}
			\phi(T_i y')\deg(\Phi_\infty,S_i\Omega,y')\,d\Leb^2(y').
		\end{aligned}
		\]
		Both $S_i$ and $T_i$ preserve orientation. Hence for $y\in\supp\phi$,
		\[
		\deg(\Phi_\infty,S_i\Omega,T_i^{-1}y)
		=\deg(\widetilde\Phi_i,\Omega,y)
		=\deg(\widetilde\Phi,\Omega,y).
		\]
		Changing variables by $y'=T_i^{-1}y$ and using
		$\det DT_i^{-1}=\lambda_i^{p_c}$, we obtain
		\[
		\int_\Omega\phi(\Phi_i)\,d\Gamma_3[g_i]
		=\int_{\supp\phi}\phi(y)\deg(\widetilde\Phi,\Omega,y)\,d\Leb^2(y).
		\]
		
		The right-hand side is independent of $i$.
		On the left, $\sup_i\E_3(g_i)<\infty$ by Lemma~\ref{lem:rescaled-energy}.
		Thus \eqref{eq:strong-convergence} and \eqref{eq:scaled-tv} give
		$$
		\left|\int_\Omega\bigl(\phi(\Phi_i)-\phi(\Phi)\bigr)\,d\Gamma_3[g_i]\right|
		\le \E_3(g_i)\|\phi\circ\Phi_i-\phi\circ\Phi\|_\infty\longrightarrow0$$ and $$
		\left|\int_\Omega\phi(\Phi)\,d\bigl(\Gamma_3[g_i]-\Gamma_3[g]\bigr)\right|
		\le \|\phi\|_\infty\,|\Gamma_3[g_i]-\Gamma_3[g]|(\Omega)\longrightarrow0.
		$$
		This proves \eqref{eq:local-degree}.
		
		\par\smallskip
		\noindent\emph{Step 3.}\enspace
		The reflection $\mathcal R$ interchanges $D_1$ and $\mathcal R D_1$.
		By reflection invariance and Step~1,
		$\widehat g=-g\circ\mathcal R$ has finite energy on $K'$ and is
		$p_c$-harmonic in $K'\cap(Q')^\circ$.
		For $K''$ and $\overrightarrow{xy}$ as in Step~1, reflection
		reverses the boundary orientation. This cancels the minus sign
		in $\widehat g$, as in the proof of Lemma~\ref{lem:reflection-positivity}.
		Hence
		\[
		\begin{aligned}
			\mathcal I_{K''}(\widehat g;\overrightarrow{xy})
			=\mathcal I_{\mathcal R K''}
			(g;\overrightarrow{\mathcal R x\,\mathcal R y})=\psi_g(\mathcal R y)-\psi_g(\mathcal R x)
			=\psi_{\widehat g}(y)-\psi_{\widehat g}(x).
		\end{aligned}
		\]
		
		Let $J(s,t)=(-s,t)$. Then
		\[
		(\widetilde{\widehat g},\widetilde\psi_{\widehat g})
		=J\circ\widetilde\Phi\circ\mathcal R.
		\]
		For every Borel set $A\subset\mathbf K_{D_3}^{\mathrm{sym}}$,
		reflection invariance gives $\Gamma_3[\widehat g](A)=\Gamma_3[g](\mathcal R A)$.
		Since $J$ preserves area and
		$d_{\widehat g}(x,y)=d_g(\mathcal R x,\mathcal R y)$,
		\eqref{eq:packing-data} holds for the reflected pair.
		
		Finally, let $\Omega$ be as in Step~2 and let $U$ be a Borel set
		disjoint from $(J\circ\widetilde\Phi\circ\mathcal R)(\partial\Omega)$.
		Then $JU\cap\widetilde\Phi(\partial(\mathcal R\Omega))=\varnothing$.
		Since $J$ and $\mathcal R$ both reverse orientation,
		\[
		\deg(J\circ\widetilde\Phi\circ\mathcal R,\Omega,y)
		=\deg(\widetilde\Phi,\mathcal R\Omega,Jy)
		\qquad\text{for }y\in U.
		\]
		Applying Step~2 on $\mathcal R\Omega$ and changing variables by $y'=Jy$,
		we obtain
		\[
		\begin{aligned}
			&	\Gamma_3[\widehat g]\bigl(\Omega\cap
			(J\circ\widetilde\Phi\circ\mathcal R)^{-1}(U)\bigr)
			=\Gamma_3[g]\bigl(\mathcal R\Omega\cap\Phi^{-1}(JU)\bigr)\\
			&=\int_{JU}\deg(\widetilde\Phi,\mathcal R\Omega,y')\,d\Leb^2(y')
			=\int_U\deg(J\circ\widetilde\Phi\circ\mathcal R,\Omega,y)\,d\Leb^2(y).
		\end{aligned}
		\]
		This proves \eqref{eq:local-degree} for the reflected pair.

		\par\smallskip
		\noindent\textup{(ii)}\enspace
		Since $3r_i\le r_0$, we have
		$S_i(D_3^{\mathrm{sym}})\subset\widetilde D_{r_0}^{\mathrm{sym}}$.
		By \eqref{eq:reflected-sign} and \eqref{eq:rescaling},
		$\widetilde\psi_{g_i}$ is nonnegative on $D_3^{\mathrm{sym}}$
		and vanishes on its right side. Passing to the limit by
		\eqref{eq:strong-convergence} gives
		\[
		\widetilde\psi_g\ge0\quad\text{on }D_3^{\mathrm{sym}},\qquad
		\widetilde\psi_g=0\quad\text{on }\partial_R D_3^{\mathrm{sym}}.
		\]
		
		In Step~1 we prove strict monotonicity on the right side of
		$D_1^{\mathrm{sym}}$ and on the hole boundaries in both halves.
		In Step~2 we prove that $\widetilde\psi_g>0$ in
		$(D_3^{\mathrm{sym}})^\circ$. This suffices for the sign assertion,
		since
		\[
		D_1^{\mathrm{sym}}\setminus\partial_R D_1^{\mathrm{sym}}
		=[-1,0)\times[-1,1]\subset(D_3^{\mathrm{sym}})^\circ.
		\]
		
		\par\smallskip
		\noindent\emph{Step 1.}\enspace
		We first show that $\osc_C g>0$ for every nondegenerate closed
		subsegment $C$ of $\partial_R D_1^{\mathrm{sym}}$ and every
		nondegenerate closed subarc $C$ of a hole boundary in either half.
		By \eqref{eq:wall-geometry}, $S_iC\subset\mathbf K\cap\mathbf Q^\circ$.
		Since $S_iC$ shrinks to $v_\ast\in\mathbf Q^\circ$,
		\[
		\diam_{d_\infty}S_iC\longrightarrow0,\qquad
		\dist_{d_\infty}(S_iC,\partial\mathbf Q)
		\longrightarrow\dist_{d_\infty}(v_\ast,\partial\mathbf Q)>0.
		\]
		Thus \eqref{eq:osc-lower} applies to $S_iC$ for all large $i$.
		Dividing by $\lambda_i$ and using \eqref{eq:rescaling}, we obtain
		\[
		\diam_{d_{g_i}}C
		=\frac{\diam_{d_\infty}S_iC}{\lambda_i}
		\lesssim\frac{\osc_{S_iC}H_\infty}{\lambda_i}
		=\osc_C g_i.
		\]
		By \eqref{eq:strong-convergence},
		\[
		0<\diam_{d_g}C=\lim_{i\to\infty}\diam_{d_{g_i}}C
		\lesssim\lim_{i\to\infty}\osc_C g_i=\osc_C g.
		\]
		
		For $C=\{0\}\times[s,t]$ with $-1\le s<t\le1$,
		$H_\infty(1/3,\cdot)$ is strictly increasing on
		$[t_\ast+r_i s,t_\ast+r_i t]$ by Section~\ref{sec:oscillation}.
		Thus $g_i(0,t)-g_i(0,s)=\osc_C g_i$, and
		\[
		g(0,t)-g(0,s)=\lim_{i\to\infty}\osc_C g_i=\osc_C g>0.
		\]
		
		Let $\mathbf O'$ be a hole in either half of $D_1^{\mathrm{sym}}$.
		Choose a minimum point $x_-$ and a maximum point $x_+$ of $g$
		on $\partial\mathbf O'$. It suffices to prove that $g$ is
		nondecreasing along both arcs from $x_-$ to $x_+$.
		Indeed, equality at two distinct points on either arc would give
		$\osc_C g=0$ on the subarc $C$ between them.
		
		Since $S_i\mathbf O'$ is a hole, Proposition~\ref{prop:hole-boundary-monotonicity}
		and \eqref{eq:rescaling} show that $\partial\mathbf O'\cap\{g_i>a\}$
		is connected for every $a\in\R$ for which it is nonempty.
		Suppose that on one arc there are points $y,z$, in that order,
		with $g(y)>g(z)$.
		Choose $g(z)<a<g(y)$. By \eqref{eq:strong-convergence}, for all large $i$,
		\[
		\max\{g_i(x_-),g_i(z)\}<a<\min\{g_i(y),g_i(x_+)\}.
		\]
		Consequently,
		\[
		\{y,x_+\}\subset\partial\mathbf O'\cap\{g_i>a\}
		\subset\partial\mathbf O'\setminus\{x_-,z\}.
		\]
		Since $y$ and $x_+$ lie in different components of
		$\partial\mathbf O'\setminus\{x_-,z\}$, the middle set cannot
		be connected. This proves strict increase along both arcs.
		
		\par\smallskip
		\noindent\emph{Step 2.}\enspace
		It suffices to prove
		\[
		\psi_g(z)>0\qquad\text{for every }
		z\in\mathbf K_{D_3}^{\mathrm{sym}}\cap(D_3^{\mathrm{sym}})^\circ.
		\]
		Indeed, each hole in $(D_3^{\mathrm{sym}})^\circ$ has its boundary
		in this set, and $\widetilde\psi_g$ is constant on the closed hole.
		
		Fix such a point $z$. By \textup{(i)} and the remark following
		\eqref{eq:local-degree}, we may apply Lemma~\ref{lem:local-degree}
		with $P=D_3^{\mathrm{sym}}$. There are an open grid rectangle
		$\Omega\Subset(D_3^{\mathrm{sym}})^\circ$ containing $z$ and an
		open rectangle $V\ni\Phi(z)$ such that
		\[
		V\cap\widetilde\Phi(\partial\Omega)=\varnothing,\qquad
		\deg(\widetilde\Phi,\Omega,y)=1\quad\text{for every }y\in V.
		\]
		By the existence property of the degree and the nonnegativity
		of $\widetilde\psi_g$,
		\[
		(g(z),\psi_g(z))\in V\subset\widetilde\Phi(\Omega)
		\subset\R\times[0,\infty).
		\]
		Since $V$ is open, $V\subset\R\times(0,\infty)$.
		Hence $\psi_g(z)>0$. This proves
		\[
		D_1^{\mathrm{sym}}\cap\{\widetilde\psi_g=0\}
		=\partial_R D_1^{\mathrm{sym}}.
		\]
		
		Finally, for $-1\le s<t\le1$,
		\[
		\widehat g(0,t)-\widehat g(0,s)=g(0,-s)-g(0,-t)>0.
		\]
		On each reflected hole boundary, $\widehat g=-g\circ\mathcal R$
		increases strictly along both arcs from $\mathcal R x_+$ to
		$\mathcal R x_-$ by Step~1.
		Since $\mathcal R$ preserves $D_1^{\mathrm{sym}}$ and its right side,
		$\widetilde\psi_{\widehat g}=\widetilde\psi_g\circ\mathcal R$
		is nonnegative and has the same zero set as $\widetilde\psi_g$.

		\par\smallskip
		\noindent\textup{(iii)}\enspace
		Fix $z\in D_1$. We apply \eqref{eq:both-ratios} at
		$S_i z\in\widetilde D_{r_i}$. Since
		$\mathcal R_{2,t_\ast}S_i z=S_i\mathcal R z$,
		\eqref{eq:rescaling} and \eqref{eq:reflected-sign} give
		\[
		\begin{aligned}
			\psi_{H_\infty}(S_i z)
			=\lambda_i^{p_c-1}\widetilde\psi_{g_i}(z),\quad
			\psi_{\widehat H_\infty}(S_i z)
			=\psi_{H_\infty}(S_i\mathcal R z)
			=\lambda_i^{p_c-1}\widetilde\psi_{\widehat g_i}(z).
		\end{aligned}
		\]
		Cancelling the common factor $\lambda_i^{p_c-1}>0$ gives
		\[
		q(r_i)\widetilde\psi_{\widehat g_i}(z)\le\widetilde\psi_{g_i}(z),
		\qquad
		\widehat q(r_i)\widetilde\psi_{g_i}(z)\le\widetilde\psi_{\widehat g_i}(z).
		\]
		By Proposition~\ref{lem:comparison-ratios},
		$q(r_i)\to q_\ast$ and $\widehat q(r_i)\to\widehat q_\ast$.
		Passing to the limit by \eqref{eq:strong-convergence} gives
		the two remaining inequalities.
	\end{proof}

	To recover the energy of $g-\widehat g$ from the two conjugates,
	we use the Jacobian formula of \cite[Proposition~8.5]{WWZ}.
	We specify the interpolants also used in Sections~\ref{sec:strict}
	and~\ref{sec:boundary-log}.
	
	Let $f,h$ be continuous functions of finite energy on $\mathbf K_{D_1}$,
	with $h$ $p_c$-harmonic in $\mathbf K_{D_1}\cap D_1^\circ$ and
	$\widetilde\psi_h\in C(D_1)$. In the coordinates $\tau_1(x)=x-(1,1)$,
	split each level-$j$ grid square along a diagonal as in \cite[(8.2)]{WWZ}.
	At each level-$j$ grid vertex $v$ prescribe
	\[
	f^{[j]}(v)=
	\begin{cases}
		f_{B(v,3^{-j})}, & v\in\mathbf K_{D_1}\cap D_1^\circ,\\
		\widetilde f(v), & v\in\partial D_1\ \text{or }v\notin\mathbf K_{D_1},
	\end{cases}
	\qquad
	\psi_h^{[j]}(v)=\widetilde\psi_h(v).
	\]
	Here the averages are taken with respect to $(\tau_1)_*m$.
	Extend both functions affinely over each triangle.
	Since the averaging radius is $3^{-j}$ and the diameter of each
	triangle is $\sqrt2\,3^{-j}$, uniform continuity gives
	\[
	\|f^{[j]}-\widetilde f\|_{C(D_1)}
	+\|\psi_h^{[j]}-\widetilde\psi_h\|_{C(D_1)}\longrightarrow0.
	\]
	
	For $n\ge1$, put $U_n=(-1+3^{-n},-3^{-n})^2$.
	Every level-$n$ square adjacent to $\partial D_1$ is retained.
	Thus $\partial U_n$ consists of cell sides and $U_n$ is a grid
	domain in the sense of \cite[Section~2.1]{WWZ}.
	We have changed only the first-coordinate values at vertices on
	$\partial D_1$ in the prescription in \cite[(8.2)]{WWZ}.
	If $\sqrt2\,3^{-j}<3^{-n}$, no triangle meeting $U_n$ has a vertex
	on $\partial D_1$. Hence the two constructions agree on $U_n$.
	
	\begin{proof}[Proof of Proposition~\ref{cl:ratio}]
		By Proposition~\ref{lem:comparison-ratios},
		$q_\ast,\widehat q_\ast\in[0,1]$. Suppose that
		$q_\ast=\widehat q_\ast=1$. By
		Proposition~\ref{lem:first-rescaling}\textup{(iii)},
		\[
		\widetilde\psi_{\widehat g}\le\widetilde\psi_g
		\le\widetilde\psi_{\widehat g}\quad\text{on }D_1.
		\]
		Put $f=g-\widehat g$ on $\mathbf K_{D_1}$.
		To obtain a contradiction, it suffices to prove
		$\Gamma[f](D_1^\circ)=0$.
		Indeed, by \eqref{eq:restriction}, $\Gamma[f](\partial D_1)=0$,
		so we would have
		\[
		\E(f\circ\tau_1)=\E_{\mathbf K_{D_1}}(f)=\Gamma[f](D_1)=0.
		\]
		By Section~\ref{cutoff}, $f$ would be constant on $\mathbf K_{D_1}$.
		Since $\mathcal R$ fixes $I_\delta$ pointwise, this contradicts
		\eqref{eq:positive-segment}, which gives
		\[
		\osc_{I_\delta}f=2\osc_{I_\delta}g>0
		\qquad\text{for }0<\delta<1/2.
		\]
		
		We now prove $\Gamma[f](D_1^\circ)=0$.
		Since $\widetilde\psi_g=\widetilde\psi_{\widehat g}$ on $D_1$,
		their interpolants agree at every vertex and hence on every triangle.
		Fix $\varphi\in C_c(D_1^\circ)$ and choose $n$ with
		$\supp\varphi\Subset U_n$. Applying \cite[Proposition~8.5]{WWZ}
		on $U_n$ to the pairs $(f,\psi_g)$ and $(f,\psi_{\widehat g})$, we obtain
		\[
		\begin{aligned}
			\int_{D_1^\circ}\varphi\,d\bigl(\Gamma(g;f)-\Gamma(\widehat g;f)\bigr)=\lim_{j\to\infty}\int_{U_n}\varphi\,
			\det D\bigl(f^{[j]},\psi_g^{[j]}-\psi_{\widehat g}^{[j]}\bigr)\,d\Leb^2
			=0.
		\end{aligned}
		\]
		Thus $\Gamma(g;f)|_{D_1^\circ}=\Gamma(\widehat g;f)|_{D_1^\circ}$.
		Since $f=g-\widehat g$, \cite[Lemma~3.6]{WWZ} gives
		\[
		\begin{aligned}
			\Gamma[f](D_1^\circ)
			\lesssim
			\bigl(\E_{\mathbf K_{D_1}}(g)+\E_{\mathbf K_{D_1}}(\widehat g)\bigr)^{2-p_c}\times
			\bigl[(\Gamma(g;f)-\Gamma(\widehat g;f))(D_1^\circ)\bigr]^{p_c-1}
			=0.
		\end{aligned}
		\qedhere
		\] This completes the proof.
	\end{proof}

	\newpage

	\section{Strict comparison in the interior}\label{sec:strict}
	
	By Proposition~\ref{cl:ratio}, $\min\{q_\ast,\widehat q_\ast\}<1$.
	Proposition~\ref{lem:first-rescaling} holds for both pairs.
	Interchanging the hatted and unhatted quantities if necessary,
	we may assume $0\le q_\ast<1$.
	By Proposition~\ref{lem:first-rescaling}\textup{(iii)},
	\[
	\widetilde\psi_g\ge q_\ast\widetilde\psi_{\widehat g}
	\qquad\text{on }D_1.
	\]
	In Proposition~\ref{prop:interior-strict} we prove that this inequality
	is strict in $D_1^\circ$.
	
	On $\mathbf K_{D_1}$ set
	\[
	\ell=q_\ast^{1/(p_c-1)},\qquad
	h_1=g,\qquad h_2=\ell\widehat g.
	\]
	By Proposition~\ref{lem:first-rescaling}\textup{(i)} and homogeneity,
	$h_1$ and $h_2$ have finite energy on $\mathbf K_{D_1}$ and are
	$p_c$-harmonic in $\mathbf K_{D_1}\cap D_1^\circ$.
	For $\ell>0$, \cite[Lemma~7.9]{WWZ} and the normalization on
	$\partial_R D_1$ give
	\[
	\psi_{h_2}=\ell^{p_c-1}\psi_{\widehat g}
	=q_\ast\psi_{\widehat g}.
	\]
	For $\ell=0$ the same identity holds with $\psi_0=0$.
	
	In the notation of the introduction,
	$b=\widetilde h_1-\widetilde h_2$ and
	$w=\widetilde\psi_{h_1}-\widetilde\psi_{h_2}$ on $D_1$.
	On $\partial_T D_1$ we have
	$\psi_{\widehat g}=\psi_g\circ\mathcal R=\psi_g$,
	so $w=(1-q_\ast)\psi_g$.
	By Proposition~\ref{lem:first-rescaling}\textup{(ii)--(iii)},
	\begin{equation}\label{eq:first-signs}
		0\le w\le\widetilde\psi_g \quad\text{on }D_1,\qquad
		w=0 \quad\text{on }\partial_R D_1,\qquad
		w>0 \quad\text{on }[-1,0)\times\{0\}.
	\end{equation}
	
	As in Section~\ref{sec:oscillation}, we write
	$\Gamma[h]$ for $\Gamma_{\mathbf K_{D_1}}[h]$, extended by zero to $D_1$.
	In energy measures, $b$ denotes its restriction to $\mathbf K_{D_1}$.
	
	\subsection{Energy densities and affine interpolation}\label{sec:interpolants}
	
	\begin{lemma}\label{lem:rank-one}
		Let $f_1,\ldots,f_N\in\F$ and $\lambda=\sum_{i=1}^N\Gamma[f_i]$.
		There exist Borel functions $A_1,\ldots,A_N$ on $\mathbf K$
		with $\sum_{i=1}^N|A_i|^{p_c}=1$ $\lambda$-a.e. such that,
		for every $t\in\R^N$,
		\begin{equation}\label{eq:rank-1}
			\frac{d\Gamma[\sum_i t_i f_i]}{d\lambda}
			=\left|\sum_i t_iA_i\right|^{p_c}
			\qquad\lambda\text{-a.e.}
		\end{equation}
		Put $J_{p_c}(a)=|a|^{p_c-2}a$ for $a\ne0$ and $J_{p_c}(0)=0$.
		Then, for $1\le i,j\le N$,
		\begin{equation}\label{eq:rank}
			\frac{d\Gamma(f_i;f_j)}{d\lambda}
			=J_{p_c}(A_i)A_j
			\qquad\lambda\text{-a.e.}
		\end{equation}
	\end{lemma}
	
	\begin{proof}
		It suffices to prove \eqref{eq:rank-1}.
		Indeed, let $e_1,\ldots,e_N$ be the standard basis of $\R^N$.
		Taking $t=e_i+s e_j$ in \eqref{eq:rank-1} and integrating over
		a Borel set $D\subset\mathbf K$, we obtain
		\[
		\Gamma[f_i+s f_j](D)
		=\int_D |A_i+s A_j|^{p_c}\,d\lambda,
		\qquad s\in\R.
		\]
		Since $|A_i|,|A_j|\le1$ $\lambda$-a.e. and
		$\lambda(\mathbf K)<\infty$, we may differentiate under the integral.
		By the definition of the first variation,
		\[
		\Gamma(f_i;f_j)(D)
		=\frac1{p_c}\left.\frac{d}{ds}
		\Gamma[f_i+s f_j](D)\right|_{s=0}
		=\int_D J_{p_c}(A_i)A_j\,d\lambda.
		\]
		Since $D$ is arbitrary, this proves \eqref{eq:rank}.
		
		We prove \eqref{eq:rank-1} in three steps.
		In Step~1 we write the density in \eqref{eq:rank-1} as $N_x(t)^{p_c}$,
		where $N_x$ is a seminorm on $\R^N$.
		In Step~2 we find $k=k(x)$ and $c_i=c_i(x)$ such that
		$N_x(e_i-c_i e_k)=0$ for every $i$.
		In Step~3 we show that the functions $A_i(x)=c_i N_x(e_k)$ are Borel and
		satisfy \eqref{eq:rank-1}.
		
		\par\smallskip
		\noindent\emph{Step 1.}\enspace
		For every Borel set $D\subset\mathbf K$,
		\cite[Theorem~3.2(iii)]{WWZ} and H\"older's inequality give
		\[
		\Gamma\Bigl[\sum_i t_i f_i\Bigr](D)^{1/p_c}
		\le \sum_i |t_i|\Gamma[f_i](D)^{1/p_c}
		\le \|t\|_{\ell^{p_c/(p_c-1)}}\lambda(D)^{1/p_c}.
		\]
		Thus $\Gamma[\sum_i t_i f_i]\ll\lambda$.
		Since $\mathbb Q^N$ is countable, the differentiation theorem gives
		a Borel set of full $\lambda$-measure in $\supp\lambda$ on which
		\[
		N_x(t):=\left(\frac{d\Gamma[\sum_i t_i f_i]}{d\lambda}(x)\right)^{1/p_c}
		=\lim_{r\downarrow0}
		\left(\frac{\Gamma[\sum_i t_i f_i](B(x,r))}
		{\lambda(B(x,r))}\right)^{1/p_c}
		\qquad\text{for all }t\in\mathbb Q^N.
		\]
		For each $r>0$ the expression inside the limit is a seminorm in $t$.
		Passing to the limit gives, for $t,t'\in\mathbb Q^N$ and $a\in\mathbb Q$,
		\[
		N_x(t+t')\le N_x(t)+N_x(t'),\qquad
		N_x(at)=|a|N_x(t),\qquad
		\sum_i N_x(e_i)^{p_c}=1.
		\]
		In particular,
		\[
		|N_x(t)-N_x(t')|\le N_x(t-t')
		\le \|t-t'\|_{\ell^{p_c/(p_c-1)}}.
		\]
		Hence $N_x$ extends uniquely to a seminorm on $\R^N$.
		For fixed $t\in\R^N$, choose $t^{(n)}\in\mathbb Q^N$ with $t^{(n)}\to t$.
		Then $x\mapsto N_x(t)=\lim_n N_x(t^{(n)})$ is Borel.
		By the seminorm bound on $D$ and dominated convergence,
		\[
		\Gamma\Bigl[\sum_i t_i f_i\Bigr](D)
		=\lim_{n\to\infty}\int_D N_x(t^{(n)})^{p_c}\,d\lambda
		=\int_D N_x(t)^{p_c}\,d\lambda.
		\]
		
		\par\smallskip
		\noindent\emph{Step 2.}\enspace
		We first show that, for $\lambda$-a.e.\ $x$,
		\[
		\min_{a^2+b^2=1}N_x(ae_i+be_j)=0
		\qquad\text{for every }i\ne j.
		\]
		Fix $i\ne j$ and put
		\[
		\lambda_{ij}=\Gamma[f_i]+\Gamma[f_j],\qquad
		\rho_{ij}(x)=\frac{d\lambda_{ij}}{d\lambda}(x)
		=N_x(e_i)^{p_c}+N_x(e_j)^{p_c}.
		\]
		If $\rho_{ij}(x)=0$, then $N_x(e_i)=N_x(e_j)=0$, so the minimum is zero.
		On $\{\rho_{ij}>0\}$, Step~1 and the chain rule give
		\[
		\frac{d\Gamma[af_i+bf_j]}{d\lambda_{ij}}(x)
		=\frac{N_x(ae_i+be_j)^{p_c}}{\rho_{ij}(x)}.
		\]
		The right-hand side gives a version of the density continuous in $(a,b)$.
		By \cite[(5.4) and Theorem~5.2]{Yang2026},
		\[
		\frac{1}{\rho_{ij}(x)}
		\min_{a^2+b^2=1}N_x(ae_i+be_j)^{p_c}=0
		\qquad\lambda_{ij}\text{-a.e.}
		\]
		Since $d\lambda_{ij}=\rho_{ij}\,d\lambda$, the minimum vanishes
		$\lambda$-a.e.\ on $\{\rho_{ij}>0\}$ as well.
		There are only finitely many pairs, so all these minima vanish
		on a common Borel set of full $\lambda$-measure.
		
		Fix $x$ in this set. Since $\sum_j N_x(e_j)^{p_c}=1$, we may take the least $k$ with
		\[
		N_x(e_k)=\max_{1\le j\le N}N_x(e_j)>0.
		\]
		For $i\ne k$, choose $a,b$ with
		\[
		a^2+b^2=1,\qquad N_x(ae_i+be_k)=0.
		\]
		If $a=0$, then $|b|=1$ and $N_x(be_k)=N_x(e_k)>0$,
		a contradiction. Thus, with $c_i=-b/a$ and $c_k=1$,
		\[
		e_i-c_i e_k\in\ker N_x\qquad\text{for every }i.
		\]
		By the reverse triangle inequality,
		\[
		\bigl|N_x(e_i)-|c_i|N_x(e_k)\bigr|
		\le N_x(e_i-c_i e_k)=0.
		\]
		Thus $|c_i|=N_x(e_i)/N_x(e_k)\le1$ by the choice of $k$.
		
		\par\smallskip
		\noindent\emph{Step 3.}\enspace
		Set $A_i(x)=c_i N_x(e_k)$. To see that $A_i$ is Borel,
		note that $e_i+e_k-(1+c_i)e_k\in\ker N_x$ and $1+c_i\ge0$. Hence
		\[
		N_x(e_i+e_k)=(1+c_i)N_x(e_k),\qquad
		A_i(x)=N_x(e_i+e_k)-N_x(e_k).
		\]
	Each $x\mapsto N_x(e_j)$ is Borel, and so is the smallest
maximizing index $k(x)$. The measurability of $A_i$ follows
from its definition. Set $A_i=0$ on the exceptional set.
		
		Finally, for $\lambda$-a.e.\ $x$ and every $t\in\R^N$,
		\[
		t-\Bigl(\sum_i t_i c_i\Bigr)e_k
		=\sum_i t_i(e_i-c_i e_k)\in\ker N_x.
		\]
		Hence
		\[
		N_x(t)=\Bigl|\sum_i t_i c_i\Bigr|N_x(e_k)
		=\Bigl|\sum_i t_i A_i(x)\Bigr|,\qquad
		\sum_i|A_i(x)|^{p_c}=\sum_i N_x(e_i)^{p_c}=1.
		\]
		Together with Step~1 this proves \eqref{eq:rank-1}.
	\end{proof}
	
	For the cutoffs below, we need a conjugate vanishing precisely on a given side of $D_1$.

	\begin{lemma}\label{lem:rotated-conjugate}
		Let $e$ be a side of $D_1$ and let $S_e$ be the rotation about
		$(-1/2,-1/2)$ that maps $e$ onto $\partial_R D_1$,
		with $S_{\partial_R D_1}=\mathrm{id}$. Set
		\[
		u_e=g\circ S_e\quad\text{on }\mathbf K_{D_1},\qquad
		\theta_e=\widetilde\psi_g\circ S_e\quad\text{on }D_1.
		\]
		Then $u_e$ has finite energy on $\mathbf K_{D_1}$ and is
		$p_c$-harmonic in $\mathbf K_{D_1}\cap D_1^\circ$.
		We may take $\widetilde\psi_{u_e}=\theta_e$ on $D_1$, with
		\begin{equation}\label{eq:rotated-trace}
			\theta_e|_e=0,\qquad
			\theta_e>0\quad\text{on }D_1\setminus e.
		\end{equation}
	\end{lemma}
	
	\begin{proof}
		By rotation invariance in Section~\ref{cutoff} and
		Proposition~\ref{lem:first-rescaling}\textup{(i)},
		\[
		\E_{\mathbf K_{D_1}}(u_e)
		=\E_{\mathbf K_{D_1}}(g)<\infty.
		\]
		Let $\varphi$ be a continuous finite-energy function on
		$\mathbf K_{D_1}$ with
		$\supp\varphi\Subset\mathbf K_{D_1}\cap D_1^\circ$.
		Since
		\[
		\supp(\varphi\circ S_e^{-1})
		=S_e(\supp\varphi)
		\Subset\mathbf K_{D_1}\cap D_1^\circ,
		\]
		rotation invariance and the harmonicity of $g$ give
		\[
		\E_{\mathbf K_{D_1}}(u_e;\varphi)
		=\E_{\mathbf K_{D_1}}(g;\varphi\circ S_e^{-1})=0.
		\]
		
		To show that $\theta_e$ is a conjugate of $u_e$, it suffices
		to verify the flux identity of Section~\ref{sec:area-estimates}.
		Let $\overrightarrow{xy}$ be an oriented side of a cell square
		$Q'\Subset D_1^\circ$ and put $K'=\mathbf K_{D_1}\cap Q'$.
		Applying the same rotation identity on $K'$ to the cutoffs
		$\eta_k$ for $[x,y]$, we obtain
		\[
		\E_{K'}(u_e;\eta_k)
		=\E_{S_e K'}(g;\eta_k\circ S_e^{-1}).
		\]
		Since $\eta_k\circ S_e^{-1}$ are cutoffs for $[S_e x,S_e y]$
		and $S_e$ preserves the boundary orientation,
		the flux formula gives
		\[
		\begin{aligned}
			\mathcal I_{K'}(u_e;\overrightarrow{xy})
			&=\mathcal I_{S_e K'}(g;\overrightarrow{S_e x\,S_e y})\\
			&=\psi_g(S_e y)-\psi_g(S_e x)
			=\theta_e(y)-\theta_e(x).
		\end{aligned}
		\]
		As $S_e$ permutes the holes, $\theta_e$ is constant on each
		closed hole. Hence we may take
		$\widetilde\psi_{u_e}=\theta_e$ on $D_1$.
		Finally, $S_e^{-1}(\partial_R D_1)=e$ and
		Proposition~\ref{lem:first-rescaling}\textup{(ii)}
		give \eqref{eq:rotated-trace}.
	\end{proof}
	
	\begin{lemma}\label{lem:interior-jacobian}
		Let $f\in\{g,b\}$ and let $h$ be $h_1$, $h_2$ or one of the
		functions $u_e$ in Lemma~\ref{lem:rotated-conjugate}.
		With the interpolants defined at the end of Section~\ref{sec:reflection-comparison}
		and $\widetilde b=b$, put
		\[
		d\nu_j=\det D(f^{[j]},\psi_h^{[j]})\,d\Leb^2
		\quad\text{on }D_1.
		\]
		If $\xi_j\to\xi$ in $C(D_1)$ and
		$\bigcup_j\supp\xi_j\Subset D_1^\circ$, then
		\begin{equation}\label{eq:jac-limit}
			\lim_{j\to\infty}\int_{D_1}\xi_j\,d\nu_j
			=\int_{D_1}\xi\,d\Gamma(h;f).
		\end{equation}
	\end{lemma}
	
	\begin{proof}
		Since $U_n\uparrow D_1^\circ$, choose $n$ such that
		\[
		\supp\xi\subset\overline{\bigcup_j\supp\xi_j}\Subset U_n.
		\]
		For large $j$ the interpolants agree on $U_n$ with those of
		\cite[(8.2)]{WWZ}. By \cite[Proposition~8.5 and Lemma~8.7]{WWZ},
		\[
		\int_{U_n}\xi\,d\nu_j\longrightarrow\int_{U_n}\xi\,d\Gamma(h;f),
		\qquad \sup_j|\nu_j|(U_n)<\infty .
		\]
		Consequently,
		\[
		\left|\int_{U_n}(\xi_j-\xi)\,d\nu_j\right|
		\le\|\xi_j-\xi\|_{C(D_1)}|\nu_j|(U_n)\longrightarrow0 .
		\qedhere
		\]
	\end{proof}
	
	To compare the energy measures on $\mathbf K_{D_1}$, put
	\[
	\Lambda=\Gamma[h_1]+\Gamma[h_2]+\sum_{e}\Gamma[u_e],
	\]
	where the sum is over all four sides. By finite energy and
	\eqref{eq:restriction}, $\Lambda(D_1)<\infty$ and
	$\Lambda(\partial D_1)=0$. For the two Jacobians with second
	coordinate $w$ we use
	\[
	\sigma=\Gamma(h_1;b)-\Gamma(h_2;b),\qquad
	\mu=\Gamma(h_1;g)-\Gamma(h_2;g).
	\]
	For $\nu\ll\Lambda$ write $\nu'=d\nu/d\Lambda$ on $D_1$.
	
	\begin{lemma}\label{lem:density-estimates}
		\textup{(i)}
		For every side $e$ of $D_1$, we have $\sigma'\ge0$ and 
		\[
		|\Gamma(u_e;b)'|^2\le\frac{\sigma'}{p_c-1}
		\qquad\Lambda\text{-a.e.}
		\]
		\noindent\textup{(ii)}
		We have $|\mu'|^2\le 2\Gamma[g]'\sigma'$ $\Lambda$-a.e.
		In particular, for every $\epsilon>0$ and every bounded Borel
		function $\xi$ vanishing outside a Borel set $A\subset D_1$,
		\begin{equation}\label{eq:weighted-duality}
			\left|\int_{D_1}\frac{\xi}{w+\epsilon}\,d\mu\right|^2
			\le 2\int_{D_1}|\xi|^2\,d\Gamma[g]\,
			\int_A\frac{d\sigma}{(w+\epsilon)^2}.
		\end{equation}
	\end{lemma}
	
	\begin{proof}
		Using $\tau_1$ from Section~\ref{sec:oscillation}, apply
		Lemma~\ref{lem:rank-one} to $h_1\circ\tau_1$, $h_2\circ\tau_1$
		and the four functions $u_e\circ\tau_1$.
		Write $A_1,A_2$ and $B_e$ for the corresponding coefficients
		transported to $\mathbf K_{D_1}$ by $\tau_1$.
		Then
		\[
		|A_1|^{p_c}+|A_2|^{p_c}+\sum_e|B_e|^{p_c}=1
		\qquad\Lambda\text{-a.e.}
		\]
		
		\noindent\textup{(i)}
		Since $1<p_c<2$, $J_{p_c}$ is absolutely continuous on $[-1,1]$ and
		\[
		J_{p_c}'(a)=(p_c-1)|a|^{p_c-2}\ge p_c-1
		\qquad\text{for }0<|a|\le1.
		\]
		Using $b=h_1-h_2$ in \eqref{eq:rank} and integrating the above bound
		between $A_1$ and $A_2$, we obtain
		\[
		\begin{aligned}
			\sigma'
			=\bigl(J_{p_c}(A_1)-J_{p_c}(A_2)\bigr)(A_1-A_2)\ge (p_c-1)|A_1-A_2|^2\ge0.
		\end{aligned}
		\]
		For each side $e$, \eqref{eq:rank} and $|B_e|\le1$ give
		\[
		\begin{aligned}
			|\Gamma(u_e;b)'|^2
			=|J_{p_c}(B_e)|^2|A_1-A_2|^2\le |A_1-A_2|^2\le\frac{\sigma'}{p_c-1}.
		\end{aligned}
		\]
		
		\noindent\textup{(ii)}
		Since $g=h_1$, \eqref{eq:rank-1} gives $\Gamma[g]'=|A_1|^{p_c}$.
		By \eqref{eq:rank} and the monotonicity of $J_{p_c}$,
		\[
		\begin{aligned}
			\mu'=\bigl(J_{p_c}(A_1)-J_{p_c}(A_2)\bigr)A_1,\quad 
			\sigma'=|J_{p_c}(A_1)-J_{p_c}(A_2)|\,|A_1-A_2|.
		\end{aligned}
		\]
		Thus, to prove $|\mu'|^2\le 2\Gamma[g]'\sigma'$, it suffices to show
		\[
		|A_1|^{2-p_c}|J_{p_c}(A_1)-J_{p_c}(A_2)|
		\le 2|A_1-A_2|.
		\]
		Indeed, multiply both sides by
		$|A_1|^{p_c}|J_{p_c}(A_1)-J_{p_c}(A_2)|$.
		
		Put $M=\max\{|A_1|,|A_2|\}$ and $m=\min\{|A_1|,|A_2|\}$.
		Since $1<p_c<2$,
		\[
		m\le M^{2-p_c}m^{p_c-1}\le M.
		\]
		Hence
		\[
		\begin{aligned}
			|A_1|^{2-p_c}|J_{p_c}(A_1)-J_{p_c}(A_2)|
			&\le M^{2-p_c}|J_{p_c}(A_1)-J_{p_c}(A_2)|\\
			&=\begin{cases}
				M-M^{2-p_c}m^{p_c-1}\le M-m, & A_1A_2\ge0,\\
				M+M^{2-p_c}m^{p_c-1}\le 2M, & A_1A_2<0.
			\end{cases}
		\end{aligned}
		\]
		In the first case $|A_1-A_2|=M-m$, and in the second
		$|A_1-A_2|=M+m$. This proves the bound in both cases.
		
		Finally, since $\xi=0$ on $D_1\setminus A$, Cauchy--Schwarz gives
		\[
		\begin{aligned}
			\left|\int_{D_1}\frac{\xi}{w+\epsilon}\,d\mu\right|^2
			\le 2\left(\int_A
			|\xi|\sqrt{\Gamma[g]'}\,\frac{\sqrt{\sigma'}}{w+\epsilon}
			\,d\Lambda\right)^2\le 2\int_{D_1}|\xi|^2\,d\Gamma[g]\,
			\int_A\frac{d\sigma}{(w+\epsilon)^2}.
		\end{aligned}
		\qedhere
		\]
	\end{proof}

	\subsection{The logarithmic estimate in the interior}
	
	\begin{lemma}\label{lem:common-log}
		For every compact $A\subset D_1^\circ$,
		\begin{equation}\label{eq:common-log}
			\sup_{\epsilon>0}\int_A\frac{d\sigma}{(w+\epsilon)^2}<\infty.
		\end{equation}
	\end{lemma}
	
	\begin{proof}
		It suffices to find $\eta\in C(D_1)$ with $\eta|_A=1$ such that
		\[
		I_\epsilon:=\int_{D_1}\frac{\eta^2}{(w+\epsilon)^2}\,d\sigma
		\le C_A I_\epsilon^{1/2}
		\qquad\text{for every }\epsilon>0.
		\]
		Indeed, Lemma~\ref{lem:density-estimates}\textup{(i)} gives
		$\sigma\ge0$, so
		$\int_A(w+\epsilon)^{-2}\,d\sigma\le I_\epsilon\le C_A^2$.
		
		In Step~1 we construct $\eta$ and derive a Stokes identity for its
		approximations. In Step~2 we apply Lemma~\ref{lem:interior-jacobian}
		to pass to the limit and use Lemma~\ref{lem:density-estimates}\textup{(i)}
		to estimate $I_\epsilon$.
		
		\par\smallskip
		\noindent\emph{Step 1.}\enspace
		Let $\mathcal B$ be a nonempty collection of sides of $D_1$
		and put $\theta=(\theta_e)_{e\in\mathcal B}$.
		For the boundary estimate in Section~\ref{sec:boundary-log},
		we allow $A$ to meet the sides outside $\mathcal B$.
		For any nonempty compact $A\subset D_1\setminus\bigcup_{e\in\mathcal B}e$,
		\eqref{eq:rotated-trace} gives
		\[
		\min_{x\in A}\theta_e(x)>0\quad\text{for every }e\in\mathcal B,
		\qquad\text{hence}\qquad
		\theta(A)\Subset(0,\infty)^{|\mathcal B|}.
		\]
		Choose $\zeta\in C_c^\infty((0,\infty)^{|\mathcal B|})$ with
		$0\le\zeta\le1$ and $\zeta=1$ near $\theta(A)$.
		Extend $\zeta$ by zero and put
		\[
		\eta=\zeta(\theta),\qquad
		\theta_j=(\psi_{u_e}^{[j]})_{e\in\mathcal B},\qquad
		\eta_j=\zeta(\theta_j).
		\]
		For $e\in\mathcal B$, the interpolant $\psi_{u_e}^{[j]}$ vanishes
		on $e$ by \eqref{eq:rotated-trace}. Hence
		\[
		\eta|_A=1,\qquad \eta_j|_e=\eta|_e=0
		\quad\text{for every }e\in\mathcal B.
		\]
		By \eqref{eq:first-signs}, $w^{[j]}:=\psi_{h_1}^{[j]}-\psi_{h_2}^{[j]}$
		is nonnegative at every vertex and hence on each triangle.
		By Section~\ref{sec:reflection-comparison}, $\theta_j\to\theta$,
		$\eta_j\to\eta$ and $w^{[j]}\to w$ uniformly on $D_1$.
		
		Fix $\epsilon>0$ and put $v=\eta_j^2/(w^{[j]}+\epsilon)$.
		On each triangle the chain rule gives
		\[
		dv=\frac{2\eta_j}{w^{[j]}+\epsilon}
		\sum_{e\in\mathcal B}\partial_e\zeta(\theta_j)\,d\psi_{u_e}^{[j]}
		-\frac{\eta_j^2}{(w^{[j]}+\epsilon)^2}\,dw^{[j]},
		\]
		where $\partial_e$ denotes differentiation in the coordinate indexed by $e$.
		Since $d(v\,db^{[j]})=-db^{[j]}\wedge dv$ and the integrals over
		common edges cancel, Stokes' formula gives
		\begin{equation}\label{eq:cutoff-stokes}
			\begin{aligned}
				\int_{\partial D_1}\frac{\eta_j^2}{w^{[j]}+\epsilon}\,db^{[j]}
				&=\int_{D_1}\frac{\eta_j^2}{(w^{[j]}+\epsilon)^2}
				\det D(b^{[j]},w^{[j]})\,d\Leb^2\\
				&\quad-2\sum_{e\in\mathcal B}\int_{D_1}
				\frac{\eta_j\,\partial_e\zeta(\theta_j)}{w^{[j]}+\epsilon}
				\det D(b^{[j]},\psi_{u_e}^{[j]})\,d\Leb^2.
			\end{aligned}
		\end{equation}
		
		\par\smallskip
		\noindent\emph{Step 2.}\enspace
		Take all four sides of $D_1$ in $\mathcal B$. Then
		$\eta_j|_{\partial D_1}=0$, so the left-hand side of
		\eqref{eq:cutoff-stokes} vanishes.
		By \eqref{eq:rotated-trace} and compactness,
		\[
		\dist\bigl(\theta(\partial D_1),\supp\zeta\bigr)>0.
		\]
		Since $\theta_j\to\theta$ uniformly, there is a neighborhood
		$U$ of $\partial D_1$ in $D_1$ such that
		$\theta_j(U)\cap\supp\zeta=\varnothing$ for all $j\ge j_0$.
		Hence
		\[
		\bigcup_{j\ge j_0}\supp\eta_j\subset D_1\setminus U\Subset D_1^\circ.
		\]
		For fixed $\epsilon>0$ the coefficients of the determinants in
		\eqref{eq:cutoff-stokes} converge uniformly.
		Since $\sigma=\Gamma(h_1;b)-\Gamma(h_2;b)$, applying
		\eqref{eq:jac-limit} to $(b,h_1)$, $(b,h_2)$ and $(b,u_e)$ gives
		\begin{equation}\label{eq:cutoff-energy}
			I_\epsilon
			=2\sum_{e\in\mathcal B}\int_{D_1}
			\frac{\eta\,\partial_e\zeta(\theta)}{w+\epsilon}\,d\Gamma(u_e;b).
		\end{equation}
		
		By Lemma~\ref{lem:density-estimates}\textup{(i)},
		\[
		I_\epsilon\le
		\frac{2|\mathcal B|\|\nabla\zeta\|_\infty}{\sqrt{p_c-1}}
		\int_{D_1}\frac{\eta\sqrt{\sigma'}}{w+\epsilon}\,d\Lambda.
		\]
		Cauchy--Schwarz now gives
		\begin{equation}\label{eq:cutoff-bound}
			\int_A\frac{d\sigma}{(w+\epsilon)^2}
			\le I_\epsilon
			\le\frac{2|\mathcal B|\|\nabla\zeta\|_\infty}{\sqrt{p_c-1}}
			I_\epsilon^{1/2}\Lambda(D_1)^{1/2}.
		\end{equation}
		Since $\Lambda(D_1)<\infty$ and $\zeta$ is independent of $\epsilon$,
		this proves \eqref{eq:common-log}.
	\end{proof}
	
	\begin{lemma}\label{lem:log-test}
		For $\epsilon>0$ and $r\ge0$, put $F_\epsilon(r)=\log(1+r/\epsilon)$.
		Let $O\subset D_1^\circ$ be open and let
		$\varphi\in C_c^\infty(\R^2)$ satisfy
		$O\cap\widetilde\Phi^{-1}(\supp\varphi)\Subset O$.
		Then, for every $\epsilon>0$,
		\begin{equation}\label{eq:log-test}
			-\int_O F_\epsilon(w)\,\partial_t\varphi(\Phi)\,d\Gamma[g]
			=\int_O\frac{\varphi(\Phi)}{w+\epsilon}\,d\mu.
		\end{equation}
	\end{lemma}
	
	\begin{proof}
		Put $\Phi^{[j]}=(g^{[j]},\psi_g^{[j]})$.
		To localize the integrals to $O$, choose $\kappa\in C_c^\infty(O)$ equal to one near
		$O\cap\widetilde\Phi^{-1}(\supp\varphi)$ and extend it by zero.
		Since $\widetilde\Phi(\supp\nabla\kappa)\cap\supp\varphi=\varnothing$
		and $\Phi^{[j]}\to\widetilde\Phi$ uniformly,
		$\varphi(\Phi^{[j]})\,d\kappa=0$ for all large $j$.
		
		Since $F_\epsilon'(r)=1/(r+\epsilon)$ and
		$dg^{[j]}\wedge dg^{[j]}=0$, Stokes' formula applied on each
		triangle to $\kappa F_\epsilon(w^{[j]})\varphi(\Phi^{[j]})\,dg^{[j]}$ gives
		\begin{equation}\label{eq:test-stokes}
			\begin{aligned}
				&-\int_{\partial D_1}
				\kappa F_\epsilon(w^{[j]})\varphi(\Phi^{[j]})\,dg^{[j]}\\
				&\qquad=\int_{D_1}\frac{\kappa\varphi(\Phi^{[j]})}{w^{[j]}+\epsilon}
				\det D(g^{[j]},w^{[j]})\,d\Leb^2\\
				&\qquad\quad+\int_{D_1}
				\kappa F_\epsilon(w^{[j]})\,\partial_t\varphi(\Phi^{[j]})
				\det D\Phi^{[j]}\,d\Leb^2.
			\end{aligned}
		\end{equation}
		Since $\supp\kappa\Subset O$, the boundary integral vanishes.
		Both coefficients on the right converge uniformly and have
		support in $\supp\kappa$. By Lemma~\ref{lem:interior-jacobian}
		applied to $(g,h_1)$, $(g,h_2)$ and $(g,g)$,
		\[
		0=\int_O\frac{\kappa\varphi(\Phi)}{w+\epsilon}\,d\mu
		+\int_O\kappa F_\epsilon(w)\,\partial_t\varphi(\Phi)\,d\Gamma[g].
		\]
		Since $\kappa=1$ on $O\cap\widetilde\Phi^{-1}(\supp\varphi)$
		and $\supp\partial_t\varphi\subset\supp\varphi$, this gives
		\eqref{eq:log-test}.
	\end{proof}

	\subsection{Propagation of zeros}
	
	\begin{proposition}\label{prop:interior-strict}
		For every $z\in D_1^\circ$,
		$w(z)=\widetilde\psi_g(z)-q_\ast\widetilde\psi_{\widehat g}(z)>0$.
	\end{proposition}
	
	We first use the logarithmic estimate to rule out a zero and a
	positive value on the same vertical line, up to a null set of lines.
	
	\begin{lemma}\label{lem:vertical-log}
		Let $O\Subset D_1^\circ$ and $V=I\times J$ be as in
		Proposition~\ref{cor:vertical-intervals} for $\widetilde\Phi$ on $D_1$.
		Let $W\in C(V)$ satisfy $w=W\circ\widetilde\Phi$ on $O$.
		Then for almost every $s\in I$, either $W(s,t)=0$ for every
		$t\in J$ or $W(s,t)>0$ for every $t\in J$.
	\end{lemma}
	
	\begin{proof}
		By \eqref{eq:first-signs} and $\widetilde\Phi(O)=V$,
		$0\le W\le\|w\|_{C(D_1)}$ on $V$.
		With $F_\epsilon$ as in Lemma~\ref{lem:log-test},
		it suffices to prove
		\begin{equation}\label{eq:vertical-log-oscillation}
			\sup_{\epsilon>0}\int_I
			\bigl(\osc_{t\in J} F_\epsilon(W(s,t))\bigr)^2\,ds<\infty.
		\end{equation}
		Indeed, if $W(s,t_0)=0<W(s,t_1)$, then
		\[
		\osc_{t\in J}F_{1/n}(W(s,t))
		\ge \log(1+nW(s,t_1))\longrightarrow\infty.
		\]
		By continuity, the oscillation is unchanged if the
		supremum and infimum are taken over the rational
		points of $J$. Hence it is measurable in $s$.  By Fatou's lemma and
		\eqref{eq:vertical-log-oscillation},
		\[
		\int_I\liminf_{n\to\infty}
		\bigl(\osc_{t\in J} F_{1/n}(W(s,t))\bigr)^2\,ds<\infty.
		\]
		Thus the set of such $s$ has measure zero.
		
		In Step~1 we bound $\|\partial_t F_\epsilon(W)\|_{L^2(V)}$
		independently of $\epsilon$. In Step~2 we integrate along
		$\{s\}\times J$ to obtain \eqref{eq:vertical-log-oscillation}.
		
		\par\smallskip
		\noindent\emph{Step 1.}\enspace
		Fix $\epsilon>0$ and $\varphi\in C_c^\infty(V)$.
		By \eqref{eq:chart}, we have
		$
		O\cap\widetilde\Phi^{-1}(\supp\varphi)\Subset O$ and $
		\Phi_*(\Gamma[g]|_O)=\Leb^2|_V.
		$
		Extend $\varphi$ by zero. Since $w=W\circ\widetilde\Phi$ on $O$,
		the change of variables above and Lemma~\ref{lem:log-test} give
		\[
		\begin{aligned}
			-\int_V F_\epsilon(W)\,\partial_t\varphi\,ds\,dt
			=-\int_O F_\epsilon(w)\,\partial_t\varphi(\Phi)\,d\Gamma[g]=\int_O\frac{\varphi(\Phi)}{w+\epsilon}\,d\mu.
		\end{aligned}
		\]
		Apply \eqref{eq:weighted-duality} with
		$\xi=\mathbf1_O\,\varphi(\widetilde\Phi)$ and $A=\overline O$.
		Since $\overline O\subset D_1^\circ$, \eqref{eq:common-log} gives
		\[
		\begin{aligned}
			\left|\int_V F_\epsilon(W)\,\partial_t\varphi\,ds\,dt\right|^2
			\le 2\int_O|\varphi(\Phi)|^2\,d\Gamma[g]\,
			\int_{\overline O}\frac{d\sigma}{(w+\epsilon)^2}\lesssim_O \|\varphi\|_{L^2(V)}^2.
		\end{aligned}
		\]
		By density of $C_c^\infty(V)$ in $L^2(V)$ and the Riesz representation
		theorem, the weak derivative $G_\epsilon=\partial_t F_\epsilon(W)$
		belongs to $L^2(V)$ and
		$\|G_\epsilon\|_{L^2(V)}\lesssim_O 1$.
		
		\par\smallskip
		\noindent\emph{Step 2.}\enspace
		For $\alpha\in C_c^\infty(I)$ and $\beta\in C_c^\infty(J)$,
		take $\varphi(s,t)=\alpha(s)\beta(t)$. By Step~1 and Fubini's theorem,
		\[
		\int_I\alpha(s)\int_J\bigl[
		F_\epsilon(W(s,t))\beta'(t)+G_\epsilon(s,t)\beta(t)
		\bigr]\,dt\,ds=0.
		\]
		For each $\beta$ the inner integral vanishes for almost every $s$.
		Take a countable subset of $C_c^\infty(J)$ dense in $W^{1,2}_0(J)$.
		Outside a single null set, $G_\epsilon(s,\cdot)\in L^2(J)$ and
		the identity holds for every $\beta$ in this subset. By density,
		\[
		-\int_J F_\epsilon(W(s,t))\beta'(t)\,dt
		=\int_J G_\epsilon(s,t)\beta(t)\,dt
		\qquad\text{for every }\beta\in C_c^\infty(J).
		\]
		Thus $F_\epsilon(W(s,\cdot))\in W^{1,2}(J)$. By continuity it
		agrees everywhere with its absolutely continuous representative.
		For $t_0<t_1$ in $J$, Cauchy--Schwarz gives
		\[
		\begin{aligned}
			|F_\epsilon(W(s,t_1))-F_\epsilon(W(s,t_0))|^2
			=\left|\int_{t_0}^{t_1}G_\epsilon(s,t)\,dt\right|^2\le |J|\int_J|G_\epsilon(s,t)|^2\,dt.
		\end{aligned}
		\]
		Taking the supremum over $t_0,t_1$ and integrating in $s$, we obtain
		\[
		\int_I\bigl(\osc_{t\in J}F_\epsilon(W(s,t))\bigr)^2\,ds
		\le |J|\,\|G_\epsilon\|_{L^2(V)}^2\lesssim_O |J|.
		\qedhere
		\]
	\end{proof}
	
	\begin{proof}[Proof of Proposition~\ref{prop:interior-strict}]
		Put $Z=\{z\in D_1^\circ:w(z)=0\}$. By \eqref{eq:first-signs}
		and continuity, we have $	w\ge0 \text{ on }D_1 $ and 
		\[
		\lim_{y\uparrow0}w(-1/2,y)=w(-1/2,0)>0.
		\]
		Thus $Z$ is a proper closed subset of $D_1^\circ$.
		To prove $Z=\varnothing$, it therefore suffices to show that $Z$
		is open in the connected set $D_1^\circ$.
		
		Since $w$ is constant on each hole, it remains to consider
		$z\in Z\cap\mathbf K_{D_1}$. By Propositions~\ref{lem:first-rescaling}
		and~\ref{cor:vertical-intervals}, choose $O$ and $W\in C(I\times J)$
		as in Lemma~\ref{lem:vertical-log}, with
		\[
		z\in O\Subset D_1^\circ,\qquad
		\widetilde\Phi(O)=V=I\times J,\qquad
		w=W\circ\widetilde\Phi\quad\text{on }O.
		\]
		To prove $O\subset Z$, it suffices to show that $S=I$, where
		\[
		S=\bigcap_{t\in J}\{s\in I:W(s,t)=0\}.
		\]
		By continuity of $W$, $S$ is closed in $I$.
		In Step~1 we use the holes to show that $S$ is open in $I$.
		In Step~2 we use $w(z)=0$ to show that $S\ne\varnothing$.
		Then $S=I$ by connectedness.
		
		\par\smallskip
		\noindent\emph{Step 1.}\enspace
		Suppose $x\in O\cap\mathbf O'$ for some hole $\mathbf O'$ and $w(x)=0$.
		We show that $\widetilde g(x)$ is an interior point of $S$.
		Choose an open ball $\widetilde B$ centered at $x$ with
		$\overline{\widetilde B}\subset O\cap\mathbf O'$.
		Since both conjugates are constant on $\mathbf O'$,
		\[
		w|_{\widetilde B}=0,\qquad
		\widetilde\psi_g|_{\widetilde B}=\widetilde\psi_g(x).
		\]
		By Proposition~\ref{lem:first-rescaling}\textup{(ii)}, $g$ is
		nonconstant on $\partial\mathbf O'$. Its harmonic extension
		is real analytic and nonconstant on $\mathbf O'$, hence nonconstant
		on $\widetilde B$. By the strong maximum principle,
		\[
		\inf_{\widetilde B}\widetilde g<\widetilde g(x)<\sup_{\widetilde B}\widetilde g.
		\]
		As $\widetilde B$ is connected, the interval
		$I_0=(\inf_{\widetilde B}\widetilde g,\sup_{\widetilde B}\widetilde g)$
		satisfies
		\[
		I_0\times\{\widetilde\psi_g(x)\}
		\subset\widetilde\Phi(\widetilde B)\subset\{W=0\}.
		\]
		Thus every vertical line over $I_0$ contains a zero of $W$.
		By Lemma~\ref{lem:vertical-log}, $\Leb^1(I_0\setminus S)=0$.
		Since $I_0\setminus S$ is open, it is empty. Hence
		$\widetilde g(x)\in I_0\subset S$.
		See Figure~\ref{fig:zero-columns}.
		
		Now fix $s\in S$. By Proposition~\ref{cor:vertical-intervals},
		\[
		(\{s\}\times J)\cap\widetilde\Phi(O\setminus\mathbf K_{D_1})
		\ne\varnothing.
		\]
		Choose $x\in O\setminus\mathbf K_{D_1}$ with $\widetilde g(x)=s$.
		Then $w(x)=W(s,\widetilde\psi_g(x))=0$. By the preceding argument,
		$s$ is an interior point of $S$. Hence $S$ is open in $I$.
		
		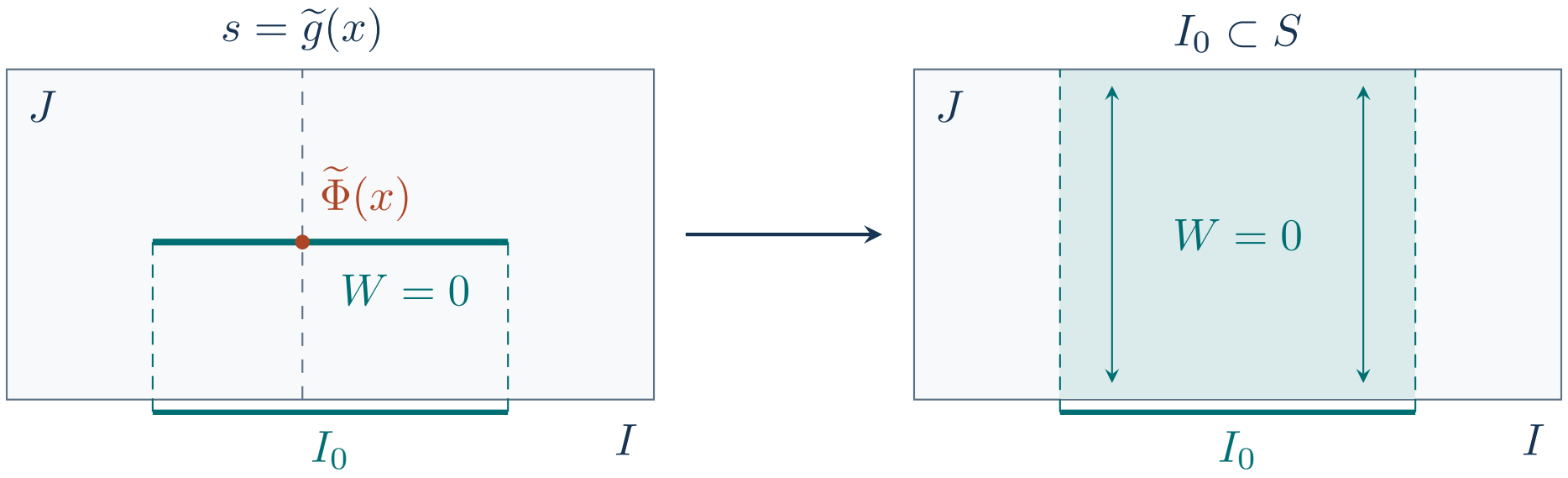
\begin{figure}[!htb]
			\centering
			\begin{tikzpicture}[x=1cm,y=1cm,>=stealth,font=\small,text=navy]
				\foreach \a in {0,7.15}{
					\begin{scope}[shift={(\a,0)}]
						\fill[navy!3] (0,0) rectangle (5.1,2.6);
						\draw[navy!70,thin] (0,0) rectangle (5.1,2.6);
						\node[below] at (4.88,-.06) {$I$};
						\node[right] at (.03,2.31) {$J$};
						\draw[water,very thick] (1.15,-.1)--(3.95,-.1)
						node[midway,below] {$I_0$};
					\end{scope}
				}
				\draw[water,densely dashed] (1.15,1.24)--(1.15,-.1);
				\draw[water,densely dashed] (3.95,1.24)--(3.95,-.1);
				\draw[navy!70,dashed] (2.33,0)--(2.33,2.6);
				\draw[water,line width=1.5pt] (1.15,1.24)--(3.95,1.24);
				\fill[rust] (2.33,1.24) circle (1.65pt);
				\node[above right,rust] at (2.33,1.27) {$\widetilde\Phi(x)$};
				\node[above] at (2.33,2.6) {$s=\widetilde g(x)$};
				\node[water,below] at (3.14,1.12) {$W=0$};
				\draw[->,navy,thick] (5.35,1.3)--(6.9,1.3);
				\begin{scope}[shift={(7.15,0)}]
					\fill[water!14] (1.15,.01) rectangle (3.95,2.59);
					\foreach \x in {1.15,3.95}{
						\draw[water,densely dashed] (\x,-.1)--(\x,2.6);
					}
					\foreach \x in {1.56,3.54}{
						\draw[water,thin,<->] (\x,.13)--(\x,2.47);
					}
					\node[water] at (2.55,1.3) {$W=0$};
					\node[above] at (2.55,2.6) {$I_0\subset S$};
				\end{scope}
			\end{tikzpicture}
			\caption{A zero in a hole gives a horizontal interval of zeros
				through $\widetilde\Phi(x)$. By Lemma~\ref{lem:vertical-log}
				and continuity, $W$ vanishes on $I_0\times J$.}
			\label{fig:zero-columns}
		\end{figure}
		
		\par\smallskip
		\noindent\emph{Step 2.}\enspace
		The value $s=g(z)$ may belong to the exceptional set in
		Lemma~\ref{lem:vertical-log}.
		We therefore seek an interval of values of $s$ for which
		$W(s,\cdot)$ has a zero.
		If $w$ vanishes anywhere in $O\setminus\mathbf K_{D_1}$,
		Step~1 gives such an interval in $S$. We may thus assume
		\[
		O\cap Z\subset\mathbf K_{D_1}.
		\]
		By Proposition~\ref{lem:first-rescaling}\textup{(i)} and the remark
		preceding Proposition~\ref{cor:vertical-intervals}, \eqref{eq:osc-lower}
		holds on $D_1$ with $g$ and $d_g$. Choose $r>0$ so small that
		$\overline{\widetilde B(z,r)}\subset O$ and
		\[
		\diam_{d_g}\bigl(\mathbf K_{D_1}\cap\overline{\widetilde B(z,r)}\bigr)
		\le c_0\,\dist_{d_g}\bigl(\mathbf K_{D_1}\cap
		\overline{\widetilde B(z,r)},\partial D_1\bigr).
		\]
		Since $w=\widetilde\psi_{h_1}-\widetilde\psi_{h_2}\ge0$ and $w(z)=0$,
		\cite[Theorem~1.4(ii)]{WWZ} applied to $h_2,h_1$ in this order
		gives a continuum $C\subset\overline{\widetilde B(z,r)}$ with
		\[
		z\in C,\qquad C\cap\partial\widetilde B(z,r)\ne\varnothing,
		\qquad w|_C=0.
		\]
		By assumption $C\subset\mathbf K_{D_1}$. Since $C$ is nondegenerate
		and $g(C)$ is an interval, \eqref{eq:osc-lower} gives
		\[
		0<\diam_{d_g}C\lesssim\osc_C g=\Leb^1(g(C)).
		\]
		For each $s\in g(C)$, take $x\in C$ with $g(x)=s$.
		Then $W(s,\psi_g(x))=w(x)=0$. Lemma~\ref{lem:vertical-log} gives
		\[
		\Leb^1(g(C)\cap S)=\Leb^1(g(C))>0.
		\]
		
		Thus $S$ is nonempty, open and closed in the interval $I$.
		Hence $S=I$ and $W=0$ on $I\times J$. This gives $z\in O\subset Z$,
		so $Z$ is open in $D_1^\circ$ and therefore empty.
	\end{proof}

	\clearpage
	\section{Logarithmic estimates at the vertical side}\label{sec:boundary-log}
	
	\begin{proposition}\label{prop:nonconstant-side}
		For $b=g-q_\ast^{1/(p_c-1)}\widehat g$ on $\partial_R D_1$, we have
		$
		\osc_{\partial_R D_1} b>0 .
		$
	\end{proposition}
	
	If $b$ is constant on $\partial_R D_1$, we shall extend the estimate of
	Lemma~\ref{lem:common-log} to compact sets meeting $\partial_R D_1$.
	For this we first remove the support restriction in \eqref{eq:jac-limit}.
	
	\begin{lemma}\label{lem:boundary-jacobian}
		For the pairs $(f,h)$ of Section~\ref{sec:interpolants},
		\eqref{eq:jac-limit} holds for all $\xi_j,\xi\in C(D_1)$ with
		$\|\xi_j-\xi\|_{C(D_1)}\to0$.
	\end{lemma}
	
	\begin{proof}
		By Lemma~\ref{lem:interior-jacobian}, \eqref{eq:jac-limit}
		holds if $\bigcup_j\supp\xi_j\Subset D_1^\circ$.
		To remove this restriction, put
		\[
		N_\delta=\{x\in D_1:\dist(x,\partial D_1)<\delta\}.
		\]
		It suffices to prove
		\begin{equation}\label{eq:boundary-vanishing}
			\lim_{\delta\downarrow0}\limsup_{j\to\infty}
			|\nu_j|(N_\delta)=0.
		\end{equation}
		
		Indeed, assume that \eqref{eq:boundary-vanishing} holds.
		Fix $\delta>0$ and choose $\chi_\delta\in C_c(D_1^\circ)$ with
		$
		0\le\chi_\delta\le1,\ 
		\chi_\delta=1 \text{ on }D_1\setminus N_\delta.
		$
		Since
		\[
		\|\chi_\delta(\xi_j-\xi)\|_{C(D_1)}
		\le\|\xi_j-\xi\|_{C(D_1)}\longrightarrow0,\qquad
		\bigcup_j\supp(\chi_\delta\xi_j)
		\subseteq\supp\chi_\delta\Subset D_1^\circ,
		\]
		Lemma~\ref{lem:interior-jacobian} gives
		\[
		\lim_{j\to\infty}\int_{D_1}\chi_\delta\xi_j\,d\nu_j
		=\int_{D_1}\chi_\delta\xi\,d\Gamma(h;f).
		\]
		As $1-\chi_\delta=0$ on $D_1\setminus N_\delta$,
		\[
		\begin{aligned}
			&\limsup_{j\to\infty}
			\left|\int_{D_1}\xi_j\,d\nu_j
			-\int_{D_1}\xi\,d\Gamma(h;f)\right|\\
			&\quad\le
			\limsup_{j\to\infty}
			\left|\int_{N_\delta}(1-\chi_\delta)\xi_j\,d\nu_j\right|
			+\left|\int_{N_\delta}(1-\chi_\delta)\xi\,d\Gamma(h;f)\right|\\
			&\quad\le
			\sup_j\|\xi_j\|_{C(D_1)}
			\limsup_{j\to\infty}|\nu_j|(N_\delta)
			+\|\xi\|_{C(D_1)}|\Gamma(h;f)|(N_\delta).
		\end{aligned}
		\]
		Uniform convergence gives $\sup_j\|\xi_j\|_{C(D_1)}<\infty$.
		Since $N_\delta\downarrow\partial D_1$, the energy-measure
		H\"older inequality and \eqref{eq:restriction} give
		\[
		\begin{aligned}
			\lim_{\delta\downarrow0}|\Gamma(h;f)|(N_\delta)
			=|\Gamma(h;f)|(\partial D_1)\le\Gamma[h](\partial D_1)^{1-1/p_c}
			\Gamma[f](\partial D_1)^{1/p_c}=0.
		\end{aligned}
		\]
		Letting $\delta\downarrow0$ and using \eqref{eq:boundary-vanishing},
		we obtain \eqref{eq:jac-limit}.
		
		We now prove \eqref{eq:boundary-vanishing} in two steps.
		
		\par\smallskip
		\noindent\emph{Step 1. }\enspace
		We prove that $|\nu_j|(Q')\lesssim\Lambda(Q')$
		for every retained level-$j$ square $Q'\subset D_1$.
		
		Let $a,a'$ be opposite vertices of $Q'$.
		For each vertex $v$ of $Q'$ and $x\in B(v,3^{-j})$,
		\[
		|x-a|\le(1+\sqrt2)3^{-j}<2|a-a'|.
		\]
		By quasisymmetry and \eqref{eq:cell-regularity} applied
		to $d_g$ and $\Gamma[g]$ on $\mathbf K_{D_1}$ as in
		Proposition~\ref{prop:limit-oscillation}\textup{(i)},
		\[
		d_g(x,a)\lesssim d_g(a,a')
		\le\diam_{d_g}(Q'\cap\mathbf K_{D_1})
		\asymp\Gamma[g](Q')^{1/p_c}.
		\]
		By the coordinate estimates in the proof of that proposition,
		\[
		|g(x)-g(a)|\lesssim\Gamma[g](Q')^{1/p_c},\qquad
		|\psi_g(v)-\psi_g(a)|\lesssim\Gamma[g](Q')^{1-1/p_c}.
		\]
		In particular,
		\[
		\left|g_{B(v,3^{-j})}-g(a)\right|
		\le\fint_{B(v,3^{-j})}|g(x)-g(a)|\,dm(x)
		\lesssim\Gamma[g](Q')^{1/p_c}.
		\]
		
		For $h_2$ and $u_e$, apply the same estimates on
		$\mathcal R Q'$ and $S_eQ'$, respectively, using
		\[
		\Gamma[h_2](Q')=\ell^{p_c}\Gamma_1[g](\mathcal R Q'),\qquad
		\Gamma[u_e](Q')=\Gamma[g](S_eQ').
		\]
		Since $b|_{\mathbf K_{D_1}}=g-h_2$ and
		$\psi_{h_2}=\ell^{p_c-1}\psi_g\circ\mathcal R$,
		the vertex values in Section~\ref{sec:interpolants} give
		\[
		\osc_{Q'}f^{[j]}\lesssim\Lambda(Q')^{1/p_c},\qquad
		\osc_{Q'}\psi_h^{[j]}\lesssim\Lambda(Q')^{1-1/p_c}.
		\]
		By affinity on each of the two triangles $\tau$ of $Q'$,
		\[
		\begin{aligned}
			|\nu_j|(Q')
			=\sum_{\tau\subset Q'}
			\Leb^2\bigl((f^{[j]},\psi_h^{[j]})(\tau)\bigr)\le 2\,\osc_{Q'}f^{[j]}\,\osc_{Q'}\psi_h^{[j]}
			\lesssim\Lambda(Q').
		\end{aligned}
		\]
		If $Q'$ lies in a closed hole, then $\psi_h^{[j]}$ is
		constant on $Q'$ and $|\nu_j|(Q')=0$.
		
		\par\smallskip
		\noindent\emph{Step 2. }\enspace
		Fix $\delta>0$ and take $j$ with $\sqrt2\,3^{-j}<\delta$.
		For every level-$j$ square $Q'$ meeting $N_\delta$,
		\[
		\sup_{x\in Q'}\dist(x,\partial D_1)
		\le\dist(Q',\partial D_1)+\diam Q'
		<\delta+\sqrt2\,3^{-j}<2\delta.
		\]
		Thus $Q'\subset N_{2\delta}$. By Step~1 and
		$\Lambda(\partial Q')=0$ from \eqref{eq:restriction},
		\[
		|\nu_j|(N_\delta)
		\le\sum_{Q'\cap N_\delta\ne\varnothing}|\nu_j|(Q')
		\lesssim\sum_{Q'\cap N_\delta\ne\varnothing}\Lambda(Q')
		\le\Lambda(N_{2\delta}),
		\]
		where both sums are over retained level-$j$ squares.
		Since $\Lambda(D_1)<\infty$ and $\Lambda(\partial D_1)=0$,
		\[
		\lim_{\delta\downarrow0}\limsup_{j\to\infty}|\nu_j|(N_\delta)
		\lesssim\lim_{\delta\downarrow0}\Lambda(N_{2\delta})
		=\Lambda(\partial D_1)=0.
		\]
		This proves \eqref{eq:boundary-vanishing} and completes the proof.
	\end{proof}

	\begin{lemma}\label{lem:side-upper}
		Suppose that $\osc_{\partial_R D_1} b=0$. For every compact $A\subset(-1,0]\times(-1,0)$,
		\[
		L_\epsilon(A):=\int_A\frac{d\sigma}{(w+\epsilon)^2}\lesssim_A 1,
		\qquad \epsilon>0.
		\]
	\end{lemma}
	
	\begin{proof}
		In \eqref{eq:cutoff-stokes} let $\mathcal B$ consist of the three sides other than $\partial_R D_1$. Since $\eta_j|_e=0$ for $e\in\mathcal B$
		and $b^{[j]}|_{\partial_R D_1}=b|_{\partial_R D_1}$ is constant,
		\[
		\int_{\partial D_1}\frac{\eta_j^2}{w^{[j]}+\epsilon}\,db^{[j]}
		=\int_{\partial_R D_1}\frac{\eta_j^2}{w^{[j]}+\epsilon}\,db^{[j]}=0 .
		\]
		Letting $j\to\infty$, Lemma~\ref{lem:boundary-jacobian} gives \eqref{eq:cutoff-energy}. By \eqref{eq:cutoff-bound},
		\[
		L_\epsilon(A)\le I_\epsilon
		\le\frac{4|\mathcal B|^2\|\nabla\zeta\|_\infty^2}{p_c-1}
		\Lambda(D_1)\lesssim_A 1 .\qedhere
		\]
	\end{proof}
	
	\begin{proof}[Proof of Proposition~\ref{prop:nonconstant-side}]
		Suppose that $\osc_{\partial_R D_1}b=0$.
		By Lemma~\ref{lem:side-upper},
		$
		\sup_{\epsilon>0}L_\epsilon(A)<\infty$
		for every compact $A\subset(-1,0]\times(-1,0).$
		It suffices to find one such $A$ and a constant $c>0$ with
		\[
		L_\epsilon(A)\gtrsim\log^2(1+c/\epsilon),
		\qquad \epsilon>0.
		\]
		Indeed, letting $\epsilon\downarrow0$ would then give
		$\sup_{\epsilon>0}L_\epsilon(A)=\infty$, a contradiction.
		
		\par\smallskip
		\noindent\emph{Step 1.}\enspace
		We first choose a compact set $A\subset(-1,0]\times(-1,0)$,
		a nonnegative $\varphi\in C_c^\infty(\R^2)$ and a relative
		ball $B\subset\mathbf K_{D_1}\cap D_1^\circ$ such that
		\[
		D_1\cap\widetilde\Phi^{-1}(\supp\varphi)\subset A,\qquad
		-\partial_t\varphi(\widetilde\Phi)\ge0
		\quad\text{on }D_1,
		\]
		and
		\[
		\inf_B w>0,\qquad
		\inf_B\bigl(-\partial_t\varphi(\Phi)\bigr)>0,\qquad
		\Gamma[g](B)>0.
		\]
		
		Fix $z_0=(0,y_0)$ with $-1<y_0<0$.
		By Proposition~\ref{lem:first-rescaling}\textup{(ii)},
		$\{\widetilde\psi_g=0\}\cap D_1=\partial_R D_1$
		and $g(0,\cdot)$ is strictly increasing on $[-1,0]$. Hence
		\[
		D_1\cap\widetilde\Phi^{-1}(g(z_0),0)
		=\{(0,y)\in\partial_R D_1:g(0,y)=g(0,y_0)\}
		=\{z_0\}.
		\]
		By compactness,
		\[
		\dist\bigl((g(z_0),0),
		\widetilde\Phi(\partial_L D_1\cup\partial_B D_1
		\cup\partial_T D_1)\bigr)>0.
		\]
		Choose a bounded open interval $I\ni g(z_0)$ and $\delta>0$
		so that
		\[
		A:=D_1\cap\widetilde\Phi^{-1}
		(\overline I\times[0,\delta])
		\subset(-1,0]\times(-1,0).
		\]
		Then $A$ is compact.
		
		Since every level-$n$ square in the rightmost column of $D_1$
		is retained,
		\[
		\{-3^{-n}\}\times[-1,0]\subset\mathbf K_{D_1},\qquad
		z_n:=(-3^{-n},y_0)\longrightarrow z_0.
		\]
		By continuity, \eqref{eq:first-signs} and
		Proposition~\ref{prop:interior-strict},
		\[
		\Phi(z_n)\longrightarrow(g(z_0),0),\qquad
		\psi_g(z_n)>0,\qquad w(z_n)>0.
		\]
		Fix $z=z_n$ with $\Phi(z)\in I\times(0,\delta)$.
		Choose nonnegative $\chi\in C_c^\infty(I)$ and
		$\beta\in C_c^\infty((-\delta,\delta))$ with
		\[
		\chi(g(z))>0,\qquad
		\beta'\le0\quad\text{on }[0,\infty),\qquad
		\beta'(\psi_g(z))<0.
		\]
		Set $\varphi(s,t)=\chi(s)\beta(t)$. Since
		$\widetilde\psi_g\ge0$ on $D_1$,
		\[
		D_1\cap\widetilde\Phi^{-1}(\supp\varphi)\subset A,\qquad
		-\partial_t\varphi(\widetilde\Phi)
		=-\chi(\widetilde g)\beta'(\widetilde\psi_g)\ge0.
		\]
		At $z$ we have $w(z)>0$ and
		$-\chi(g(z))\beta'(\psi_g(z))>0$.
		By continuity and \eqref{eq:packing-data} in
		Proposition~\ref{lem:first-rescaling}\textup{(i)},
		every sufficiently small $d_g$-ball $B$ centered at $z$
		in $\mathbf K_{D_1}$ has the required properties.
		
		\par\smallskip
		\noindent\emph{Step 2.}\enspace
		For the set $A$ in Step~1, we prove
		$
		L_\epsilon(A)\gtrsim\log^2(1+c/\epsilon),
		\  \epsilon>0,
		$
		where we fix
		\[
		c=\min\left\{\inf_B w,\,
		\inf_B\bigl(-\partial_t\varphi(\Phi)\bigr)\right\}>0.
		\]
		
		Fix $\epsilon>0$. By \eqref{eq:first-signs} and linear
		interpolation, $w^{[j]}=0$ on $\partial_R D_1$,
		so $F_\epsilon(w^{[j]})=0$ there.
		For $e\in\{\partial_L D_1,\partial_B D_1,\partial_T D_1\}$,
		Step~1 gives
		$
		e\cap A=\varnothing$ and $
		\dist\bigl(\widetilde\Phi(e),\supp\varphi\bigr)>0.
		$
		Since $\Phi^{[j]}\to\widetilde\Phi$ uniformly on $D_1$,
		$\varphi(\Phi^{[j]})|_e=0$ for all sufficiently large $j$.
		Hence
		\[
		\int_{\partial D_1}
		F_\epsilon(w^{[j]})\varphi(\Phi^{[j]})\,dg^{[j]}=0.
		\]
		Apply Stokes' formula as in \eqref{eq:test-stokes} with
		$\kappa\equiv1$. For fixed $\epsilon>0$, both coefficients
		in the area integrals converge uniformly on $D_1$. Since
		$
		w^{[j]}=\psi_{h_1}^{[j]}-\psi_{h_2}^{[j]}$ and $
		\mu=\Gamma(h_1;g)-\Gamma(h_2;g),$
		Lemma~\ref{lem:boundary-jacobian} with $f=g$ and
		$h\in\{h_1,h_2\}$ gives, as $j\to\infty$,
		\begin{equation}\label{eq:side-test}
			-\int_{D_1}F_\epsilon(w)\,
			\partial_t\varphi(\Phi)\,d\Gamma[g]
			=\int_{D_1}\frac{\varphi(\Phi)}{w+\epsilon}\,d\mu.
		\end{equation}
		
		Since $F_\epsilon(w)\ge\log(1+c/\epsilon)$ on $B$,
		Step~1 and \eqref{eq:side-test} give
		\[
		\begin{aligned}
			c\,\Gamma[g](B)\log(1+c/\epsilon)
			\le-\int_B F_\epsilon(w)\,
			\partial_t\varphi(\Phi)\,d\Gamma[g]\le-\int_{D_1}F_\epsilon(w)\,
			\partial_t\varphi(\Phi)\,d\Gamma[g]=\int_{D_1}\frac{\varphi(\Phi)}{w+\epsilon}\,d\mu.
		\end{aligned}
		\]
		Since $\varphi(\widetilde\Phi)=0$ on $D_1\setminus A$,
		\eqref{eq:weighted-duality} gives
		\[
		c^2\Gamma[g](B)^2\log^2(1+c/\epsilon)
		\le 2\left(\int_{D_1}|\varphi(\Phi)|^2\,d\Gamma[g]\right)
		L_\epsilon(A).
		\]
		Since $c\,\Gamma[g](B)>0$ and $B,c,\varphi$ are independent
		of $\epsilon$, this proves the required lower bound.
	\end{proof}

	\clearpage
	\section{Proof of Theorem~\ref{thm:main}}\label{sec:approach}
	
	\begin{proposition}\label{prop:constant-side}
		For $b=g-q_\ast^{1/(p_c-1)}\widehat g$ on $\partial_R D_1$,
		we have $\osc_{\partial_R D_1}b=0$.
	\end{proposition}
	
	To prove Proposition~\ref{prop:constant-side}, it suffices to show that
	\begin{equation}\label{eq:trace-endpoints}
		b(0,t)\in\{b(0,t_-),b(0,t_+)\}
		\qquad\text{for all triadic }-1<t_-<t<t_+<0.
	\end{equation}
	Indeed, assume \eqref{eq:trace-endpoints} and fix any two triadic
	points $-1<t_-<t_+<0$. For each $t\in(t_-,t_+)$, choose triadic
	$t_n\in(t_-,t_+)$ with $t_n\to t$. By continuity,
	\[
	b(0,t)=\lim_{n\to\infty}b(0,t_n)
	\in\{b(0,t_-),b(0,t_+)\}.
	\]
	If $b(0,t_-)\ne b(0,t_+)$, the intermediate value theorem gives
	$t\in(t_-,t_+)$ with
	\[
	b(0,t)=\frac{b(0,t_-)+b(0,t_+)}{2}
	\notin\{b(0,t_-),b(0,t_+)\},
	\]
	a contradiction. Thus $b(0,t_-)=b(0,t_+)$ for every such pair.
	By density and continuity, $b$ is constant on
	$\partial_R D_1=\{0\}\times[-1,0]$.
	
	The first step in proving \eqref{eq:trace-endpoints} is to compare
the values of the difference map at an interior point and a suitably
chosen boundary point.
	
	\begin{lemma}\label{lem:ray}
		Let $\Omega\Subset D_1^\circ$ be an open grid rectangle.
		Let $h_1,h_2\in C(\mathbf K_{D_1})$ be $p_c$-harmonic in
		$\mathbf K_{D_1}\cap D_1^\circ$. With the planar extensions
		of \cite[Definitions~7.7 and~7.8]{WWZ}, set
		\[
		T=(u,v)=(\widetilde h_1-\widetilde h_2,\,
		\widetilde\psi_{h_1}-\widetilde\psi_{h_2}).
		\]
		For every $z\in\Omega\cap\mathbf K_{D_1}$ there exists
		$y\in\partial\Omega$ such that
		$
		u(y)=u(z)$ and $ v(y)\le v(z).
		$
	\end{lemma}
	
	\begin{proof}
		Fix $z\in\Omega\cap\mathbf K_{D_1}$. It suffices to prove
		\[
		T(\partial\Omega)\cap
		\bigl(\{u(z)\}\times(-\infty,v(z)]\bigr)\ne\varnothing.
		\]
		Suppose that this intersection is empty. Let $V$ be the
		connected component of $\R^2\setminus T(\partial\Omega)$
		containing $T(z)$. Then $V$ is open. Since the ray is connected
		and contains $T(z)$,
		\[
		\{u(z)\}\times(-\infty,v(z)]\subset V.
		\]
		Choose $t_0<\min_{\overline\Omega}v$. Then
		$(u(z),t_0)\in V\setminus T(\overline\Omega)$.
		By constancy of the degree on $V$,
		\[
		\deg(T,\Omega,y)=\deg(T,\Omega,(u(z),t_0))=0,
		\qquad y\in V.
		\]
		
		Set $F=\Omega\cap\mathbf K_{D_1}\cap T^{-1}(T(z))$.
		Since $T(z)\notin T(\partial\Omega)$,
		\[
		F=\overline\Omega\cap\mathbf K_{D_1}\cap T^{-1}(T(z)),
		\]
		so $F$ is closed in $\mathbf K_{D_1}$.
		Fix $x\in F$. Since $x\in\Omega\cap T^{-1}(V)$, we may apply
		\cite[Lemma~9.2]{WWZ} in cell coordinates with $h_2,h_1$
		in this order. There is an open set $U_x$ with
		$x\in U_x\subset\Omega$ such that $\osc_{U_x}v=0$ and 
		\[
		\osc_{U_x\cap\mathbf K_{D_1}}u=0.
		\]
		Since $T(x)=T(z)$, we have $U_x\cap\mathbf K_{D_1}\subset F$.
		Thus $F$ is also open in $\mathbf K_{D_1}$.
		As $z\in F$ and $\mathbf K_{D_1}$ is connected,
		$F=\mathbf K_{D_1}$, contrary to
		$F\subset\Omega\Subset D_1^\circ$ and
		$\partial_R D_1\subset\mathbf K_{D_1}$.
	\end{proof}

	Choose $q_\ast<\alpha_i<1$ with $\alpha_i\downarrow q_\ast$ and set
	\[
	b_i=\widetilde g_i-\alpha_i^{1/(p_c-1)}
	\widetilde{\widehat g}_i,\qquad
	w_i=\widetilde\psi_{g_i}-\alpha_i\widetilde\psi_{\widehat g_i}.
	\]
	By \eqref{eq:strong-convergence} and reflection,
	\begin{equation}\label{eq:trace-uniform}
		\|b_i-b\|_{C(D_1)}+\|w_i-w\|_{C(D_1)}
		\longrightarrow0.
	\end{equation}
	
	As in the proof of Proposition~\ref{lem:first-rescaling}\textup{(i)},
	$g_i$ and $\widehat g_i$ are harmonic in $\mathbf K_{D_1}\cap D_1^\circ$.
	By \cite[Lemma~7.9]{WWZ}, the comparison map of $g_i$ and
	$\alpha_i^{1/(p_c-1)}\widehat g_i$ is $(b_i,w_i)$.
	
	\begin{lemma}\label{lem:horizontal-points}
		Let $-1<t_-<t<t_+<0$ be triadic and put $s=-t$.
		For all sufficiently large $i$, one can choose
		$z_i=(x_i,t)\in\mathbf K_{D_1}$ with $-s<x_i<0$ and
		$y_i\in[-s,0)\times\{t_-,t_+\}$ so that
		\[
		z_i\longrightarrow(0,t),\qquad
		b_i(y_i)=b_i(z_i),\qquad
		w_i(y_i)\le w_i(z_i)<0.
		\]
	\end{lemma}
	
\begin{figure}[!htb]
		\centering
		\begin{tikzpicture}[font=\small,>=stealth,x=.91cm,y=.91cm,
			frame/.style={draw=navy,line width=.7pt},
			good/.style={draw=water,line width=1.3pt},
			blocked/.style={draw=rust,line width=1.25pt}]
			\begin{scope}
				\fill[navy!4] (0,0) rectangle (4.4,4.4);
				\fill[light] (1.4,1.4) rectangle (4.4,4.4);
				\draw[frame] (0,0) rectangle (4.4,4.4);
				\draw[blocked] (4.4,0)--(4.4,4.4);
				\draw[good] (1.4,4.4)--(1.4,1.4)--(4.4,1.4);
				\node[above] at (2.2,4.4) {$\partial_T D_1$};
				\node[right,rust] at (4.4,3.25) {$\partial_R D_1$};
				\node[water,left] at (1.38,2.92) {$\partial_L D_s$};
				\node[water,below] at (2.69,1.33) {$\partial_B D_s$};
				\node at (.59,.54) {$D_1$};
				\node at (2.9,3.12) {$D_s$};
				\fill[navy] (3.25,1.4) circle(2pt) node[above=2pt] {$z_i$};
				\draw[navy,->] (3.39,1.4)--(4.23,1.4);
				\filldraw[fill=white,draw=water,thick] (4.4,1.4) circle(2pt)
				node[right=2pt,text=navy] {$(0,t)$};
			\end{scope}
			\begin{scope}[shift={(7.55,0)}]
				\fill[light] (0,.56) rectangle (3.56,3.87);
				\draw[good] (0,.56)--(3.56,.56) (0,3.87)--(3.56,3.87);
				\draw[blocked] (0,.56)--(0,3.87) (3.56,.56)--(3.56,3.87);
				\draw[frame] (4.42,0)--(4.42,4.4) node[above] {$\partial_R D_1$};
				\draw[navy,dashed,thin] (0,2.02)--(4.42,2.02);
				\fill[navy] (2.72,2.02) circle(2pt) node[below=1pt] {$z_i$};
				\fill[water] (2.42,3.87) circle(2pt) node[above] {$y_i$};
				\node at (1.37,2.76) {$\Omega_i$};
				\foreach \y/\lab in {.56/t_-,2.02/t,3.87/t_+}{
					\fill[navy] (4.42,\y) circle(1.5pt) node[right] {$(0,\lab)$};}
				\node[below] at (0,.51) {$-s$};
				\node[below] at (3.56,.51) {$-\delta_i$};
			\end{scope}
		\end{tikzpicture}
		\caption{The points in Lemma~\ref{lem:horizontal-points}.
			Left, $z_i$ approaches the excluded endpoint $(0,t)$ along
			$\partial_B D_s$. Right, \eqref{eq:vertical-sides} excludes both
			vertical sides of $\overline\Omega_i$. The point $y_i$ is shown on
			the upper side.}
		\label{fig:comparison-points}
	\end{figure}
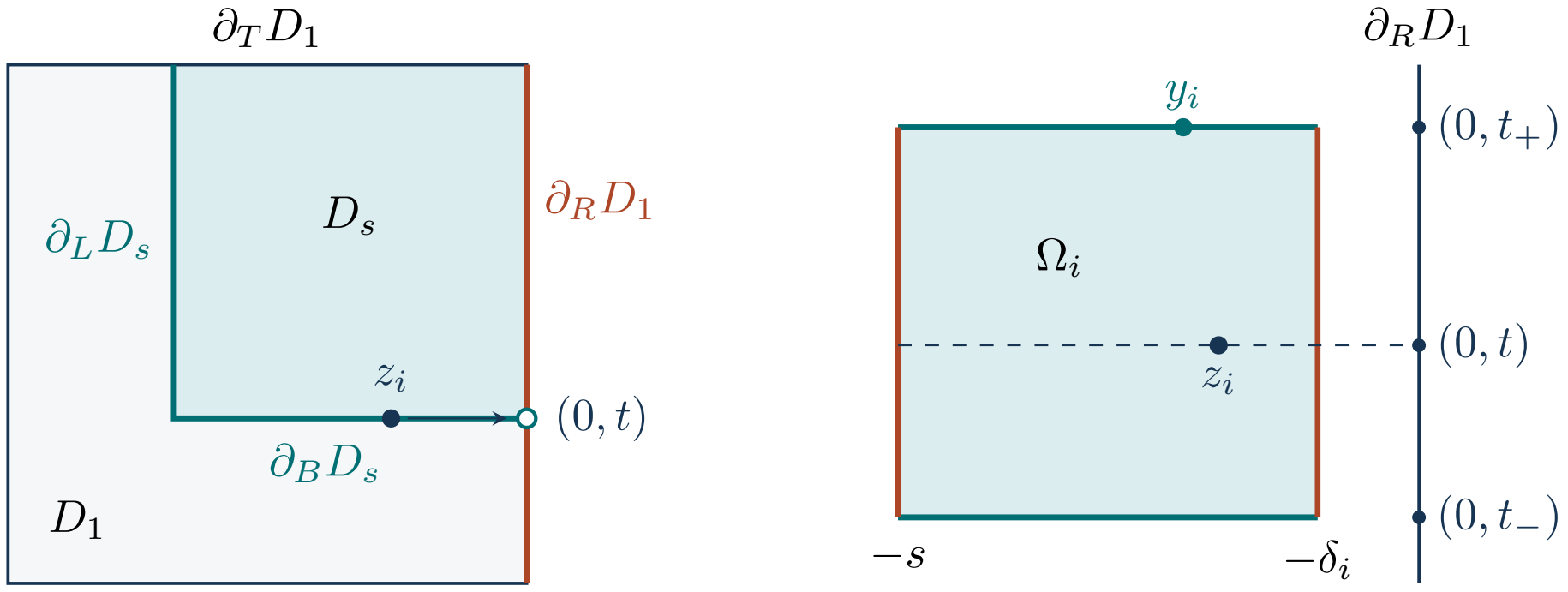

	\begin{proof}
		For triadic $0<\delta_i<s$, put
		$\Omega_i=(-s,-\delta_i)\times(t_-,t_+)$.
		It suffices to choose $\delta_i$ and $z_i=(x_i,t)\to(0,t)$
		such that, for all sufficiently large $i$,
		\begin{equation}\label{eq:vertical-sides}
			z_i\in\Omega_i\cap\mathbf K_{D_1},\qquad
			w_i(z_i)<0,\qquad
			w_i(z_i)<\min_{\partial_L\overline\Omega_i\cup
				\partial_R\overline\Omega_i}w_i.
		\end{equation}
		Indeed, $\Omega_i\Subset D_1^\circ$ is a grid rectangle.
		By Lemma~\ref{lem:ray}, there exists $y_i\in\partial\Omega_i$ with $	b_i(y_i)=b_i(z_i)$ and 
		\[
		w_i(y_i)\le w_i(z_i)<0.
		\]
		By \eqref{eq:vertical-sides}, $y_i$ lies on neither vertical side.
		Thus, as in Figure~\ref{fig:comparison-points},
		\[
		y_i\in(-s,-\delta_i)\times\{t_-,t_+\}
		\subset[-s,0)\times\{t_-,t_+\}.
		\]
		
		We now prove \eqref{eq:vertical-sides} in two steps.
		In Step~1 we find $z_i=(x_i,t)\in\mathbf K_{D_1}$ with
		$-s<x_i<0$, $x_i\to0$ and $w_i(z_i)<0$.
		In Step~2 we choose a triadic $0<\delta_i<-x_i$ so that
		$w_i>w_i(z_i)$ on both vertical sides of $\overline\Omega_i$.
		
		\par\smallskip
		\noindent\emph{Step 1.}\enspace
		By Proposition~\ref{lem:comparison-ratios}, $q(sr_i)\le q_\ast<1$.
		Since $\partial_{BL} D_{sr_i}=r_i\partial_{BL} D_s$, \eqref{eq:comparison-ratios}
		and \eqref{eq:rescaling} give
		\[
		\inf_{z\in \partial_{BL} D_s}
		\frac{\widetilde\psi_{g_i}(z)}
		{\widetilde\psi_{\widehat g_i}(z)}
		=q(sr_i)\le q_\ast<\alpha_i.
		\]
		By \eqref{eq:reflected-sign} and \eqref{eq:rescaling},
		$\widetilde\psi_{\widehat g_i}>0$ on $\partial_{BL} D_s$.
		Thus there exists $z_i\in \partial_{BL} D_s$ with
		\[
		w_i(z_i)=\widetilde\psi_{g_i}(z_i)
		-\alpha_i\widetilde\psi_{\widehat g_i}(z_i)<0.
		\]
		
		Since $t=-s$,
		\[
		\partial_{BL} D_s=\bigl(\{-s\}\times[t,0]\bigr)
		\cup\bigl([-s,0)\times\{t\}\bigr).
		\]
		By \eqref{eq:first-signs} and Proposition~\ref{prop:interior-strict},
		$w>0$ on $\partial_{BL} D_s$ and $w(0,t)=0$.
		By \eqref{eq:trace-uniform},
		\[
		0\le w(z_i)\le\|w_i-w\|_{C(D_1)}\longrightarrow0.
		\]
		Since $(0,t)$ is the only zero of $w$ on the compact set
		$\overline{\partial_{BL} D_s}$, we have $z_i\to(0,t)$.
		As $\dist((0,t),\partial_L D_s)=s$, we have
		$z_i\in(-s,0)\times\{t\}$ for all large $i$.
		
		Choose $n$ with $3^nt\in\mathbb Z$ and $3^{-n}<s$.
		The segment $[-3^{-n},0]\times\{t\}$ is a side of a retained
		level-$n$ square in the rightmost column of $D_1$.
		Hence, for all large $i$,
		\[
		z_i=(x_i,t)\in(-3^{-n},0)\times\{t\}
		\subset\mathbf K_{D_1},\qquad -s<x_i<0.
		\]
		
		\par\smallskip
		\noindent\emph{Step 2.}\enspace
		Since $\{-s\}\times[t_-,t_+]\subset D_1^\circ$,
		Proposition~\ref{prop:interior-strict} and \eqref{eq:trace-uniform} give
		\[
		\min_{t_-\le y\le t_+}w_i(-s,y)
		\longrightarrow\min_{t_-\le y\le t_+}w(-s,y)>0.
		\]
		Fix $i$ sufficiently large. Then
		$\min_{t_-\le y\le t_+}w_i(-s,y)>0>w_i(z_i)$.
		By \eqref{eq:reflected-sign} and \eqref{eq:rescaling},
		$w_i=0$ on $\partial_R D_1$. By uniform continuity on $D_1$,
		\[
		\lim_{\delta\downarrow0}\min_{t_-\le y\le t_+}w_i(-\delta,y)
		=0>w_i(z_i).
		\]
		Choose a triadic $0<\delta_i<-x_i$ with
		\[
		\min_{t_-\le y\le t_+}w_i(-\delta_i,y)>w_i(z_i).
		\]
		Since $-s<x_i<-\delta_i$ and $t_-<t<t_+$,
		$z_i\in\Omega_i\cap\mathbf K_{D_1}$.
		The estimates on the two vertical sides give \eqref{eq:vertical-sides}.
	\end{proof}

	\begin{proof}[Proof of Proposition~\ref{prop:constant-side}]
		It remains to prove \eqref{eq:trace-endpoints}.
		Fix triadic $-1<t_-<t<t_+<0$ and put $s=-t$.
		By Lemma~\ref{lem:horizontal-points}, there are
		$z_i\to(0,t)$ and $y_i\in[-s,0)\times\{t_-,t_+\}$ with $b_i(y_i)=b_i(z_i)$ and 
		\[
		w_i(y_i)\le w_i(z_i)<0.
		\]
		Passing to a subsequence, we may assume that
		$y_i\to y\in[-s,0]\times\{t_-,t_+\}$.
		By \eqref{eq:first-signs} and \eqref{eq:trace-uniform},
		\[
		0\le w(y)=\lim_{i\to\infty}w_i(y_i)
		\le\lim_{i\to\infty}w_i(z_i)=w(0,t)=0.
		\]
		Since $[-s,0)\times\{t_-,t_+\}\subset D_1^\circ$,
		Proposition~\ref{prop:interior-strict} gives
		$y\in\{(0,t_-),(0,t_+)\}$.
		Thus, by \eqref{eq:trace-uniform},
		\[
		b(0,t)=\lim_{i\to\infty}b_i(z_i)
		=\lim_{i\to\infty}b_i(y_i)
		=b(y)\in\{b(0,t_-),b(0,t_+)\}.
		\qedhere
		\] This completes the proof.
	\end{proof}
	
	\begin{proof}[Proof of Theorem~\ref{thm:main}]
		Suppose that $\mathbf K$ attains $p_c$.
		By Proposition~\ref{cl:ratio},
		$\min\{q_\ast,\widehat q_\ast\}<1$.
		Interchanging the two pairs if necessary,
		assume $q_\ast<1$.
		For $b=g-q_\ast^{1/(p_c-1)}\widehat g$ on $\partial_R D_1$,
		Propositions~\ref{prop:nonconstant-side}
		and~\ref{prop:constant-side} give the contradiction
		\[
		0<\osc_{\partial_R D_1}b=0.
		\qedhere
		\] This completes the proof.
	\end{proof}
	
	\medskip
	\noindent\textbf{Declaration of AI use.}
\medskip
\noindent\textbf{Declaration of AI use.}
Drawing on our understanding of $p$-harmonic functions on the
standard Sierpi\'nski carpet, we first studied the conjecture
of Murugan and Shimizu~\cite[Conjecture~12.9]{MS}.
Through discussions with an AI system, we obtained a proof of
this conjecture under the assumption that the carpet attains
its Ahlfors regular conformal dimension
(see Proposition~\ref{prop:harmonic-limit}).
The AI system then provided the main ideas for the proof of
Theorem~\ref{thm:main} and a preliminary proof showing that
the same assumption leads to a contradiction.
We carefully examined and verified the reasoning underlying
the proposed proof. We reconstructed and revised parts of
the argument and filled in the necessary intermediate steps
to make the proof easier to follow.
We take full responsibility for the content of this paper.

\end{document}